\documentclass[11pt,reqno]{amsart}

\usepackage[utf8]{inputenc}
\usepackage[english]{babel}
\usepackage{amsmath,amsfonts,amsthm,amsopn,amssymb}
\usepackage{bm,extarrows,multirow,footnote,float,booktabs}
\usepackage{marginnote}
\usepackage{cite}
\usepackage{color,enumitem,graphicx}
\usepackage{tikz} 

\usepackage[left=2.9cm,right=2.9cm,top=2.8cm,bottom=2.8cm]{geometry}

\usepackage[colorlinks=true,urlcolor=blue,citecolor=red,linkcolor=blue,linktocpage,pdfpagelabels,bookmarksnumbered,bookmarksopen]{hyperref}

\usepackage{amsthm}

\numberwithin{equation}{section}

\newtheorem{theorem}{Theorem}[section]
\newtheorem{corollary}[theorem]{Corollary}
\newtheorem{lemma}[theorem]{Lemma}
\newtheorem{proposition}[theorem]{Proposition}

\theoremstyle{definition}
\newtheorem{definition}[theorem]{Definition}

\theoremstyle{remark}
\newtheorem{remark}[theorem]{Remark}

\newtheorem*{remark*}{Remark}

\newcommand{\R}{\mathbb{R}}
\newcommand{\N}{\mathbb{N}}

\newcommand{\eps}{\varepsilon}

\DeclareMathOperator{\supp}{supp}

\title[On the mass of action ground states]{On the mass of action ground states and applications}

\author[C. De Coster]{Colette De Coster}
\address[Colette De Coster]{Univ.\ Polytechnique Hauts-de-France, INSA Hauts-de-France, CERAMATHS, F-59313 Valenciennes, France}
\email{colette.decoster@uphf.fr}

\author[D. Galant]{Damien Galant}
\address[Damien Galant]{Department of Mathematics, Brown University, Providence, RI 02912, USA}
\email{damien{\_}galant@brown.edu}

\author[L. Jeanjean]{Louis Jeanjean}
\address[Louis Jeanjean]{Université Marie et Louis Pasteur, CNRS, LmB (UMR 6623), F-25000 Besançon, France}
\email{louis.jeanjean@umlp.fr}

\author[T. Oitaben Santos]{Teresa Oitaben Santos}
\address[Teresa Oitaben Santos]{Univ.\ Polytechnique Hauts-de-France, INSA Hauts-de-France, CERAMATHS, F-59313 Valenciennes, France \newline\indent and Université Marie et Louis Pasteur, CNRS, LmB (UMR 6623), F-25000 Besançon, France}
\email{teresa.oitaben{\_}santos@umlp.fr}

\date{\today}

\begin{document}

\begin{abstract}
Inspired by the approach introduced in \cite{DeDoGaSe}, we propose a general framework to obtain information on the $L^2$-norm (the \emph{mass}) of \emph{action ground states} of semilinear equations of the form $\mathcal{L}u+\lambda u=f(x,u)$. As a byproduct, this yields insights into the existence of so-called normalized solutions. Our approach is applied to several diverse problems, which can thus be treated in a unified manner. In particular, we consider nonlinear Schrödinger-type equations posed either on bounded or unbounded domains of $\mathbb{R}^N$, or on graphs. We also present an application involving the bi-Laplacian.
\end{abstract}

\maketitle

\tableofcontents

\section{Introduction and main results}\label{sec:introduction}

In this paper, we consider semilinear equations of the form
\begin{equation}\label{eq:main}
\mathcal{L}u+\lambda u=f(x,u)\qquad\text{in }\Omega ,
\end{equation}
where $\Omega$ is a measure space, typically a measurable subset of $\R^N$, $N\geq1$, or a metric graph, $\lambda$ is a real parameter and $f:\Omega\times\R\to\R$ is a superlinear nonlinearity. The linear operator $\mathcal{L}$ is the one associated with the scalar product $(\cdot,\cdot)$ of a Hilbert space $X$ of functions on $\Omega$ satisfying (X1) below, and \eqref{eq:main} is understood in the weak sense:
\begin{equation}\label{eq:main-weak}
u\in X\qquad\text{and}\qquad (u,v)+\lambda(u,v)_{L^2}=\int_\Omega f(x,u)v\,dx\quad\text{for all }v\in X .
\end{equation}
Model examples, treated in Section~\ref{sec:Applications}, are the nonlinear Schrödinger equation $-\Delta u+V(x)u+\lambda u=g(x,u)$ in $\R^N$ or in a bounded domain of $\R^N$ with Dirichlet boundary conditions, the equation $-u''+V(x)u+\lambda u=|u|^{p-2}u$ on a metric graph, and the fourth-order equation $\Delta^2u-\beta\Delta u+\lambda u=|u|^{p-2}u$ in $\R^N$; there, $\mathcal{L}$ is, up to an additive constant, $-\Delta+V$, $-\frac{d^2}{dx^2}+V$ or $\Delta^2-\beta\Delta$. We are interested in solutions of \eqref{eq:main} with a prescribed $L^2$-norm, $\|u\|_{L^2}^2=\mu$ for a given $\mu>0$ (the \emph{mass}), the parameter $\lambda$ being then an unknown of the problem, and more precisely in those solutions which are \emph{action ground states} (see Definition~\ref{action ground state and level}).

\medbreak
We shall work in an ambient space $X$ satisfying:
\begin{enumerate}
    \item[{\bf (X1)}] 
    \begin{enumerate}
\item $X\neq\{0\}$ is a real Hilbert space with norm $\|\cdot\|$, induced by the inner product $(\cdot, \cdot)$; \item there exists $p>2$ such that the space $X$ is embedded in $L^2(\Omega)$ and in $L^p(\Omega)$ continuously;
\item if $u_n \rightharpoonup u$ in $X$ then there exists a subsequence $\{u_{n_k}\}_k$ such that, for a.e.\ $x\in \Omega$, $u_{n_k}(x)\to u(x)$.
\end{enumerate}
\end{enumerate}
By interpolation,  (X1) implies that $X$ is embedded in $L^r(\Omega)$ continuously for every $2\leq r \leq p$. We will denote the norm in $L^s(\Omega)$ by $\|\cdot\|_{L^s}$.

We define
\begin{equation}
\label{Norma L^2}
    \lambda_1:=\inf_{u\in X\setminus\{0\}} \frac{\|u\|^2}{\|u\|_{L^2}^2}.
\end{equation}    
 By assumption (X1), we know that $\lambda_1>0$. For $\lambda > -\lambda_1$, the map
\begin{equation*}
    \|u\|_{\lambda} = \sqrt{\| u\|^2 + \lambda \|u\|^2_{L^2}}
\end{equation*}
is a norm on $X$ that is equivalent to the norm $\|\cdot\|$ and that is induced by the scalar product $(\cdot, \cdot)+\lambda (\cdot, \cdot)_{L^2}$, where $(\cdot,\cdot)_{L^2}$ denotes the inner product of $L^2(\Omega)$, see Remark \ref{norm_equiv}.

\noindent
Consider a function $f:\Omega \times \R \rightarrow \R$ and let $\displaystyle F(x,s) := \int_0^s f(x,t) \, dt$. 

\noindent
We shall assume:
\begin{enumerate}
    \item[{\bf(f1)}] $f:\Omega \times \R \rightarrow \R$ is a Carathéodory function, that is, for a.e.\ $x\in \Omega$, $f(x,\cdot)$ is continuous on  $\R$ and, for all $s\in \R$, $f(\cdot, s)$ is measurable on $\Omega$.
    \item[{\bf(f2)}] for some $a_1 > 0$ and $b_1\in L^{\frac{p}{p-1}}(\Omega)$ (with $p$ given by assumption (X1)), the function $f$ satisfies, for a.e.\ $x\in \Omega$ and all $s\in \R$,
        \begin{equation*}
    |f(x,s)| \leq a_1 (|s| +|s|^{p-1})+ b_1(x);
    \end{equation*}
    \item[{\bf(f3)}] $\displaystyle \limsup_{s \rightarrow 0}  \frac{f(x,s)}{s} \leq 0$ uniformly in $x\in\Omega$;
    \item[{\bf(f4)}] for a.e.\ $x\in\Omega$, $\displaystyle s \mapsto \frac{f(x,s)}{|s|}$ is strictly increasing on $(-\infty,0)$ and on $(0, +\infty)$;
    \item[{\bf(f5)}] for a.e.\ $x\in\Omega$, $\displaystyle \lim_{|s| \rightarrow \infty} \frac{f(x,s)}{s} = + \infty$;
    \item[{\bf(f6)}] there exists $A \in L^1(\Omega)$ such that, for a.e.\ $x \in \Omega$ and for all $s \in \R$, we have $F(x,s) \geq A(x)$.
\end{enumerate}
\medbreak

\noindent
For $\lambda>-\lambda_1$, we define the \textit{action functional} $J_{\lambda}: X \rightarrow \R$, by
\begin{equation*}
    J_{\lambda}(u) = \frac{1}{2} \|u\|^2_{\lambda} - \int_{\Omega} F(x,u) \, dx, 
\end{equation*}
and the associated \textit{Nehari set}
\[
    \mathcal{N}_{\lambda}(\Omega) = \left\{ u \in X \setminus \{0\} : J_{\lambda}'(u)[u] = 0 \right\}
    = \{ u \in X \setminus \{0\} : \|u\|^2_{\lambda} = \int_{\Omega} f(x,u) u \, dx \}.
\]

Under the assumptions (X1) and (f1)--(f6) we shall see 
 that, for $\lambda > -\lambda_1$, the functional 
$J_{\lambda} \in \mathcal{C}^{1}(X,\R)$, and that the Nehari set has a suitable geometric structure. 

\begin{definition}\label{action ground state and level}$ $

\begin{enumerate}
    \item[(1)]     
We call $u \in \mathcal{N}_{\lambda}(\Omega)$ an {\it action ground state} for ${\lambda}$ if $\displaystyle J_{\lambda}(u) = \inf_{v\in \mathcal{N}_{\lambda}(\Omega)} J_{\lambda}(v)$.
    \item[(2)] We define the {\it action ground state level} $\mathcal{J} : (-\lambda_1,+\infty) \rightarrow \R$  by
\begin{equation*}
    \mathcal{J}(\lambda) := \inf_{u \in \mathcal{N}_{\lambda}(\Omega)} J_{\lambda}(u).
\end{equation*}
\end{enumerate}
\end{definition}

\begin{remark}
Following \cite{BeLi1, DeDoGaSe23}, we call \emph{least action solution} for $\lambda$, a nontrivial critical point of the action functional $J_{\lambda}$ that minimizes $J_{\lambda}$ among all nontrivial critical points. Under our assumptions (f1)--(f6), we show in Proposition \ref{AGS critical} that if $u \in \mathcal{N}_{\lambda}(\Omega)$ satisfies $J_{\lambda}(u) = \inf_{v \in \mathcal{N}_{\lambda}(\Omega)} J_{\lambda}(v)$, then $u$ is a (weak) solution of \eqref{eq:main}. Since the Nehari set contains all nontrivial critical points of $J_{\lambda}$, every action ground state for $\lambda$ is therefore a least action solution, and, when an action ground state for $\lambda$ exists, the two notions coincide. In general, however, least action solutions may exist while action ground states do not, see \cite{DeDoGaSe23}.
\end{remark}

\noindent
 The main aim of the manuscript is to provide information on the set of masses
    \begin{equation}\label{M}
        M(\Omega) := \{ \|u\|^2_{L^2} \mid   u \in \mathcal{N}_{\lambda}(\Omega) \text{ such that } J_{\lambda}(u) = \mathcal{J}(\lambda) \text{ for some } \lambda > -\lambda_1 \}.
    \end{equation}

Under general assumptions, this type of question has been little studied so far. In certain problems concerning the orbital stability of action ground states, a key step in the analysis consists in studying the variations of their $L^2$-norm with respect to $\lambda$ (interpreted as a frequency). In this direction, let us mention the pioneering works of Grillakis, Shatah and Strauss \cite{GrShSt87,GrShSt}. However, for such studies to be possible, it is usually necessary to ensure the uniqueness of the action ground state, denoted by $u_{\lambda}$, as well as the $C^1$-dependence of the map $\lambda \mapsto u_{\lambda}$, see \cite{GeNo} for a recent example. Such precise information is available, or at least verifiable, only in particular cases, and not in the generality we wish to maintain here.

Very recently, De Coster, Dovetta, Galant, and Serra \cite{DeDoGaSe} introduced a novel approach to this question by analyzing the set $M(\Omega)$ for the equation
\begin{equation}\label{eq:DeDoGaSe}
-\Delta u + \lambda u = |u|^{p-2}u, \quad u \in H_0^1(\Omega),
\end{equation}
on a bounded domain $\Omega \subset \mathbb{R}^N$. Their method relies on a fine analysis of the map $\lambda \mapsto \mathcal{J}(\lambda)$ for $\lambda > - \lambda_1(\Omega)$, where $\lambda_1(\Omega) > 0$ denotes the Dirichlet principal eigenvalue of $-\Delta$ in $\Omega$. Building upon the observation that the derivative of $\mathcal{J}$ corresponds, up to a constant factor, to the square of the $L^2$-norm, see \cite[Theorem 1.5]{DoSeTi}, and to bypass the lack of differentiability of $\mathcal{J}$, they combine the use of Dini derivatives with a key property due to Darboux to show that $M(\Omega)$ is an interval and to characterize it precisely. Note that the work \cite{DeDoGaSe} also contains similar results concerning nodal solutions.

The study of the set $M(\Omega)$ defined by \eqref{M} is closely related to the question of the existence of so-called normalized solutions, a field which, for nonlinear equations as well as for systems, has attracted considerable interest for many years. The main principle is to seek solutions with an a priori prescribed $L^2$-norm. One of the specific features of this field and certainly a key to its richness is that it can be tackled through various approaches, which are essentially variational in nature, even though other methods have also proven fruitful, see, for example, \cite{BaZhZo,JZZ21}.

A standard approach consists in seeking critical points of the energy functional $E(u) := \frac12\|u\|^2-\int_\Omega F(x,u)\,dx = J_{\lambda}(u) - \frac{\lambda}{2}\|u\|^2_{L^2}$ subject to a prescribed $L^2$-norm constraint. While recent contributions (e.g., \cite{IkYa24}) still refine our understanding, the mass subcritical case, in which the energy functional is bounded from below on the constraint, is now well understood. Its study dates back to C.~A.~Stuart \cite{St81,St82} and, shortly after, to P.-L.~Lions through his concentration compactness principle \cite{Li1,Li2}. In several settings, global minimizers of the energy on the mass constraint are known to be action ground states, or least action solutions, see \cite[Theorem~1.3]{DoSeTi}, \cite[Theorem~1.3]{FeJeMaMa22} and \cite[Theorem~1.6]{JeLuCVPDE}. In contrast, the mass supercritical case, where the energy is unbounded from below on the constraint, is significantly more challenging. Results in this setting often rely on controlling the associated Lagrange multiplier, an unknown of the problem. Given the vast literature in this direction, we merely cite \cite{BaVa,BMRV,BQZ,BiMe21,ChJeSo24,IkTa19,Je97,JeLe22,JeLu20,MRV,NoTaVe14,So20}.

In cases where the underlying PDE—for which \eqref{eq:DeDoGaSe} is a prototype—is autonomous and posed on the whole space $\mathbb{R}^N$, one can exploit dilation properties, which allow the effective use of Pohozaev-type constraints. When the equation is non-autonomous or, as in \cite{DeDoGaSe}, posed on a bounded domain, obtaining general results, in the mass supercritical case, becomes challenging. The approach of \cite{DeDoGaSe} bypasses these difficulties: the description of $M(\Omega)$ obtained there immediately gives the set of masses $\mu>0$ for which \eqref{eq:DeDoGaSe} admits a normalized solution, $\|u\|^2_{L^2}=\mu$, which is in addition an action ground state. The approach of \cite{DeDoGaSe} has since been used and extended in several directions: for metric graphs in \cite{DoGu}, for indefinite problems in which $\lambda$ lies in a spectral gap in \cite{GaWe}, and in \cite{GiJeSoWe}. In each of these works, as in \cite{DeDoGaSe}, the key properties of the relevant ground state level, namely its continuity and the relation between its one-sided derivatives and the masses of the corresponding ground states, are established for the problem at hand. We must also mention the work \cite{CiGaTa}, where, inspired by \cite{DoSeTi}, an idea closely related to that of \cite{DeDoGaSe} is introduced. An early attempt in this direction can be found in \cite{So}, see also \cite{HaSo22}.

Our objective in the present work is to demonstrate that the underlying ideas of the approach proposed in \cite{DeDoGaSe} can be developed within an abstract framework, allowing general results to be formulated. We then illustrate the usefulness of these abstract results on several applications, each possessing its own distinct nature.
As in \cite{DeDoGaSe}, where it is a direct consequence of the power-type nonlinearity, our approach fully exploits the simple geometric structure of the Nehari set $\mathcal{N}_{\lambda}(\Omega)$, which is ensured here by assumption (f4).
\medbreak

\noindent
{\bf Statement of the main results}
\medbreak

In order to provide information on the set $M(\Omega)$, two properties will play a central role. For an interval $I\subset(-\lambda_1,+\infty)$, we consider:

\begin{enumerate}
	\item[{\bf (H1)}] for every $\lambda \in I$, there exists an action ground state for $\lambda$;
	\smallskip
	\item[{\bf (H2)}]  the action ground state level $\mathcal{J}$ is continuous on $I$.
\end{enumerate}

	\medbreak	
	
	When (H1), resp.\ (H2), is satisfied, we say that it holds on $I$; we simply say that (H1), resp.\ (H2), holds when $I=(-\lambda_1,+\infty)$. These properties hold in most of the applications we have in mind: general criteria ensuring them are given in Theorems \ref{Theorem4} and \ref{theorem5} below; the existence of action ground states is studied in Subsection \ref{sec:Existence of ground states}, and the continuity of $\mathcal{J}$ in Subsection \ref{sec:Continuity}.
\medbreak

For $\lambda \in (-\lambda_1, + \infty)$, we denote by $D_+\mathcal{J}(\lambda)$ and $D^-\mathcal{J}(\lambda)$ the lower right and upper left Dini derivatives of $\mathcal{J}$ at $\lambda$:
    \begin{equation*}
        D_+\mathcal{J}(\lambda) := \liminf_{\varepsilon \rightarrow 0^+} \frac{\mathcal{J}(\lambda + \varepsilon)-\mathcal{J}(\lambda)}{\varepsilon} \quad \text{and } \quad   D^-\mathcal{J}(\lambda) := \limsup_{\varepsilon \rightarrow 0^-} \frac{\mathcal{J}(\lambda + \varepsilon)-\mathcal{J}(\lambda)}{\varepsilon}.
    \end{equation*}

Our first main  result is

\begin{theorem}
\label{Theorem3.1L}
Assume (X1) and (f1)--(f6). Let $-\lambda_1 \leq a < c \leq + \infty$ be such that (H1) and (H2) hold on $(a,c)$ and there exist $a\leq \underline{\lambda}<\overline{\lambda}<c$ with,
\begin{equation*}
\underline{\mu} := 2  D_+\mathcal{J}(\underline{\lambda})
 < 2  D^-\mathcal{J}(\overline{\lambda})=:\overline{\mu} 
 \end{equation*}
where, in case $\underline{\lambda}=a$, we set  $\displaystyle\mathcal{J}(\underline{\lambda}):= \lim_{\lambda\to \underline{\lambda}^+} \mathcal{J}(\lambda)$ as this limit exists.

Then $(\underline{\mu}, \overline{\mu}) \subset M(\Omega)$. More precisely, for every $\mu\in(\underline{\mu},\overline{\mu})$, there exists $\widetilde{\lambda}\in(\underline{\lambda},\overline{\lambda})$ such that $\mathcal{J}$ is differentiable at $\widetilde{\lambda}$, $\mathcal{J}'(\widetilde{\lambda})=\frac{\mu}{2}$, and every action ground state for $\widetilde{\lambda}$ has mass $\mu$.
\end{theorem}

Only the behavior of $\mathcal{J}$ and the existence of action ground states on $(a,c)$ matter in Theorem \ref{Theorem3.1L}. When (H1) and (H2) hold, they hold on every $(a,c)$, and only the condition $\underline{\mu}<\overline{\mu}$ remains to be checked; in the proofs of Theorems \ref{Theorem3.1} and \ref{Theorem3.2} below, we use it with $a=-\lambda_1$ and $c=+\infty$.

In practice, checking the assumptions of Theorem~\ref{Theorem3.1L} will often rely on the asymptotic behavior of $\mathcal{J}$. In particular, the following two conditions will be used: 
    \begin{enumerate}
    \item[{\bf ($A_0$)}] $\displaystyle\liminf_{\lambda\to-\lambda_1}\frac{ \mathcal{J}(\lambda)}{\lambda+\lambda_1}=0$;
    \item[{\bf ($A_\infty$)}] $\displaystyle\limsup_{\lambda\to+\infty}\frac{ \mathcal{J}(\lambda)}{\lambda}=+\infty$.
       \end{enumerate}	
Under these assumptions, we prove in particular the following results.

\begin{theorem}
\label{Theorem3.1}
Assume (X1), (f1)--(f6) as well as (H1)--(H2) and ($A_0$). Then,  there exists 
\begin{equation}
\label{mu sup}
\mu^*\geq 2\sup_{\lambda\in(-\lambda_1,+\infty)} \frac{{\mathcal J}(\lambda)}{\lambda+\lambda_1}>0,
\end{equation}
(with possibly $\mu^*=+\infty$) such that 
    \begin{equation*}
    (0,\mu^*)\subset M(\Omega) \subset (0,\mu^*].
    \end{equation*}
\end{theorem}

\begin{remark}\label{rk:mustar}
When $\mu^*<+\infty$, Theorem \ref{Theorem3.1} leaves open whether $\mu^*\in M(\Omega)$: Proposition \ref{complement} gives sufficient conditions to have $M(\Omega)= (0,\mu^*]$, and, for the mass critical power on a ball in $\R^N$ with $N\geq2$, we see in Remark \ref{L:remark1} that $M(\Omega)=(0,\mu^*)$.
\end{remark}

Assuming ($A_\infty$) instead of ($A_0$), we obtain the following counterpart of Theorem \ref{Theorem3.1}.

\begin{theorem}
\label{Theorem3.2}
Assume (X1), (f1)--(f6) as well as (H1)--(H2) and ($A_\infty$). Then,  there exists
\begin{equation}
\label{mu inf}
0\leq \mu_*\leq 2\inf_{\lambda\in(-\lambda_1,+\infty)} \frac{{\mathcal J}(\lambda)}{\lambda+\lambda_1},
\end{equation}
such that 
\begin{equation*}
(\mu_*,+\infty)\subset M(\Omega) \subset [\mu_*,+\infty).
\end{equation*} 
\end{theorem}

When both ($A_0$) and ($A_\infty$) hold, we thus get

\begin{corollary}
\label{keycorollary} Assume (X1), (f1)--(f6) as well as (H1)--(H2) and ($A_0$)-($A_\infty$). Then $M(\Omega)=(0,+\infty)$. In other words, for every $\mu>0$, there exist $\lambda>-\lambda_1$ and an action ground state $u$ for $\lambda$ with $\|u\|^2_{L^2}=\mu$.
\end{corollary}

When applying Theorems \ref{Theorem3.1L}, \ref{Theorem3.1}, and \ref{Theorem3.2} to a specific problem, a possibility is to directly verify whether all or part of the properties (H1), (H2), ($A_0$), and ($A_{\infty}$) hold for the problem at hand. Alternatively, as we propose here, one can remain within the previously introduced abstract framework and establish general criteria that guarantee that they hold. To this end, the following compactness property will play a key role.

\medbreak

\begin{enumerate}
    \item[{\bf(f7)}] if $\{u_n\}_{n}\subset X$ is a sequence such that $u_n \rightharpoonup u$ in  $X$, then
    \begin{equation*}
        \int_{\Omega} f(x,u_n)u_n \,dx \rightarrow \int_{\Omega} f(x,u)u\,dx.
    \end{equation*}
\end{enumerate}

 \begin{theorem}
\label{Theorem4}
 Assume (X1), (f1)--(f7). Then (H1) and (H2) hold.
\end{theorem}
 
Condition {\bf(f7)} will be verified in most of the applications below. Without assuming it, or the existence of action ground states, we have

\begin{theorem}
\label{theorem5} Assume (X1) together with (f1)--(f6) and    
    \begin{enumerate}
        \item[{\bf (f8)}] for all $\lambda \in (-\lambda_1,+\infty)$, there exists $C_{\lambda} > 0$ such that, for all $u \in \mathcal{N}_{\lambda}(\Omega)$, it holds that 
        \begin{equation*}
            \|u\|^2_{L^2} \leq C_{\lambda} J_{\lambda}(u).
        \end{equation*}
    \end{enumerate}
     Then, the action ground state level $\mathcal{J}$ is continuous. 
\end{theorem}
We shall see, in Lemma \ref{lem:AR}, that {\bf (f8)} holds under the classical Ambrosetti--Rabinowitz condition.

\begin{remark}\label{rk:f7}
The compactness condition (f7) is not used in Theorems \ref{Theorem3.1L}, \ref{Theorem3.1} and \ref{Theorem3.2}, nor in Corollary \ref{keycorollary}, which rely on (H1) and (H2) instead, nor in the criteria for $(A_0)$ and $(A_\infty)$ of Subsection \ref{sec:atlambda_1}. It is our general tool to establish (H1) and (H2), see Theorem \ref{Theorem4} (condition (f8) gives (H2) alone, see Theorem \ref{theorem5}), and it is used in Proposition \ref{complement} to show that $\mu^*\in M(\Omega)$. Hence, when (H1) and (H2) are known to hold for other reasons, our results on $M(\Omega)$ apply without (f7), except Proposition \ref{complement}.
\end{remark}

We shall also, in Subsection \ref{sec:atlambda_1},
derive conditions ensuring that $(A_0)$ or ($A_\infty$) hold.
\medbreak

In the second part of this paper, we apply our abstract results to several concrete problems. First, in Subsection \ref{Schrodinger}, we consider a nonlinear Schrödinger (NLS) equation on $\mathbb{R}^N$ and establish results in both the mass subcritical and mass supercritical regimes. The $x$-dependence of Equation \eqref{1.1} prevents the use of Pohozaev-type identities, which often prove essential in dealing with mass supercritical problems. Our results show that if the nonlinearity $g$ is mass subcritical, then every sufficiently large mass is the mass of an action ground state, see Theorem \ref{masssubcritical}. Conversely, if $g$ is mass supercritical, one proves, under an Ambrosetti--Rabinowitz condition, that no action ground state with large mass exists, see Theorem \ref{masssupercritical}. In Subsection \ref{largedomains}, we prove that obtaining large-mass action ground states remains possible provided the domain $\Omega \subset \mathbb{R}^N$ is sufficiently large, in a precise and quantifiable sense, see Theorem \ref{L:quantitative}. Subsection \ref{graph} is devoted to the NLS equation set on a graph, in the setting of \cite{AkPa,AkPa19}; our conclusions are given in Theorem \ref{G:main}.
In Subsection \ref{broom}, we consider a fork graph with many pendant edges, on which (H2), $(A_0)$ and $(A_\infty)$ hold but (H1) fails on an interval of values of $\lambda$. Using Theorem \ref{Theorem3.1L} on two windows on which (H1) holds, we show that its set of masses is not an interval, see Theorem \ref{broom:main} and Remark \ref{broom:windows}. 
Finally, in Subsection \ref{bilaplacian}, we apply our abstract machinery to a fourth-order problem, which shows that it yields a more direct analysis as well as new results in this framework, see Theorem \ref{B:main}.

\section{Abstract developments}\label{sec:Abstract}

\subsection{Preliminaries on the nonlinear part}\label{assumptionsonf}

We first collect some consequences of the assumptions (f1)--(f6) stated in the introduction. Integrating the bound in (f2) and using Young's inequality $|b_1(x)||s|\leq\frac{|s|^p}{p}+\frac{p-1}{p}|b_1(x)|^{\frac{p}{p-1}}$, we obtain, for a.e.\ $x\in\Omega$ and all $s\in\R$,
\begin{equation}\label{f2:F}
|F(x,s)|\leq a_1\Big(\frac{s^2}{2}+\frac{|s|^p}{p}\Big)+|b_1(x)||s|\leq a_2(|s|^2+|s|^p)+b_2(x),
\end{equation}
with $a_2:=\max\big\{\frac{a_1}{2},\frac{a_1+1}{p}\big\}$ and $b_2:=\frac{p-1}{p}|b_1|^{\frac{p}{p-1}}\in L^1(\Omega)$.

Moreover, (f2) and (f4) yield an upper bound on $f(x,s)/s$:
for a.e.\ $x\in\Omega$ and all $s\neq0$,
\begin{equation}\label{f2:ratio}
\frac{f(x,s)}{s}\leq 2a_1\big(1+|s|^{p-2}\big)+(a_1+1)\,b_3(x),\qquad\text{where } b_3:=|b_1|^{\frac{p-2}{p-1}}\in L^{\frac{p}{p-2}}(\Omega).
\end{equation}
Indeed,  let $x\in\Omega$ be such that the bound in (f2) and the monotonicity in (f4) hold at $x$, let $s\neq0$ and set $t:=\max\{|s|,1,|b_1(x)|^{\frac{1}{p-1}}\}\geq|s|$. If $s>0$, (f4) gives 
\[
\frac{f(x,s)}{s}\leq \frac{f(x,t)}{t}\leq\frac{|f(x,t)|}{t};
\]
if $s<0$, it gives 
\[
\frac{f(x,s)}{s}=\frac{-f(x,s)}{|s|}\leq\frac{-f(x,-t)}{t}\leq\frac{|f(x,-t)|}{t}.
\] 
In both cases, (f2), $t^{p-2}\leq|s|^{p-2}+1+b_3(x)$ and $|b_1(x)|/t\leq b_3(x)$ give
\begin{equation*}
\frac{f(x,s)}{s}\leq a_1\big(1+t^{p-2}\big)+\frac{|b_1(x)|}{t}\leq a_1\big(2+|s|^{p-2}\big)+(a_1+1)\,b_3(x),
\end{equation*}
which implies \eqref{f2:ratio} as $b_3^{\frac{p}{p-2}}=|b_1|^{\frac{p}{p-1}}\in L^1(\Omega)$. 
\medbreak

Observe that, under (X1), (f1) and (f2), the map
\begin{equation*}
X\to \R: u \mapsto \int_{\Omega} F(x,u(x))\,dx 
\end{equation*}
is well defined and belongs to ${\mathcal C}^1(X,\R)$, with derivative at $u\in X$ given by $w\mapsto\int_\Omega f(x,u(x))w(x)\,dx$ (see for example \cite[Theorem 2.8]{De} and  \cite[Lemma 3.10]{Wi}).
Note also that, by (f4), for a.e.\ $x\in\Omega$, the limits of $f(x,s)/s$ as $s\to+\infty$ and as $s\to-\infty$ exist in $(-\infty,+\infty]$, so that (f5) amounts to requiring that both are equal to $+\infty$.
\medbreak

\begin{remark}
\label{Rem 1.8}
By (f3)--(f4), for a.e.\ $x\in \Omega$, the one-sided limits $\displaystyle h_\pm(x):=\lim_{s \to 0^\pm} f(x,s)/s$ exist in $[-\infty,0]$; they need not coincide.
If there exists $h\in L^\infty(\Omega)+L^{\frac{p}{p-2}}(\Omega)$, $h\leq 0$, with
$\displaystyle \lim_{|s| \to 0} f(x,s)/s = h(x)$ uniformly in $x\in\Omega$, one can transform the problem by considering
\begin{equation*}
\begin{array}{c}
\displaystyle \tilde X=X, \qquad (u,v)_{\tilde X}=(u,v)_X- \int_{\Omega} h(x) u(x)v(x)\,dx,
\\
\displaystyle \tilde f(x,s)=f(x,s)-h(x)s.
\end{array}
\end{equation*}
Writing $h=h_1+h_2$ with $h_1\in L^\infty(\Omega)$ and $h_2\in L^{\frac{p}{p-2}}(\Omega)$, we have, for all $u\in X$,
\begin{equation*}
\|u\|^2\leq\|u\|_{\tilde X}^2=\|u\|^2+\int_{\Omega}|h(x)|u^2(x)\,dx\leq\|u\|^2+\|h_1\|_{L^\infty}\|u\|_{L^2}^2+\|h_2\|_{L^{\frac{p}{p-2}}}\|u\|_{L^p}^2,
\end{equation*}
so that, by (X1), the norms of $\tilde X$ and $X$ are equivalent. Moreover, $\tilde f$ satisfies (f1)--(f6): (f3)--(f5) follow from the identity $\tilde f(x,s)/s=f(x,s)/s-h(x)$, (f6) from $\tilde F(x,s)=F(x,s)-\frac12h(x)s^2\geq F(x,s)$, and (f2) from $|h_1(x)|\leq\|h_1\|_{L^\infty}$ together with Young's inequality $|h_2(x)||s|\leq|s|^{p-1}+|h_2(x)|^{\frac{p-1}{p-2}}$, where $|h_2|^{\frac{p-1}{p-2}}\in L^{\frac{p}{p-1}}(\Omega)$.
In that case, we are reduced to the usual situation where $\displaystyle \lim_{|s| \to 0} \tilde f(x,s)/s = 0$.
Note that $J_\lambda$ and $\mathcal{N}_\lambda(\Omega)$ are unchanged, but that $\lambda_1$ is replaced by $\tilde\lambda_1:=\inf_{u\in X\setminus\{0\}}\|u\|^2_{\tilde X}/\|u\|^2_{L^2}\geq\lambda_1$. The set $M(\Omega)$ associated with $\tilde X$ thus contains the original one, possibly strictly, and $(A_0)$ is to be understood at $-\tilde\lambda_1$.
More challenging is the case where $\displaystyle \lim_{|s| \to 0} f(x,s)/s = -\infty$. 
An application in that direction will be given in a subsequent paper. 
\end{remark}

\begin{lemma}
\label{Lemma0}
Assume (X1) together with (f1)--(f6). Then $f$ and $F$ satisfy the following properties.
    \begin{enumerate}
    \item for a.e.\ $x\in \Omega$ and all $s\in \R\setminus\{0\}$, the function 
    $\displaystyle (0,+\infty)\to \R: \tau\mapsto \frac{f(x,\tau s)}{\tau s}$ 
    is strictly increasing;
        \item for a.e.\ $x \in \Omega$ and all $s \neq 0$,
        \begin{equation*}
            F(x,s) < \frac{1}{2}f(x,s)s;
        \end{equation*}
   \item for every $v\in X\setminus\{0\}$, if $\{v_n\}_n\subset X$ is such that  $v_{n} \rightharpoonup v$ in $X$ and $\{t_n\}_n\subset(0,+\infty)$ is such that $\displaystyle\lim_{n\to\infty} t_n=+\infty$, then  we have
 \begin{equation*}
 \lim_{n\rightarrow +\infty} \frac{\displaystyle \int_{\Omega} F(x,t_nv_n(x))\,dx}{t_n^2}  = + \infty.
 \end{equation*}
     \end{enumerate}
\end{lemma}

\begin{proof}
(1) can be easily deduced from (f4). To show (2), let $s\in \R\setminus\{0\}$.  Using (1) we can write for all $\tau \in(0,1)$
        \begin{equation*}
             s f(x,\tau s) =   \tau  s^2 \frac{f(x,\tau s)}{\tau s} < \tau   s^2  \frac{f(x,s)}{s}=  \tau s f(x,s).
        \end{equation*}
        Integrating, we obtain
        \begin{equation*}
            F(x,s) = \int_0^s f(x,t) \, dt =  \int_0^1 sf(x,\tau s) \, d\tau <  \int_0^1 \tau  s \,f(x,s) \, d\tau = \frac{1}{2}f(x,s)s.
        \end{equation*}
        This proves (2).
				
Now, let $v\in X\setminus\{0\}$, $\{v_n\}_n\subset X$ with $v_{n} \rightharpoonup v$ in $X$ and $\{t_n\}_n\subset(0,+\infty)$ such that $\displaystyle\lim_{n\to\infty} t_n=+\infty$. It suffices to prove that every subsequence of $\{v_n\}_n$ admits a further subsequence along which the conclusion holds. Let $\{v_{n_k}\}_k$ be a subsequence of $\{v_n\}_n$. By (X1), up to a further subsequence, still denoted $\{v_{n_k}\}_k$, we have $v_{n_k}(x) \rightarrow v(x)$ for a.e.\ $x \in \Omega$ and, for a.e.\ $x \in \{v\neq0\}$, $t_{n_k}^2 v_{n_k}^2(x) \rightarrow +\infty$, where $\{v\neq0\}:=\{x\in\Omega : v(x)\neq0\}$; this set is defined up to a set of measure zero and has positive measure, since $v\neq0$. To simplify the notation, we write $v_n$ and $t_n$ instead of $v_{n_k}$ and $t_{n_k}$ in the rest of the proof.				
		
Furthermore, by (f1), \eqref{f2:F} and (f6), for every $n$, the function \begin{equation*}
x\mapsto F(x,t_nv_n(x))- A(x) 
\end{equation*} 
belongs to $L^1(\Omega)$ and is nonnegative. Hence, by Fatou's Lemma \cite[Appendix E]{Ev}, we have
\begin{equation}
\label{Fatou}
\begin{array}{rcl}
\displaystyle
\liminf_{n \rightarrow +\infty} \int_{\Omega} \frac{F(x,t_nv_n(x))}{t_n^2}  \,dx 
&=&
\displaystyle
\liminf_{n \rightarrow +\infty} \int_{\Omega} \left( \frac{F(x,t_nv_n(x))}{t_n^2} - \frac{A(x)}{t_n^2} \right) \,dx 
\\
&\geq&
\displaystyle
 \int_{\{v\neq0\}}  \liminf_{n\rightarrow +\infty} \left( \frac{F(x,t_nv_n(x))}{t_n^2}- \frac{A(x)}{t_n^2} \right)\,dx. 
\end{array}
\end{equation}
Moreover, by (f5), for a.e.\ $x\in \Omega$ and every $M>0$, there exists $R=R(x,M)>0$ such that, for all $|s|\geq R$,
\begin{equation*} 
\frac{f(x,s)}{s}\geq 4M.
\end{equation*} 
This implies that, for $|s|\geq R$,
\begin{equation*}
\frac{F(x,s)}{s^2}\geq \frac{\min(F(x,-R),F(x,R))}{s^2}+2M-2M \frac{R^2}{s^2}.
\end{equation*}
Hence, for a.e.\ $x\in \{v\neq0\}$, as $t_n^2 v_{n}^2(x) \rightarrow +\infty$,
\begin{equation*}
\liminf_{n\rightarrow +\infty} \left( \frac{F(x,t_nv_n(x))}{t_n^2}- \frac{A(x)}{t_n^2} \right)
=
\liminf_{n\rightarrow +\infty} \left( \frac{F(x,t_nv_n(x))}{t_n^2v_n^2(x)}v_n^2(x) - \frac{A(x)}{t_n^2} \right)\geq Mv^2(x).
\end{equation*}
As this is true for every $M>0$ we deduce that, for a.e.\ $x\in \{v\neq0\}$,
\begin{equation*}
\liminf_{n\rightarrow +\infty} \left( \frac{F(x,t_nv_n(x))}{t_n^2} - \frac{A(x)}{t_n^2} \right)=+\infty.
\end{equation*}
By \eqref{Fatou}, $\lim_{n\to+\infty} t_n^{-2}\int_\Omega F(x,t_nv_n(x))\,dx=+\infty$ along this subsequence and, since the initial subsequence was arbitrary, this proves (3).
\end{proof}

\subsection{Basic Nehari results}\label{Nehari}

Let us prove that, under our assumptions, the Nehari set has good properties. We rely here on \cite{BaSe,SzWe}, with some improvements.

\begin{lemma}
\label{LemmaA1}
Assume (X1) together with (f1)--(f6). Let $\lambda > -\lambda_1$ and $u \in X \setminus \{0\}$. Then:
    
        \begin{enumerate}
    \item 
    there exists a unique $t(\lambda,u)>0$ such that $t(\lambda,u)u \in \mathcal{N}_{\lambda}(\Omega)$;
    
    \item the function $t(\cdot,u): (-\lambda_1,+\infty) \rightarrow (0,+\infty)$ is continuous;
    
    \item if $u \in \mathcal{N}_{\lambda}(\Omega)$,
    for all $s > 0$, we have $J_{\lambda}(su) \leq J_{\lambda}(u)$, with strict inequality unless $s = 1$;
    \item $t(\lambda, u)\leq 1$ if and only if $\displaystyle \|u\|_{\lambda}^2\leq \int_{\Omega} f(x,u(x))u(x)\,dx$.
    \end{enumerate}
    
\end{lemma}

\begin{proof}
    Let $\lambda >  -\lambda_1$ and $u \in X \setminus \{0\}$. 
    \medbreak

    The number $t(\lambda,u)$, if it exists,  satisfies
    \begin{equation*}
        t(\lambda,u)^2\|u\|^2_{\lambda} = \int_{\Omega} f(x,t(\lambda,u)u(x))t(\lambda,u)u(x)\, dx,
    \end{equation*}
    that is, 
    \begin{equation*}
        \|u\|^2_{\lambda} = \int_{\Omega} \frac{f(x,t(\lambda,u)u(x))}{t(\lambda,u)}u(x) \, dx. 
    \end{equation*}
   
    Consider, for all $t > 0$, the functions  
    \begin{equation*}
    \varphi_u(t) = \int_{\Omega} f(x,tu(x))tu(x) \,dx
 \quad\mbox{ and } \quad           \psi_u(t) = \frac{\varphi_u(t)}{t^2}.
    \end{equation*}

    \medbreak
    
    \noindent{\it Step 1: $\varphi_u$ is continuous.} The map $v\mapsto\int_\Omega F(x,v)\,dx$ belongs to $\mathcal{C}^1(X,\R)$, see Subsection \ref{assumptionsonf}, and $\varphi_u(t)$ is its derivative at $tu$ evaluated at $tu$. Hence $\varphi_u$ is continuous.
        \medbreak

 \noindent{\it Step 2: $\displaystyle\limsup_{t\to 0^+} \psi_u(t)\leq 0$.}
    \medbreak

Fix $\varepsilon>0$. Observe that, by (f3), there exists $\delta>0$ such that, for a.e.\ $x\in\Omega$ and all $|s|\leq \delta$,
\begin{equation*}
f(x,s)s\leq \varepsilon s^2.
\end{equation*}
Hence, by Lemma \ref{Lemma0}-(1),  we have, for $t\in(0,1)$,
\begin{equation*}
\begin{array}{rcl}
\psi_u(t)
&=&
\displaystyle
\int_{|tu(x)|< \delta} \frac{f(x,tu(x))tu(x)}{t^2} \,dx
+
\int_{|tu(x)|\geq \delta} \frac{f(x,tu(x))}{t u(x)}u^2(x) \,dx
\\
&\leq& 
\displaystyle
\varepsilon \int_{|tu(x)|\leq \delta} |u(x)|^2\,dx
+
\int_{\Omega} \chi_{\{|tu(x)|\geq \delta\}}(x) \frac{f(x,u(x))}{u(x)}u^2(x) \,dx
\\
&\leq& 
\displaystyle
\varepsilon \int_{\Omega} |u(x)|^2\,dx
+
\int_{\Omega} \chi_{\{|tu(x)|\geq \delta\}}(x) |f(x,u(x))u(x)| \,dx.
\end{array}
\end{equation*}
As, for a.e.\ $x\in \Omega$, $\chi_{\{|tu(x)|\geq \delta\}}(x) |f(x,u(x))u(x)|\to0$ as $t\to0$ and, by (f1)--(f2),
\begin{equation*}
|\chi_{\{|tu(x)|\geq \delta\}}(x) \,f(x,u(x))u(x)| \leq   |f(x,u(x))u(x)| \quad\mbox{ with }\quad f(x,u(x))u(x)\in L^1(\Omega),
\end{equation*}
we deduce that
\begin{equation*}
\limsup_{t\to 0^+} \psi_u(t)\leq \varepsilon \int_{\Omega} |u(x)|^2\,dx.
\end{equation*} 
As this is true for every $\varepsilon>0$, the conclusion follows.

 \medbreak
 
 \noindent{\it Step 3: $\displaystyle \lim_{t\to+\infty} \psi_u(t)=+\infty$.}
    \medbreak

Since, by Lemma \ref{Lemma0}-(2), $\psi_u(t)\geq 2t^{-2}\int_{\Omega}F(x,tu(x))\,dx$, this follows from Lemma \ref{Lemma0}-(3) applied with $v_n=v=u$.
\medbreak
 
 \noindent{\it Step 4: Existence, uniqueness of $t(\lambda,u)$ and continuity of $t(\cdot,u)$.}
    \medbreak

    By Lemma \ref{Lemma0}-(1), the function $\psi_u$ is strictly increasing and, by  Step 1, it is continuous on $(0,+\infty)$.
Hence, $\psi^{-1}_u$ exists and is continuous on $\text{Im}(\psi_u)$. By Steps 2 and 3,  $\text{Im}(\psi_u) \supset (0,+\infty)$. 

This implies that $t(\lambda,u)$ exists, is unique and is given by $t(\lambda,u) = \psi_u^{-1}(\|u\|^2_{\lambda})$. 

The continuity of $t(\cdot, u)$ then follows from the continuity of $\|u\|^2_{\lambda}$ with respect to $\lambda$ and the continuity of $\psi_u^{-1}$.
\medbreak

 \noindent{\it Step 5: Proof of (3)-(4).}
    \medbreak

Since $J_{\lambda}'(tu)[tu]=t^2 (\|u\|^2_{\lambda}-\psi_u(t))$ and $\psi_u$ is strictly increasing, the equation $J_{\lambda}'(tu)[tu]=0$ has a unique root $t=t(\lambda,u)$, which means that the function $j(t)=J_{\lambda}(tu)$ has a unique critical point. 
Moreover, by  Steps 2 and 3, we have that $J_{\lambda}'(tu)[tu]>0$ for $t$ small and $J_{\lambda}'(tu)[tu]<0$ for $t$ large. This implies that the unique critical point of $j$ is a global maximum and that 
\begin{equation}\label{key_to_connectedness}
J_{\lambda}'(su)[su]\leq 0 \quad \Longleftrightarrow \quad
s\geq t(\lambda,u).
\end{equation}
Conclusion (4) follows by applying this equivalence to $s=1$.
For (3), in case $u \in \mathcal{N}_{\lambda}(\Omega)$,  $t = 1$ is a critical point of $j$. As it is the global maximum, for all $s > 0$, $J_{\lambda}(su) \leq J_{\lambda}(u)$ with strict inequality unless $s = 1$. 
\end{proof}

\begin{lemma}
\label{Lemma 3.1}
    Under the assumptions (X1) and (f1)--(f6), the action ground state level $\mathcal{J}$, see Definition \ref{action ground state and level}, is nonnegative and nondecreasing. If, moreover, (H1) holds, then $\mathcal{J}$ is positive and strictly increasing.
\end{lemma}

\begin{proof}
    Let $\lambda> -\lambda_1$ and $u \in \mathcal{N}_{\lambda}(\Omega)$.  By Lemma \ref{Lemma0}-(2) and the fact that $u \in \mathcal{N}_{\lambda}(\Omega)$, we have
    \begin{equation}\label{Jpositive}
        J_{\lambda}(u) = \frac{1}{2}\|u\|^2_{\lambda} - \int_{\Omega} F(x,u)\,dx = \int_{\Omega} \Big[ \frac{1}{2} f(x,u)u - F(x,u) \Big]\,dx > 0.
    \end{equation}
    Taking the infimum for $u\in\mathcal{N}_{\lambda}(\Omega)$ proves that $\mathcal{J}(\lambda) \geq 0$ for $\lambda > -\lambda_1$.

    Now, let $-\lambda_1<\lambda < \lambda'$. For every $u \in \mathcal{N}_{\lambda'}(\Omega)$, there exists $t(\lambda,u) > 0$ such that $t(\lambda,u) u \in \mathcal{N}_{\lambda}(\Omega)$. 
    As $\lambda < \lambda'$, we have that $\|u\|^2_{\lambda} < \|u\|^2_{\lambda'}$. Therefore, using Lemma \ref{LemmaA1}-(3),   
    \begin{align*}
        \mathcal{J}(\lambda) &\leq J_{\lambda}(t(\lambda,u)u) = \frac{t(\lambda,u)^2}{2}\|u\|^2_{\lambda} - \int_{\Omega} F(x,t(\lambda,u)u) \,dx \\
        &< \frac{t(\lambda,u)^2}{2}\|u\|^2_{\lambda'} - \int_{\Omega} F(x,t(\lambda,u)u) \,dx = J_{\lambda'}(t(\lambda,u)u) \leq J_{\lambda'}(u). 
    \end{align*}
    Hence, passing to the infimum over $u\in\mathcal{N}_{\lambda'}(\Omega)$ yields $\mathcal{J}(\lambda) \leq \mathcal{J}(\lambda')$.

    Assume now (H1). Taking for $u$ an action ground state for $\lambda$ in \eqref{Jpositive} gives $\mathcal{J}(\lambda)=J_\lambda(u)>0$. Taking for $u$ an action ground state for $\lambda'$ in the above chain of inequalities, which contains a strict inequality, gives $\mathcal{J}(\lambda)<J_{\lambda'}(u)=\mathcal{J}(\lambda')$.
\end{proof}

\begin{remark}
\label{norm_equiv}
Directly from the definition of $\lambda_1 >0$, see \eqref{Norma L^2}, we have, for all $u\in X$,
\begin{equation*}
(1+\min(0, \frac{\lambda}{\lambda_1}))\|u\|^2\leq \|u\|_{\lambda}^2 \leq (1+\max(0, \frac{\lambda}{\lambda_1}))\|u\|^2.
\end{equation*}
In particular, the equivalence between $\|\cdot\|$ and $\|\cdot\|_{\lambda}$
is uniform when $\lambda$ ranges over a compact subset of $(-\lambda_1, +\infty)$. 
\end{remark}

We now establish a lower bound on the norm of the elements of $\mathcal{N}_{\lambda}(\Omega)$, uniform for $\lambda$ in compact sets, which also shows that $\mathcal{J}>0$.

\begin{proposition}
\label{pag5}
    Assume (X1) and (f1)--(f6). Then, for every compact set $K \subset (-\lambda_1,+\infty)$, there exists $\rho = \rho(K) > 0$ such that, for every $\lambda \in K$ and every $w \in X$ with $\|w\|_\lambda\leq\rho$, we have
    \begin{equation}\label{pag5:small}
        \int_{\Omega} f(x,w(x))w(x)\,dx\leq\frac34\|w\|_{\lambda}^2 .
    \end{equation}
    Consequently, for every $\lambda\in K$:
    \begin{enumerate}[label=\textup{(\roman*)}]
    \item $\|u\|_\lambda>\rho$ for every $u\in\mathcal{N}_{\lambda}(\Omega)$;
    \item $J_\lambda(w)\geq\frac18\|w\|_\lambda^2$ for every $w\in X$ with $\|w\|_\lambda\leq\rho$; in particular, $\mathcal{J}(\lambda)\geq\frac{\rho^2}{8}>0$.
    \end{enumerate}
\end{proposition}

\begin{proof}
By (X1) and Remark \ref{norm_equiv}, there exist $C_2>0$ and $C_p>0$ such that, for all $\lambda \in K$ and all $u\in X$, $\|u\|_{L^2} \leq C_2 \|u\|_{\lambda}$ and
$\|u\|_{L^p} \leq C_p \|u\|_{\lambda}$.
\medbreak

Let us first prove \eqref{pag5:small}. Assume by contradiction that, for every $n\in \N$, there exist $\lambda_n \in K$ and
$u_n\in X$ with $\|u_n\|_{\lambda_n}\leq \frac1n$ and $\displaystyle\int_{\Omega} f(x,u_n(x))u_n(x)\,dx>\frac34\|u_n\|_{\lambda_n}^2$. By the above considerations, this implies that $u_n\to 0$ in $L^2(\Omega)$ and in $L^p(\Omega)$ and hence, up to a subsequence, that $u_n(x)\to 0$ a.e.\ in $\Omega$ and that there exists $h_p\in L^p(\Omega)$ such that, for a.e.\ $x\in \Omega$ and all $n\in \N$, we have
$|u_n(x)|\leq h_p(x)$.
\medbreak

Observe that, by (f3), there exists $\delta>0$ such that, for a.e.\ $x\in\Omega$ and all $|s|\leq \delta$,
\begin{equation*}
f(x,s)s\leq \frac{1}{2C_2^2} s^2.
\end{equation*}
Hence, for all $n\in \N$,
\begin{equation*}
\begin{array}{rcl}
\displaystyle
\int_{\Omega} f(x,u_n(x))u_n(x) \,dx
&=&
\displaystyle
\int_{|u_n(x)|< \delta} f(x,u_n(x))u_n(x) \,dx
+
\int_{|u_n(x)|\geq \delta} \frac{f(x,u_n(x))}{ u_n(x)}u_n^2(x) \,dx
\\[2mm]
&\leq& 
\displaystyle
\frac{1}{2C_2^2}  \int_{|u_n(x)|\leq \delta} |u_n(x)|^2\,dx
+
\int_{|u_n(x)|\geq \delta} \Big(\frac{f(x,u_n(x))}{u_n(x)}\Big)^+u_n^2(x) \,dx
\\[2mm]
&\leq& 
\displaystyle
\Big(\frac12 +C_p^2\,\Big\|\chi_{\{|u_n|\geq \delta\}} \Big(\frac{f(\cdot,u_n)}{u_n}\Big)^+\Big\|_{L^{\frac{p}{p-2}}}\Big)\|u_n\|_{\lambda_n}^2,
\end{array}
\end{equation*}
where $r^+:=\max\{r,0\}$ denotes the positive part of $r\in\R$.
As, for a.e.\ $x\in \Omega$, 
\begin{equation*}
0\leq\chi_{\{|u_n(x)|\geq \delta\}}(x) \Big(\frac{f(x,u_n(x))}{u_n(x)}\Big)^+ \leq \chi_{\{|u_n(x)|\geq \delta\}}(x) \frac{|f(x,u_n(x))|}{\delta} \to0 
\end{equation*} 
and, by \eqref{f2:ratio}, since the right-hand side of \eqref{f2:ratio} is nonnegative and $1\leq\delta^{2-p}|s|^{p-2}$ for $|s|\geq\delta$,
\begin{equation*}
\chi_{\{|u_n(x)|\geq \delta\}}(x) \Big(\frac{f(x,u_n(x))}{u_n(x)}\Big)^+ \leq 
   2a_1(\delta^{2-p}+1)h_p^{p-2}(x) + (a_1+1)\,b_3(x),
\end{equation*}
with $2a_1(\delta^{2-p}+1)h_p^{p-2} + (a_1+1)\,b_3 \in L^{\frac{p}{p-2}}(\Omega)$, we deduce, by dominated convergence, that, for $n$ large enough, 
\begin{equation*}
\int_{\Omega} f(x,u_n(x))u_n(x) \,dx
\leq \frac34 \|u_n\|_{\lambda_n}^2.
\end{equation*}
This contradicts the choice of $u_n$ and proves \eqref{pag5:small}.
\medbreak

Let now $\lambda\in K$. If $u\in\mathcal{N}_{\lambda}(\Omega)$, then $u\neq0$ and $\int_{\Omega} f(x,u(x))u(x)\,dx=\|u\|_{\lambda}^2>\frac34\|u\|_{\lambda}^2$, so that $\|u\|_\lambda>\rho$ by \eqref{pag5:small}. This proves (i).

Let $w\in X$ with $\|w\|_\lambda\leq\rho$. For every $t\in(0,1]$, we have $\|tw\|_\lambda\leq\rho$ and hence, by \eqref{pag5:small},
\begin{equation*}
\frac{d}{dt}J_\lambda(tw)=J_\lambda'(tw)[w]=\frac1t\Big(\|tw\|_\lambda^2-\int_{\Omega} f(x,tw(x))tw(x)\,dx\Big)\geq\frac t4\|w\|_\lambda^2 .
\end{equation*}
As $J_\lambda(0)=0$, integrating over $t\in[0,1]$ gives $J_\lambda(w)\geq\frac18\|w\|_\lambda^2$. Finally, if $u\in\mathcal{N}_{\lambda}(\Omega)$, Lemma~\ref{LemmaA1}-(3) gives $J_\lambda(u)\geq J_\lambda\big(\rho u/\|u\|_\lambda\big)\geq\frac{\rho^2}{8}$, and taking the infimum over $u\in\mathcal{N}_{\lambda}(\Omega)$ yields $\mathcal{J}(\lambda)\geq\frac{\rho^2}{8}$. This proves (ii).
\end{proof}

Next, we give two alternative characterizations of $\mathcal{J}(\lambda)$ which may be easier to handle in some applications. We adapt here the arguments of \cite[Theorem 4.2]{Wi} and \cite[Remark 11]{SzWe}. 

\begin{proposition}
\label{MP}
Assume \textup{(X1)} and \textup{(f1)--(f6)}, and let
$\lambda \in (-\lambda_1, +\infty)$. Define
\begin{equation*}
  c(\lambda) := \inf_{u \in X \setminus \{0\}} \max_{t \geq 0}
  J_{\lambda}(tu)
\end{equation*}
and
\begin{equation*}
  c_{\mathrm{mp}}(\lambda)
  := \inf_{\gamma \in \Gamma_\lambda} \max_{t \in [0,1]} J_{\lambda}(\gamma(t)),
\end{equation*}
where
\begin{equation*}
  \Gamma_\lambda := \bigl\{ \gamma \in C([0,1], X) \bigm|
  \gamma(0) = 0 \text{ and } J_{\lambda}(\gamma(1)) < 0 \bigr\}.
\end{equation*}
Then, we have
\begin{equation*}
c_{\mathrm{mp}}(\lambda) = c(\lambda) = {\mathcal J}(\lambda).
\end{equation*}
\end{proposition}

\begin{proof}
For every $u\in X\setminus\{0\}$, by Lemma~\ref{LemmaA1},
 $\max_{t\geq0}J_\lambda(tu)=J_\lambda(t(\lambda,u)u)$ and, taking the infimum over $u\in X\setminus\{0\}$, we obtain $c(\lambda)={\mathcal J}(\lambda)$.

Let us prove that $c_{\mathrm{mp}}(\lambda) \leq c(\lambda)$. Let $u\in X\setminus\{0\}$. By Lemma \ref{Lemma0}-(3),
\begin{equation*}
J_\lambda(tu)=t^2\Big(\frac12\|u\|^2_\lambda-\frac{1}{t^2}\int_\Omega F(x,tu)\,dx\Big)\to-\infty\qquad\text{as } t\to+\infty,
\end{equation*}
so that there exists $T>0$ with $J_\lambda(Tu)<0$. The path $\gamma(s):=sTu$, $s\in[0,1]$, belongs to $\Gamma_\lambda$ and satisfies $\max_{s\in[0,1]}J_\lambda(\gamma(s))\leq\max_{t\geq0}J_\lambda(tu)$. Taking the infimum over $u$ yields $c_{\mathrm{mp}}(\lambda) \leq c(\lambda)$.

Finally, let us prove that ${\mathcal J}(\lambda) \leq c_{\mathrm{mp}}(\lambda)$. By Proposition~\ref{pag5}-(i) applied with $K=\{\lambda\}$, there exists $C>0$ such that, every $v\in\mathcal{N}_{\lambda}(\Omega)$ satisfies  $\|v\|_{\lambda}\geq C$. 

On the other hand, recall that, by Lemma \ref{LemmaA1}-(1)-(4), for every $v\in X\setminus\{0\}$,
\begin{equation}\label{MP:claim1}
J_\lambda'(v)[v]< 0 \mbox{ if and only if }t(\lambda, v)< 1,\quad\mbox{ and }\quad J_\lambda'(v)[v]> 0 \mbox{ if and only if }t(\lambda, v)> 1.
\end{equation}
Applying \eqref{MP:claim1} to $sv$, for which $t(\lambda,sv)=t(\lambda,v)/s$, we see that $s\mapsto J_\lambda(sv)$ is increasing on $[0,t(\lambda,v)]$. Moreover, if $\|v\|_\lambda<C$, then $t(\lambda,v)>1$, as $\|t(\lambda,v)v\|_\lambda\geq C$. As $J_\lambda(0)=0$, we deduce from \eqref{MP:claim1} that, for every $v\in X\setminus\{0\}$,
\begin{equation}\label{MP:claim}
J_\lambda(sv)\geq0 \ \text{ for all } s\in[0,t(\lambda,v)] \qquad\text{and}\qquad J_\lambda'(v)[v]>0 \ \text{ if } \|v\|_\lambda<C .
\end{equation}

Let $\gamma\in\Gamma_\lambda$ and set $g(s):=J'_\lambda(\gamma(s))[\gamma(s)]$, a continuous function on $[0,1]$. 

Since $J_\lambda(\gamma(1))<0$, the first part of \eqref{MP:claim} gives $t(\lambda,\gamma(1))<1$, hence $g(1)<0$ by \eqref{MP:claim1}
, and the second part of \eqref{MP:claim} gives $\|\gamma(1)\|_\lambda\geq C$. As $\gamma(0)=0$, the number
\begin{equation*}
s_1:=\sup\big\{s\in[0,1] : \|\gamma(s)\|_\lambda\leq C/2\big\}
\end{equation*}
satisfies $s_1<1$ and, by continuity, $\|\gamma(s_1)\|_\lambda=C/2$, so that $g(s_1)>0$ by \eqref{MP:claim}. By the intermediate value theorem, there exists $s_0\in(s_1,1)$ with $g(s_0)=0$. Since $s_0>s_1$, the definition of $s_1$ gives $\|\gamma(s_0)\|_\lambda>C/2$, so that $\gamma(s_0)\neq0$ and $\gamma(s_0)\in\mathcal{N}_{\lambda}(\Omega)$, and therefore
\begin{equation*}
\max_{t\in[0,1]}J_\lambda(\gamma(t))\geq J_\lambda(\gamma(s_0))\geq{\mathcal J}(\lambda).
\end{equation*}
Taking the infimum over $\gamma\in\Gamma_\lambda$ gives ${\mathcal J}(\lambda) \leq c_{\mathrm{mp}}(\lambda)$.
\end{proof}

We end this subsection by showing that our action ground states are indeed solutions. This is an expected result, essentially contained in \cite{SzWe}, but since our assumptions are not completely identical and for the sake of completeness, we provide its proof. 

\begin{proposition}
\label{AGS critical}
Assume (X1) together with (f1)--(f6). Let $\lambda>-\lambda_1$ and $u$ be an action ground state for $\lambda$. Then $J_\lambda'(u)=0$, that is,
\begin{equation*}
(u,v)_\lambda = \int_\Omega f(x,u)v\,dx \qquad\text{for all } v\in X,
\end{equation*}
i.e.\ $u$ is a weak solution of \eqref{eq:main} in the sense of \eqref{eq:main-weak}.
\end{proposition}

\begin{proof}
Assume by contradiction that $J_\lambda'(u)\neq0$. By continuity of $J'_\lambda$, there exist $v\in X$, $\eta>0$ and $\delta\in(0,1)$ such that
\begin{equation*}
J_\lambda'(s(u+\tau v))[v]\leq-\eta\qquad\text{for all } s\in[1-\delta,1+\delta] \text{ and } \tau\in[0,\delta].
\end{equation*}

As $u\in\mathcal{N}_\lambda(\Omega)$, we have $t(\lambda,su)=1/s$ for every $s>0$. Hence, by Lemma \ref{LemmaA1}-(1)-(4), $J_\lambda'(su)[su]$ is positive for $s=1-\delta$ and negative for $s=1+\delta$. By continuity of $J'_\lambda$, we can fix $\sigma\in(0,\delta]$ so small that $u+\sigma v\neq0$ and
\begin{equation*}
J_\lambda'\big((1+\delta)(u+\sigma v)\big)\big[(1+\delta)(u+\sigma v)\big]<0<J_\lambda'\big((1-\delta)(u+\sigma v)\big)\big[(1-\delta)(u+\sigma v)\big].
\end{equation*}
By Lemma \ref{LemmaA1}-(4) applied to $(1\pm\delta)(u+\sigma v)$, the number $t_\sigma:=t(\lambda,u+\sigma v)$ belongs to $(1-\delta,1+\delta)$.

Since $t_\sigma(u+\sigma v)\in\mathcal{N}_\lambda(\Omega)$ and, by Lemma \ref{LemmaA1}-(3), $J_\lambda(t_\sigma u)\leq J_\lambda(u)$, we obtain
\begin{align*}
\mathcal{J}(\lambda)\leq J_\lambda\big(t_\sigma(u+\sigma v)\big)
&=J_\lambda(t_\sigma u)+t_\sigma\int_0^\sigma J_\lambda'\big(t_\sigma(u+\tau v)\big)[v]\,d\tau\\
&\leq J_\lambda(u)-\eta\,\sigma\, t_\sigma<J_\lambda(u)=\mathcal{J}(\lambda),
\end{align*}
a contradiction. Hence $J_\lambda'(u)=0$.
\end{proof}

\subsection{Information on the set \texorpdfstring{$M(\Omega)$}{M(Ω)}}
\label{sec:Existence}

In this subsection we give information on the set of masses $M(\Omega)$ defined in \eqref{M}. The main ingredients of the proofs are inspired by \cite{DeDoGaSe, DoSeTi}. First we have

\begin{proposition}
\label{Prop2.8}
Assume (X1) and (f1)--(f6). For $\lambda>-\lambda_1$, define
    \begin{equation*}
        Q(\lambda) := \{ \|u\|^2_{L^2} : u \in \mathcal{N}_{\lambda}(\Omega) \text{ such that } \mathcal{J}(\lambda) = J_{\lambda}(u) \},
    \end{equation*}
     the set of masses of action ground states for $\lambda$. If $Q(\lambda)\neq\emptyset$, i.e.\ if an action ground state for $\lambda$ exists, then
    \begin{equation*}
        \limsup_{\varepsilon \rightarrow 0^+} \frac{\mathcal{J}(\lambda+\varepsilon)-\mathcal{J}(\lambda)}{\varepsilon} \leq \frac{1}{2} \inf Q(\lambda) \leq \frac{1}{2} \sup Q(\lambda) \leq \liminf_{\varepsilon \rightarrow0^-} \frac{\mathcal{J}(\lambda+\varepsilon)-\mathcal{J}(\lambda)}{\varepsilon}.
    \end{equation*}
\end{proposition}

\begin{proof}
    Let $\lambda > -\lambda_1$ and $u \in \mathcal{N}_{\lambda}(\Omega)$ be an action ground state for $\lambda$. For $\varepsilon>-\lambda_1-\lambda$, by Lemma \ref{LemmaA1}-(1), there exists a number $t(\lambda+\varepsilon,u) > 0$ such that $t(\lambda+\varepsilon,u)u\in \mathcal{N}_{\lambda+\varepsilon}(\Omega)$. Then, we have, using Lemma \ref{LemmaA1}-(3),
    \begin{align*}
        \mathcal{J}(\lambda+\varepsilon)-\mathcal{J}(\lambda) &= \inf_{v \in \mathcal{N}_{\lambda+\varepsilon}(\Omega)}J_{\lambda+\varepsilon}(v) - J_{\lambda}(u) \\
        &\leq J_{\lambda+\varepsilon}(t(\lambda+\varepsilon,u)u) - J_{\lambda}(u) \\
        &= J_{\lambda}(t(\lambda+\varepsilon,u)u) + \frac{\varepsilon}{2}t(\lambda+\varepsilon,u)^2\|u\|^2_{L^2} - J_{\lambda}(u) \\
        &\leq \frac{\varepsilon}{2}t(\lambda+\varepsilon,u)^2 \|u\|^2_{L^2}.
    \end{align*}
    As, by Lemma \ref{LemmaA1}-(2), $t(\cdot,u)$ is continuous in $(-\lambda_1,+\infty)$, we have that $\displaystyle\lim_{\varepsilon\to0}t(\lambda+\varepsilon,u)= t(\lambda,u) = 1$. 
    This implies that, for every action ground state $u$ for $\lambda$,
    \begin{equation*}
        \limsup_{\varepsilon \rightarrow 0^+} \frac{\mathcal{J}(\lambda+\varepsilon)-\mathcal{J}(\lambda)}{\varepsilon} \leq \frac{1}{2}\|u\|^2_{L^2}\leq  \liminf_{\varepsilon \rightarrow 0^-} \frac{\mathcal{J}(\lambda + \varepsilon)-\mathcal{J}(\lambda)}{\varepsilon}.
    \end{equation*}
    Since this is true for all action ground states for $\lambda$, we obtain the result.
 \end{proof}

\begin{remark}
    Note that $\displaystyle M(\Omega) = \bigcup_{\lambda > -\lambda_1} Q(\lambda)$.
\end{remark}

\begin{remark}
Recall that, by the properties of the Dini derivatives of monotone functions (see for example \cite[Appendix I]{RoHaLa}), $\mathcal{J}$ is differentiable at a.e.\ $\lambda\in (-\lambda_1,+\infty)$, with a locally integrable derivative.  This does not exclude that, for some $\lambda \in (-\lambda_1,+\infty)$,
\begin{equation*}
\liminf_{\varepsilon \rightarrow0^-} \frac{\mathcal{J}(\lambda+\varepsilon)-\mathcal{J}(\lambda)}{\varepsilon}=+\infty.
\end{equation*}
At every $\lambda$ where $\mathcal{J}$ is differentiable, hence for a.e.\ $\lambda>-\lambda_1$, Proposition \ref{Prop2.8} shows that all action ground states for $\lambda$, if any, have the same mass $2\mathcal{J}'(\lambda)$; in particular, if an action ground state for $\lambda$ exists, for instance under (H1), then $2\mathcal{J}'(\lambda)\in M(\Omega)$.
\end{remark}

We can now prove Theorem \ref{Theorem3.1L}.

\begin{proof}[Proof of Theorem \ref{Theorem3.1L}]
By Lemma \ref{Lemma 3.1}, we know that $\underline\mu\geq0$.
Fix $\mu\in(\underline{\mu},\overline{\mu})$. 
Define the function $h_{\mu}: [\underline{\lambda},\overline{\lambda}] \rightarrow \R$ as
    \begin{equation*}
        h_{\mu}(\lambda) = \mathcal{J}(\lambda) - \frac{\mu}{2}\lambda.
    \end{equation*}
    where, in case $\underline{\lambda}=a$, we set $\mathcal{J}(\underline{\lambda})=\lim_{\lambda\to \underline{\lambda}^+} \mathcal{J}(\lambda)$. This limit exists and is finite by Lemma \ref{Lemma 3.1}.
    
As (H2) holds on $(a,c)$, $h_{\mu}$ is continuous. Hence it has a global minimum point $\widetilde{\lambda} \in [\underline{\lambda},\overline{\lambda}]$. Let us prove that $\widetilde{\lambda} \in (\underline{\lambda},\overline{\lambda})$.

Since $\underline{\mu}<\mu$, by definition of $\liminf$, there exists a sequence $\{\underline{\lambda}_n\}_n\subset(\underline{\lambda},\overline{\lambda})$ with $\underline{\lambda}_n\to\underline{\lambda}$ such that $\mathcal{J}(\underline{\lambda}_n)-\mathcal{J}(\underline{\lambda})<\frac{\mu}{2}(\underline{\lambda}_n-\underline{\lambda})$, that is, $h_{\mu}(\underline{\lambda}_n)<h_{\mu}(\underline{\lambda})$. This shows that $\widetilde{\lambda}\neq\underline{\lambda}$.

In the same way, since $\overline{\mu}>\mu$, by definition of $\limsup$, there exists a sequence $\{\overline{\lambda}_n\}_n\subset(\underline{\lambda},\overline{\lambda})$ with $\overline{\lambda}_n\to\overline{\lambda}$ such that $\mathcal{J}(\overline{\lambda}_n)-\mathcal{J}(\overline{\lambda})<\frac{\mu}{2}(\overline{\lambda}_n-\overline{\lambda})$, that is, $h_{\mu}(\overline{\lambda}_n)<h_{\mu}(\overline{\lambda})$. This shows that $\widetilde{\lambda}\neq\overline{\lambda}$.

    Therefore, $\widetilde{\lambda} \in (\underline{\lambda},\overline{\lambda})\subset(a,c)$ and,  for every $|\varepsilon|$ small enough, using again the minimality of $\widetilde{\lambda}$,
    \begin{equation*}
      \mathcal{J}(\widetilde{\lambda}+\varepsilon)-\mathcal{J}(\widetilde{\lambda}) - 
      \frac{\mu}{2}\varepsilon =
     h_{\mu}(\widetilde{\lambda}+\varepsilon)-h_{\mu}(\widetilde{\lambda})\geq 0.
    \end{equation*}
    This implies that
    \begin{equation*}
        \limsup_{\varepsilon \rightarrow0^-} \frac{\mathcal{J}(\widetilde{\lambda}+\varepsilon)-\mathcal{J}(\widetilde{\lambda})}{\varepsilon} \leq \frac{\mu}{2}
\leq         \liminf_{\varepsilon \rightarrow 0^+} \frac{\mathcal{J}(\widetilde{\lambda}+\varepsilon)-\mathcal{J}(\widetilde{\lambda})}{\varepsilon}.
    \end{equation*}

    As $\widetilde{\lambda}\in(a,c)$ and (H1) holds on $(a,c)$, an action ground state for $\widetilde{\lambda}$ exists, i.e.\ $Q(\widetilde{\lambda})\neq\emptyset$. Hence the above inequalities, coupled with Proposition~\ref{Prop2.8}, give
\begin{align*}
\frac{\mu}{2}
&\leq\liminf_{\varepsilon\to0^+}\frac{\mathcal{J}(\widetilde{\lambda}+\varepsilon)-\mathcal{J}(\widetilde{\lambda})}{\varepsilon}
\leq\limsup_{\varepsilon\to0^+}\frac{\mathcal{J}(\widetilde{\lambda}+\varepsilon)-\mathcal{J}(\widetilde{\lambda})}{\varepsilon}
\leq\frac12\inf Q(\widetilde{\lambda})
\\
&\leq\frac12\sup Q(\widetilde{\lambda})
\leq\liminf_{\varepsilon\to0^-}\frac{\mathcal{J}(\widetilde{\lambda}+\varepsilon)-\mathcal{J}(\widetilde{\lambda})}{\varepsilon}
\leq\limsup_{\varepsilon\to0^-}\frac{\mathcal{J}(\widetilde{\lambda}+\varepsilon)-\mathcal{J}(\widetilde{\lambda})}{\varepsilon}
\leq\frac{\mu}{2}.
\end{align*}
Hence all these quantities are equal to $\frac{\mu}{2}$: $\mathcal{J}$ is differentiable at $\widetilde{\lambda}$ with $\mathcal{J}'(\widetilde{\lambda})=\frac{\mu}{2}$ and, as $Q(\widetilde{\lambda})\neq\emptyset$, $Q(\widetilde{\lambda})=\{\mu\}$. Thus every action ground state for $\widetilde{\lambda}$ has mass $\mu$, and $\mu \in M(\Omega)$.
\end{proof} 

\begin{remark}
In case $a>-\lambda_1$, we have ${\mathcal J}(a)= \lim_{\lambda\to a^+} \mathcal{J}(\lambda)$. This is due to the monotonicity of ${\mathcal J}$ and to Proposition \ref{subContinuity}.
\end{remark}

Making use of Theorem \ref{Theorem3.1L}, we now establish Theorems \ref{Theorem3.1} and \ref{Theorem3.2} where the assumptions $(A_0)$ and $(A_{\infty})$ come into play. We shall use the following classical facts on Dini derivatives of continuous functions, see for example \cite[Appendix I]{RoHaLa}: if $\varphi:[\alpha,\beta]\to\R$ is continuous and $m$, $K\in\R$, then
\begin{equation}
\label{Dini}
\begin{array}{l}
\displaystyle \limsup_{\varepsilon\to0^+}\frac{\varphi(\lambda+\varepsilon)-\varphi(\lambda)}{\varepsilon}\geq m \ \text{ for all } \lambda\in(\alpha,\beta) \ \Longrightarrow\ \varphi(\beta)-\varphi(\alpha)\geq m(\beta-\alpha),
\\[4mm]
\displaystyle \liminf_{\varepsilon\to0^-}\frac{\varphi(\lambda+\varepsilon)-\varphi(\lambda)}{\varepsilon}\leq K \ \text{ for all } \lambda\in(\alpha,\beta) \ \Longrightarrow\ \varphi(\beta)-\varphi(\alpha)\leq K(\beta-\alpha).
\end{array}
\end{equation}
Recall also that the limit $\mathcal{J}(-\lambda_1):=\lim_{\lambda\to-\lambda_1^+}\mathcal{J}(\lambda)\geq0$ exists and  ($A_0$) implies $\mathcal{J}(-\lambda_1)=0$.

\begin{proof}[Proof of Theorem~\ref{Theorem3.1}]
Define 
    \begin{equation*}
        \mu^*= 2\sup_{\lambda \in ( -\lambda_1, + \infty)} D^-\mathcal{J}(\lambda).
    \end{equation*}
Observe that, by (H1) and Proposition~\ref{Prop2.8}, we know that $ \mu^*>0$.
    \medbreak
 
 \noindent{\it Step 1: $M(\Omega)\subset (0,\mu^*]$.}
    \medbreak
 		
If $\mu$ is the mass of an action ground state $u$ for some $\lambda$,
by Proposition~\ref{Prop2.8},
    \begin{equation*}
        \mu \leq \sup Q(\lambda) \leq 2 \liminf_{\varepsilon \rightarrow 0^-} \frac{\mathcal{J}(\lambda+\varepsilon)-\mathcal{J}(\lambda)}{\varepsilon} \leq 2D^-\mathcal{J}(\lambda) \leq \mu^*.
    \end{equation*}
This proves Step 1.
    \medbreak
 
 \noindent{\it Step 2: $M(\Omega)\supset (0,\mu^*)$.}
    \medbreak

 Let $\mu\in(0,\mu^*)$.  We apply Theorem \ref{Theorem3.1L} with $a=-\lambda_1$, $c = + \infty$, $\underline{\lambda}=-\lambda_1$ and $\overline{\lambda}>-\lambda_1$ such that $2D^-\mathcal{J}(\overline{\lambda})>\mu$. Observe that the assumption $(A_0)$ means that $\underline\mu=0$. The Step follows.
\medbreak
 
 \noindent{\it Step 3: Proof of \eqref{mu sup}.}
    \medbreak
    
We may assume $\mu^*<+\infty$. As $D^-\mathcal{J}\leq\frac{\mu^*}{2}$ on $(-\lambda_1,+\infty)$, we deduce from \eqref{Dini} that, for $-\lambda_1<\lambda'<\lambda$, $\mathcal{J}(\lambda)-\mathcal{J}(\lambda')\leq\frac{\mu^*}{2}(\lambda-\lambda')$. Letting $\lambda'\to-\lambda_1$ and using $\mathcal{J}(-\lambda_1)=0$, we obtain, for all $\lambda>-\lambda_1$,
    \begin{equation*}
     \mathcal{J}(\lambda)\leq \frac{\mu^*}{2}(\lambda+\lambda_1).
    \end{equation*}
		This implies in particular the first inequality in \eqref{mu sup}. The second one holds since, by Proposition \ref{pag5}-(ii), $\mathcal{J}>0$ on $(-\lambda_1,+\infty)$. 
\end{proof}

\begin{proof}[Proof of Theorem~\ref{Theorem3.2}]
Define 
\begin{equation*}
 \mu_*= 2 \inf_{\lambda \in (-\lambda_1, + \infty)}D_+\mathcal{J}(\lambda).
\end{equation*}

Since $\mathcal{J}$ is nondecreasing, $D_+\mathcal{J}\geq 0$ and, by (H1) and Proposition~\ref{Prop2.8}, we know that $0\leq \mu_*<+\infty$.
    \medbreak
 
 \noindent{\it Step 1: $M(\Omega)\subset [\mu_*,+\infty)$.}
    \medbreak
    
If $\mu$ is the mass of an action ground state $u$ for $\lambda$, by Proposition~\ref{Prop2.8},
    \begin{equation*}
\mu_*\leq 2  D_+\mathcal{J}(\lambda) \leq 2\limsup_{\varepsilon \rightarrow 0^+} \frac{\mathcal{J}(\lambda+\varepsilon)-\mathcal{J}(\lambda)}{\varepsilon} \leq \inf Q(\lambda)\leq         \mu.
    \end{equation*}
This proves Step 1.
    \medbreak
 
 \noindent{\it Step 2: $M(\Omega)\supset (\mu_*,+\infty)$.}
    \medbreak
    
    Let $\mu\in  (\mu_*,+\infty)$. By definition of $\mu_*$, there exists 
    $\underline\lambda \in (-\lambda_1,+\infty)$ such that $2 D_+{\mathcal J}(\underline\lambda)<\mu$.
Moreover there exists $\overline \lambda\in (\underline\lambda,+\infty)$ such that $2D^-{\mathcal J}(\overline\lambda)>\mu$.  Otherwise, by \eqref{Dini},  for all $\lambda>\underline\lambda$, $\mathcal{J}(\lambda)\leq\mathcal{J}(\underline\lambda)+\frac{\mu}{2}(\lambda-\underline\lambda)$, which contradicts ($A_\infty$). We conclude that $\mu\in M(\Omega)$ by applying Theorem \ref{Theorem3.1L}. This implies that  $(\mu_*, + \infty) \subset M(\Omega).$
    \medbreak
 
 \noindent{\it Step 3: Proof of \eqref{mu inf}.}
    \medbreak
    
As $D_+\mathcal{J}\geq\frac{\mu_*}{2}$ on $(-\lambda_1,+\infty)$, we deduce from \eqref{Dini} that, for $-\lambda_1<\lambda'<\lambda$, $\mathcal{J}(\lambda)-\mathcal{J}(\lambda')\geq\frac{\mu_*}{2}(\lambda-\lambda')$. Letting $\lambda'\to-\lambda_1$, we obtain, for all $\lambda>-\lambda_1$,
    \begin{equation*}
2 \mathcal{J}(\lambda)\geq 2 \mathcal{J}(-\lambda_1) + \mu_*(\lambda+\lambda_1)\geq  \mu_*(\lambda+\lambda_1).
    \end{equation*}
This implies in particular \eqref{mu inf}.
\end{proof}

\begin{proof}[Proof of Corollary \ref{keycorollary}]
If $(A_\infty)$ holds, then $\sup_{\lambda>-\lambda_1}\mathcal{J}(\lambda)/(\lambda+\lambda_1)=+\infty$, so that $\mu^*$ given by Theorem \ref{Theorem3.1} satisfies $\mu^*=+\infty$ by \eqref{mu sup} and Theorem \ref{Theorem3.1}  implies that $M(\Omega)=(0,+\infty)$.
\end{proof}

We end this subsection by the following observations.

\begin{lemma}\label{lem:AR}
Assume (X1) and (f1)--(f6), as well as the following Ambrosetti--Rabinowitz condition: there exists $q>2$ such that, for a.e.\ $x\in\Omega$ and all $s\in\R$,
\begin{equation*}
F(x,s)\leq\frac1q f(x,s)s.
\end{equation*}
Then, for all $\lambda>-\lambda_1$ and all $u\in\mathcal{N}_\lambda(\Omega)$,
\begin{equation*}
(\lambda+\lambda_1)\|u\|^2_{L^2}\leq\frac{2q}{q-2}\,J_\lambda(u).
\end{equation*}
In particular, (f8) holds with $C_\lambda=\frac{2q}{(q-2)(\lambda+\lambda_1)}$.
\end{lemma}

\begin{proof}
For $\lambda>-\lambda_1$ and $u \in \mathcal{N}_{\lambda}(\Omega)$, we have, by \eqref{Norma L^2},
        \begin{equation*}
        \begin{array}[b]{rcl}
        \displaystyle
        J_{\lambda}(u)&=&\displaystyle\frac12 \int_{\Omega} f(x,u(x))u(x)\,dx-\int_{\Omega}F(x,u(x))\,dx \\[3mm]
        &\geq& \displaystyle\Big(\frac12-\frac1q\Big) \int_{\Omega} f(x,u(x))u(x)\,dx
        = \displaystyle\Big(\frac12-\frac1q\Big) \|u\|^2_{\lambda}
\geq \Big(\frac12-\frac1q\Big) (\lambda+\lambda_1)\|u\|^2_{L^2}.
        \end{array}
        \qedhere
        \end{equation*}
\end{proof}

\begin{proposition}
      \label{A01}
Under the assumptions of Theorem \ref{Theorem3.1}, suppose that
\begin{equation*}
\sup_{\lambda\in(-\lambda_1,+\infty)} \frac{{\mathcal J}(\lambda)}{\lambda+\lambda_1}<+\infty
\end{equation*}
and that there exists $\overline C >0$ such that, for all $\lambda > -\lambda_1$ and all $u \in \mathcal{N}_{\lambda}(\Omega)$, we have
\begin{equation}
\label{AR}
(\lambda+\lambda_1) \|u\|^2_{L^2} \leq \overline C J_{\lambda}(u).
\end{equation}
Then
\begin{equation*}
0<\mu^*\leq \overline C \sup_{\lambda\in(-\lambda_1,+\infty)} \frac{{\mathcal J}(\lambda)}{\lambda+\lambda_1}<+\infty.
\end{equation*}

Moreover, by Lemma \ref{lem:AR}, the condition \eqref{AR} holds, with $\overline C=\frac{2q}{q-2}$, if $f$ satisfies the Ambrosetti--Rabinowitz condition stated there.
\end{proposition}

\begin{proof}
If $\mu\in M(\Omega)$ is the mass of an action ground state $u$ for some $\lambda>-\lambda_1$, then, by \eqref{AR},
$\mu=\|u\|^2_{L^2}\leq \overline C\,\mathcal{J}(\lambda)/(\lambda+\lambda_1)$, and the first statement follows since $\mu^*=\sup M(\Omega)$ by Theorem \ref{Theorem3.1}.
\end{proof}

\subsection{Existence of action ground states}
\label{sec:Existence of ground states}

In this subsection, under the compactness condition
\begin{enumerate}
    \item[{\bf(f7)}] if $\{u_n\}_{n}\subset X$ is a sequence such that $u_n \rightharpoonup u$ in  $X$, then
    \begin{equation*}
        \int_{\Omega} f(x,u_n)u_n \,dx \rightarrow \int_{\Omega} f(x,u)u\,dx,
    \end{equation*}
\end{enumerate}
 we establish the existence of action ground states.

\begin{lemma}
\label{Lemme borne}
Assume (X1) together with (f1)--(f6) as well as (f7). 
    Let $K\subset   (-\lambda_1,+\infty)$ be a compact set and $C>0$. 
    If $\{\lambda_n\}_{n} \subset K$ and  $\{u_n\}_{n} \subset X$ are such that, for all $n\in\N$, $u_n\in\mathcal{N}_{\lambda_n}(\Omega)$ and
    \begin{equation*}
       J_{\lambda_n}(u_n) \leq C,
    \end{equation*}
then $\{u_{n}\}_{n}$ is bounded in $X$.
\end{lemma}

\begin{proof} Denote   $k_-=\min K>-\lambda_1$ and $k_+=\max K<+\infty$.
Assume by contradiction that, up to a subsequence,
    \begin{equation*}
        \|u_{n}\| \rightarrow +\infty.
    \end{equation*}
    Let us define 
    \begin{equation*}
        v_{n} := \frac{u_{n}}{\|u_{n}\|} \in X.
    \end{equation*}
    As $\{ v_{n} \}_{n}$ is bounded in $X$,
    there exists $v \in X$ such that, up to a subsequence, $v_{n} \rightharpoonup v$ in $X$. 
    \medbreak

Assume first that $v=0$. From Lemma \ref{Lemma0}-(2) and (f7), we obtain that, for each $s  >0$,
    \begin{equation*}
        \int_{\Omega} F(x,sv_{n}) \,dx < \frac{1}{2} \int_{\Omega} f(x,sv_{n})sv_{n} \, dx \rightarrow 0.
    \end{equation*}
    By Lemma \ref{LemmaA1}-(3) and Remark \ref{norm_equiv}, since $u_{n} \in \mathcal{N}_{\lambda_n}(\Omega)$, we obtain, for each $s >0$, 
    \begin{equation*}
     C\geq   J_{\lambda_n}(u_{n}) \geq J_{\lambda_n}(sv_{n}) \geq \frac{s^2}{2}
(1+\min(0, \frac{k_-}{\lambda_1})) -\int_{\Omega} F(x,sv_{n}) \,dx.
    \end{equation*}
    This yields a contradiction by choosing $s$ large enough.
    \medbreak

     If $v\not=0$, by Lemma \ref{Lemma0}-(3), we have
\begin{equation*}
\lim_{n \rightarrow +\infty} \int_{\Omega} \frac{F(x,\|u_{n}\|v_{n}(x))}{\|u_{n}\|^2} \, dx = +\infty,
\end{equation*}
and therefore, by \eqref{Jpositive} and Remark \ref{norm_equiv}, we have, for all $n\in\N$,
    \begin{equation*}
0< \frac{J_{\lambda_n}(u_{n})}{\|u_{n}\|^2} \leq \frac{1}{2} (1+\max(0, \frac{k_+}{\lambda_1}))-  \int_{\Omega} \frac{F(x,\|u_{n}\|v_{n}(x))}{\|u_{n}\|^2} \,dx,
    \end{equation*}
where the right-hand side tends to $-\infty$, a contradiction.
This proves the result.
\end{proof}

\begin{lemma}
\label{Lemma 4.2}
Assume (X1) together with (f1)--(f6) as well as (f7).

  Fix  $\overline\lambda \in (-\lambda_1,+\infty)$ and consider a sequence $\{\lambda_n\}_n\subset (-\lambda_1,+\infty)$ such that $\lim \lambda_n=\overline\lambda$ and  $\{u_n\}_{n} \subset X$ such that $u_n\in\mathcal{N}_{\lambda_n}(\Omega)$ for all $n\in\N$ and $u_n \rightharpoonup u$ in $X$. 

Then we have $u \neq 0$ and $0<t(\overline\lambda,u)\leq 1$.
\end{lemma}

\begin{proof}
    By Proposition~\ref{pag5}-(i), applied with a compact neighbourhood of $\overline\lambda$ in $(-\lambda_1,+\infty)$, and (f7), there exists $C>0$ such that
    \begin{equation*}
        0 < C^2 \leq \|u_n\|^2_{\lambda_n} = \int_{\Omega} f(x,u_n)u_n \,dx   \rightarrow \int_{\Omega} f(x,u)u\,dx.
    \end{equation*}
This implies in particular that $u \neq 0$.

As $u\not=0$, there exists $t(\overline\lambda,u)>0$ such that $t(\overline\lambda,u)u \in \mathcal{N}_{\overline\lambda}(\Omega)$. 
    Since $u_n\rightharpoonup u$ in $X$, the sequence $\{\|u_n\|_{L^2}\}_n$ is bounded by (X1). Hence, by the weak lower semicontinuity of the norm and (f7), we obtain
            \begin{align*}
        \|u\|^2_{\overline\lambda} \leq \liminf_{n \rightarrow +\infty} \|u_n\|^2_{\overline\lambda} = \liminf_{n \rightarrow +\infty} \Big(\int_{\Omega} f(x,u_n)u_n \, dx + (\overline\lambda-\lambda_n)\|u_n\|^2_{L^2} \Big)= \int_{\Omega} f(x,u)u\, dx.
    \end{align*}
    By Lemma \ref{LemmaA1}-(4), this implies
    $t(\overline\lambda,u) \leq 1$.
\end{proof}

\begin{lemma}
\label{Lemma 4.2bis}
Assume (X1) together with (f1)--(f6).
 
 Consider sequences $\{\lambda_n\}_n\subset (-\lambda_1,+\infty)$ 
 and  $\{u_n\}_{n} \subset X$ such that $u_n\in\mathcal{N}_{\lambda_n}(\Omega)$ for all $n\in\N$ and $u_n \rightharpoonup u$ in $X$ with $u\not=0$. 
Let $\overline\lambda\in(-\lambda_1,+\infty)$ be any number such that $t(\overline\lambda,u)\leq 1$.
Then 
    \begin{equation*}
        \mathcal{J}(\overline\lambda)\leq J_{\overline\lambda}(t(\overline\lambda,u)u)  \leq  \liminf_{n \rightarrow +\infty} J_{\lambda_n}(u_n).
    \end{equation*}
\end{lemma}

\begin{proof}
We may assume that $\displaystyle\liminf_{n \rightarrow +\infty} J_{\lambda_n}(u_n)<+\infty$. Choose a subsequence $\{(\lambda_{n_k},u_{n_k})\}_k$ such that $\displaystyle\lim_{k \rightarrow +\infty} J_{\lambda_{n_k}}(u_{n_k}) = \liminf_{n \rightarrow +\infty} J_{\lambda_n}(u_n)$. As $u_{n_k}\rightharpoonup u$ in $X$, by (X1), up to a further subsequence, $u_{n_k}(x)\to u(x)$ for a.e.\ $x\in\Omega$. As this subsequence satisfies the assumptions of the lemma, we can assume, without loss of generality, that $u_n(x)\to u(x)$ for a.e.\ $x\in\Omega$ and that $\displaystyle\lim_{n \rightarrow +\infty} J_{\lambda_n}(u_n) = \liminf_{n \rightarrow +\infty} J_{\lambda_n}(u_n)$.

We have $t(\overline\lambda,u)u_n \rightharpoonup t(\overline\lambda,u)u$ in $X$ and $t(\overline\lambda,u)u_n(x) \rightarrow t(\overline\lambda,u)u(x)$ for a.e.\ $x \in \Omega$. By (f1), we can write, for a.e.\ $x \in \Omega$,
\begin{equation*}
\begin{array}{l}
\displaystyle        \frac{1}{2}f(x,t(\overline\lambda,u)u_n(x))t(\overline\lambda,u)u_n(x) - F(x,t(\overline\lambda,u)u_n(x)) \longrightarrow 
\\
\mbox{}\hspace{50mm}\displaystyle        \frac{1}{2}f(x,t(\overline\lambda,u)u(x))t(\overline\lambda,u)u(x) - F(x,t(\overline\lambda,u)u(x)).
\end{array}
\end{equation*}
Moreover, for all $n \geq 1$, by (f2), \eqref{f2:F} and Lemma \ref{Lemma0}-(2), the function
    \begin{equation*}
        x\mapsto \frac{1}{2}f(x,t(\overline\lambda,u)u_n(x))t(\overline\lambda,u)u_n(x) - F(x,t(\overline\lambda,u)u_n(x)) 
    \end{equation*}
is nonnegative and belongs to $L^1(\Omega)$. Hence,  by Fatou's Lemma \cite[Appendix E]{Ev}, we obtain
    \begin{align*}
        \int_{\Omega} &\left(\frac{1}{2}f(x,t(\overline\lambda,u)u(x))t(\overline\lambda,u)u(x) - F(x,t(\overline\lambda,u)u(x)) \right) dx 
        \\
        &= \int_{\Omega} \liminf_{n \rightarrow+\infty} \left( \frac{1}{2}f(x,t(\overline\lambda,u)u_n(x))t(\overline\lambda,u)u_n(x) - F(x,t(\overline\lambda,u)u_n(x)) \right)  dx 
        \\
        &\leq \liminf_{n \rightarrow +\infty} \int_{\Omega} \left( \frac{1}{2}f(x,t(\overline\lambda,u)u_n(x))t(\overline\lambda,u)u_n(x) - F(x,t(\overline\lambda,u)u_n(x)) \right)  dx.
    \end{align*}
    Hence, by Lemma \ref{Lemma0}-(1) and Lemma \ref{LemmaA1}-(3)  together with the preceding results, we obtain
    \begin{align*}
        \mathcal{J}(\overline\lambda) &\leq J_{\overline\lambda}(t(\overline\lambda,u)u) = \int_{\Omega} \left( \frac{1}{2}f(x,t(\overline\lambda,u)u(x))t(\overline\lambda,u)u(x) - F(x,t(\overline\lambda,u)u(x)) \right) dx
        \\
        &\leq \liminf_{n \rightarrow +\infty} \int_{\Omega} \left( \frac{1}{2}f(x,t(\overline\lambda,u)u_n(x))t(\overline\lambda,u)u_n(x) - F(x,t(\overline\lambda,u)u_n(x)) \right)  dx 
        \\
        &\leq \liminf_{n \rightarrow +\infty} \int_{\Omega} \left( \frac{1}{2}t(\overline\lambda,u)^2 f(x,u_n(x))u_n(x)  - F(x,t(\overline\lambda,u)u_n(x))\right) dx 
        \\
        &= \liminf_{n \rightarrow +\infty} \left( \frac{1}{2} t(\overline\lambda,u)^2 \|u_n\|^2_{\lambda_n} - \int_{\Omega} F(x,t(\overline\lambda,u)u_n(x)) \,dx \right) 
        \\
        &= \liminf_{n \rightarrow +\infty} J_{\lambda_n}(t(\overline\lambda,u)u_n)
        \leq \liminf_{n \rightarrow +\infty} J_{\lambda_n}(u_n).
    \end{align*}
    This concludes the proof.
\end{proof}

\begin{theorem}
\label{Thm existence AGS}
Assume (X1) together with (f1)--(f6) as well as (f7).
 
    Then, for every $\lambda \in (-\lambda_1,+\infty)$, there exists $u \in \mathcal{N}_{\lambda}(\Omega)$ such that $J_{\lambda}(u) = \mathcal{J}(\lambda)$, i.e.\ $u$ is an action ground state for $\lambda$.
\end{theorem}

\begin{proof}
Fix  $\lambda \in (-\lambda_1,+\infty)$ and consider  a minimizing sequence  $\{u_n\}_{n} \subset \mathcal{N}_{\lambda}(\Omega)$, i.e.\ $\{u_n\}_{n}$ is such that $\displaystyle \lim_{n\to \infty} J_{\lambda}(u_n)= \mathcal{J}(\lambda)$. By Lemma \ref{Lemme borne}, $\{u_n\}_n$ is bounded and hence, up to a subsequence,  there exists $u \in X$ with $u_n \rightharpoonup u$ in $X$. By Lemma \ref{Lemma 4.2}, we know that   $u \neq 0$ and $t(\lambda,u) \leq 1$. Hence, by Lemma \ref{Lemma 4.2bis}, we conclude that
        \begin{equation*}
        \mathcal{J}(\lambda) \leq J_{\lambda}(t(\lambda,u)u)  \leq \liminf_{n \rightarrow +\infty} J_{\lambda}(u_n) = \mathcal{J}(\lambda)
    \end{equation*}
which proves that $t(\lambda,u)u$ is an action ground state for $\lambda$.
\end{proof}

\subsection{Continuity of the action ground state level}
\label{sec:Continuity}

In this subsection we present two results regarding the continuity of the action ground state level, one of which does not assume the existence of action ground states.  We also include here Proposition \ref{complement}, which complements Theorem \ref{Theorem3.1}. 

We start with the upper semicontinuity of $\mathcal{J}$.

\begin{proposition}
\label{subContinuity}
 Assume (X1) together with (f1)--(f6). 
    Then,  for any $\overline \lambda \in (-\lambda_1,+\infty)$, 
    \begin{equation*}
        \limsup_{\lambda \rightarrow \overline \lambda} \mathcal{J}(\lambda) \leq \mathcal{J}(\overline \lambda).
    \end{equation*} 
\end{proposition}

\begin{proof}
    Let $\overline\lambda\in (-\lambda_1,+\infty)$ and $u \in \mathcal{N}_{\overline\lambda}(\Omega)$.
   
 By Lemma~\ref{LemmaA1}, for every $\lambda\in(-\lambda_1,+\infty)$, there exists a unique $t(\lambda,u)>0$ such that $t(\lambda,u)u \in \mathcal{N}_{\lambda}(\Omega)$ and   
 $\displaystyle\lim_{\lambda\to \overline\lambda}t(\lambda,u) = t(\overline \lambda,u)=1$.
    
By (f1), \eqref{f2:F} and the Lebesgue dominated convergence theorem, we know that
    \begin{equation*}
       \lim_{\lambda\to \overline\lambda} \int_{\Omega} F(x,t(\lambda,u)u(x)) \, dx = \int_{\Omega} F(x,u(x))\,dx.
    \end{equation*}
    Therefore, we obtain
    \begin{align*}
        \mathcal{J}(\lambda) &\leq J_{\lambda}(t(\lambda,u)u) = \frac{t(\lambda,u)^2}{2} \|u\|^2_{\lambda} - \int_{\Omega} F(x,t(\lambda,u)u) \,dx  \\
        &= J_{\overline\lambda}(u) + \frac{1}{2}(t(\lambda,u)^2-1)\|u\|^2_{\overline\lambda} + \frac{t(\lambda,u)^2}{2}(\lambda-\overline\lambda)\|u\|^2_{L^2}  \\
        &\hspace{40mm}+ \int_{\Omega} \Big( F(x,u)-F(x,t(\lambda,u)u) \Big) \,dx.
    \end{align*}

    Letting $\lambda\to\overline\lambda$ and using the above limits, we deduce that 
    \begin{equation*}
        \limsup_{\lambda\to \overline\lambda} \mathcal{J}(\lambda) \leq  J_{\overline\lambda}(u).
    \end{equation*}
The result follows as this is true for all  $u \in \mathcal{N}_{\overline\lambda}(\Omega)$.
\end{proof}

Our first result, which is Theorem \ref{theorem5} of the Introduction, does not assume (f7) nor, more generally, the existence of action ground states.

\begin{proposition}
\label{Continuity1}
Assume (X1) together with (f1)--(f6)  
and    
    \begin{enumerate}
        \item[{\bf (f8)}] for all $\lambda \in (-\lambda_1,+\infty)$, there exists $C_{\lambda} > 0$ such that, for all $u \in \mathcal{N}_{\lambda}(\Omega)$, it holds that 
        \begin{equation*}
            \|u\|^2_{L^2} \leq C_{\lambda} J_{\lambda}(u).
        \end{equation*}
    \end{enumerate}
     Then, the action ground state level $\mathcal{J}$ is continuous. 
\end{proposition}

\begin{proof}
Let $\overline{\lambda}>-\lambda_1$. By Proposition \ref{subContinuity}, it remains to prove that $\mathcal{J}(\overline{\lambda})\leq\liminf_{\lambda\to\overline{\lambda}}\mathcal{J}(\lambda)$. Let $\varepsilon>0$, choose $\lambda>-\lambda_1$ with $|\overline{\lambda}-\lambda|<C_{\overline{\lambda}}^{-1}$ and $u_\lambda\in\mathcal{N}_\lambda(\Omega)$ such that $J_\lambda(u_\lambda)\leq\mathcal{J}(\lambda)+\varepsilon$. Consider  $t:=t(\overline{\lambda},u_\lambda)$ given by Lemma \ref{LemmaA1}-(1). By the definition of $\|\cdot\|_\lambda$ and Lemma \ref{LemmaA1}-(3),
\begin{equation*}
J_{\overline{\lambda}}(tu_\lambda)=J_\lambda(tu_\lambda)+\frac{1}{2}(\overline{\lambda}-\lambda)t^2\|u_\lambda\|^2_{L^2}\leq J_\lambda(u_\lambda)+\frac{1}{2}(\overline{\lambda}-\lambda)t^2\|u_\lambda\|^2_{L^2}.
\end{equation*}
If $\lambda\geq\overline{\lambda}$, the last term is nonpositive; if $\lambda<\overline{\lambda}$, (f8) applied to $tu_\lambda\in\mathcal{N}_{\overline{\lambda}}(\Omega)$ gives $t^2\|u_\lambda\|^2_{L^2}\leq C_{\overline{\lambda}}J_{\overline{\lambda}}(tu_\lambda)$. In both cases, as $\frac{1}{2}C_{\overline{\lambda}}(\overline{\lambda}-\lambda)^+<\frac12$,
\begin{equation*}
\mathcal{J}(\overline{\lambda})\leq J_{\overline{\lambda}}(tu_\lambda)\leq\frac{\mathcal{J}(\lambda)+\varepsilon}{1-\frac{1}{2}C_{\overline{\lambda}}(\overline{\lambda}-\lambda)^+}.
\end{equation*}
Taking the lower limit as $\lambda\to\overline{\lambda}$, and then letting $\varepsilon\to0$, gives the claim.
\end{proof}

Our second continuity result is given under assumptions which guarantee the existence of action ground states.

\begin{proposition}
\label{Continuity2}
	Assume (X1) together with (f1)--(f6) as well as (f7).
	
     Then the action ground state level $\mathcal{J}$ is continuous. 
\end{proposition}

\begin{proof} By Theorem \ref{Thm existence AGS}, we know that, for all $\lambda\in(-\lambda_1,+\infty)$, there exists an action ground state for $\lambda$.

Let $\overline\lambda \in (-\lambda_1,+\infty)$.
By Proposition \ref{subContinuity}, it remains to prove that
    \begin{equation*}
        \mathcal{J}(\overline\lambda) \leq \liminf_{\lambda \to \overline\lambda} \mathcal{J}(\lambda).
    \end{equation*}

Consider a sequence    
$\{ \lambda_n\}_{n} \subset (-\lambda_1,+\infty)$  such that 
$\lambda_n \rightarrow \overline\lambda$ and $\displaystyle \mathcal{J}(\lambda_n)\rightarrow\liminf_{\lambda \to \overline\lambda} \mathcal{J}(\lambda)$; both properties are preserved along any subsequence. For each $n \geq 1$, choose
$u_{n} \in \mathcal{N}_{\lambda_{n}}(\Omega)$  such that 
$J_{\lambda_{n}}(u_{n}) = \mathcal{J}(\lambda_{n})$.
As $\mathcal{J}$ is nondecreasing, $J_{\lambda_{n}}(u_{n})$ is bounded and, by Lemma \ref{Lemme borne}, the sequence   $\{u_{n}\}_{n}$ is bounded in $X$. 

So, there exists $u \in X$ such that, up to a subsequence, $u_{n} \rightharpoonup u$ in $X$.
    By Lemma \ref{Lemma 4.2}, we have $u\not=0$ and $t(\overline\lambda,u) \leq 1$ and, by Lemma \ref{Lemma 4.2bis}, we obtain
   \begin{align*}
        \mathcal{J}(\overline\lambda)
        \leq \liminf_{n \rightarrow +\infty} J_{\lambda_n}(u_n) =   \lim_{n \rightarrow +\infty} \mathcal{J}(\lambda_{n})=  \liminf_{\lambda \to \overline\lambda} \mathcal{J}(\lambda).
    \end{align*}
    This concludes the proof.
\end{proof}

\begin{proof}[Proof of Theorem \ref{Theorem4}]
This follows from Theorem \ref{Thm existence AGS} and Proposition \ref{Continuity2}.
\end{proof}

We end this subsection by showing that, in some cases, the conclusion of Theorem \ref{Theorem3.1} can be made more precise.

\begin{proposition}\label{complement}
	Assume (X1) together with (f1)--(f6) as well as (f7).

Assume moreover the assumptions of Proposition \ref{A01} and 
 that $\mu^*$ given by Theorem \ref{Theorem3.1} satisfies 
 \begin{equation}
 \label{bornem}
 \mu^*> \overline C \limsup_{\lambda\to+\infty} \frac{{\mathcal J}(\lambda)}{\lambda+\lambda_1}
 \quad\text{and}\quad
 \mu^*> \overline C \limsup_{\lambda\to-\lambda_1} \frac{{\mathcal J}(\lambda)}{\lambda+\lambda_1}.
 \end{equation}
Then $M(\Omega)=(0,\mu^*]$.
\end{proposition}

\begin{proof}
By Theorem \ref{Theorem3.1}, Theorem \ref{Thm existence AGS} and Proposition \ref{Continuity2}, we know that $(0,\mu^*)\subset M(\Omega)\subset (0,\mu^*]$.
It remains to prove the existence of an action ground state with mass $\mu^*$.
\medbreak

Since $(0,\mu^*)\subset M(\Omega)$, there exist $\{\lambda_n\}_n\subset(-\lambda_1,+\infty)$ and, for every $n$, an action ground state $u_n$ for $\lambda_n$ with mass $\mu_n:=\|u_n\|^2_{L^2}$, such that $\displaystyle\lim_{n\to\infty} \mu_n=\mu^*$.

By \eqref{AR}, $\mu_n\leq\overline C\,\mathcal{J}(\lambda_n)/(\lambda_n+\lambda_1)$. Hence, by the first inequality in \eqref{bornem}, $\{\lambda_n\}_n$ is bounded and, up to a subsequence, $\lambda_n\to\lambda \in[-\lambda_1,+\infty)$. By the second inequality in \eqref{bornem}, $\lambda\neq-\lambda_1$, i.e.\ $\lambda\in(-\lambda_1,+\infty)$.

As ${\mathcal J}$ is nondecreasing, $J_{\lambda_n}(u_n)={\mathcal J}(\lambda_n)$ is bounded and, applying Lemma \ref{Lemme borne}, $\{u_n\}_n$ is bounded. So, there exists $u \in X$ such that, up to a subsequence, $u_{n} \rightharpoonup u$ in $X$.

By Lemma \ref{Lemma 4.2}, we have $u\not=0$, $t(\lambda,u)\leq 1$ and hence
$\displaystyle\|u\|^2_{\lambda}\leq \int_{\Omega} f(x,u(x))u(x)\,dx$.
This implies that the number $\lambda'$ defined by
\begin{equation*}
\|u\|^2_{\lambda'}= \int_{\Omega} f(x,u(x))u(x)\,dx
\end{equation*}
satisfies $\lambda'\geq \lambda>-\lambda_1$ and $u\in {\mathcal N}_{\lambda'}(\Omega)$.
As ${\mathcal J}$ is nondecreasing and continuous, it follows, by Lemma \ref{Lemma 4.2bis}, that
    \begin{equation*}
        \mathcal{J}(\lambda)\leq \mathcal{J}(\lambda')\leq J_{\lambda'}(u)  \leq  \liminf_{n \rightarrow +\infty}  J_{\lambda_n}(u_n)=\liminf_{n \rightarrow +\infty} \mathcal{J}(\lambda_n)=\mathcal{J}(\lambda).
    \end{equation*}
Now, by Theorem \ref{Thm existence AGS}, an action ground state exists for every $\lambda>-\lambda_1$, so that, by Lemma \ref{Lemma 3.1}, $\mathcal{J}$ is strictly increasing. Since $\mathcal{J}(\lambda)=\mathcal{J}(\lambda')$ with $\lambda'\geq\lambda$, we deduce that $\lambda'=\lambda$. Hence $u\in {\mathcal N}_{\lambda}(\Omega)$ and $\mathcal{J}(\lambda)= J_{\lambda}(u)$, i.e.\ $u$ is an action ground state for $\lambda$.

Finally, let us show that $u_n\to u$ in $X$. Since $u_n\in\mathcal{N}_{\lambda_n}(\Omega)$ and $u\in\mathcal{N}_{\lambda}(\Omega)$, we have, by (f7) and the boundedness of $\{\|u_n\|_{L^2}\}_n$,
    \begin{equation*}
        \|u_n\|^2_{\lambda}=\int_{\Omega} f(x,u_n)u_n\,dx+(\lambda-\lambda_n)\|u_n\|^2_{L^2}\to\int_{\Omega} f(x,u)u\,dx=\|u\|^2_{\lambda}.
    \end{equation*}
Together with $u_n\rightharpoonup u$ in $X$, this gives $u_n\to u$ in $X$ and thus, by (X1), $\|u\|^2_{L^2}=\lim_{n\to\infty}\mu_n=\mu^*$.
\end{proof}

\subsection{Limit at \texorpdfstring{$-\lambda_1$}{−λ₁} and at infinity}
\label{sec:atlambda_1}

First we show that, under a mild assumption on the nonlinearity, the fact that $\lambda_1$ is attained guarantees that $(A_0)$ holds.
\begin{proposition} \label{eigenvalue}
Assume (X1) together with (f1)--(f6) and, moreover, that:  
\begin{enumerate}
\item
for a.e.\ $x \in \Omega$ and for all $s \in \R$, we have $F(x,s) \geq 0$;
\item
there exists  $\varphi_1\in X\setminus\{0\}$ such that  $\|\varphi_1\|^2= \lambda_1\|\varphi_1\|_{L^2}^2$.
\end{enumerate}
Then, 
    \begin{equation*}
        \lim_{\lambda \to -\lambda_1} \frac{\mathcal{J}(\lambda)}{\lambda+\lambda_1} = 0.
    \end{equation*}
\end{proposition}

\begin{proof}
Let $\lambda > -\lambda_1$. By Lemma \ref{LemmaA1}, there exists $t(\lambda,\varphi_1)>0$ such that $t(\lambda,\varphi_1)\varphi_1 \in \mathcal{N}_{\lambda}(\Omega)$, that is, 
    \begin{equation*}
        t(\lambda,\varphi_1)^2 (\lambda+\lambda_1)\|\varphi_1\|^2_{L^2} =   t(\lambda,\varphi_1)^2 \|\varphi_1\|^2_{\lambda} = \int_{\Omega} f(x,t(\lambda,\varphi_1)\varphi_1) t(\lambda,\varphi_1)\varphi_1 \,dx.
    \end{equation*}
    Using that, for a.e.\ $x \in \Omega$ and for all $s \in \R$,  $F(x,s) \geq 0$, we obtain, by Lemma \ref{Lemma 3.1} and \eqref{Jpositive},
    \begin{align*}
        0 \leq \mathcal{J}(\lambda) &\leq J_{\lambda}(t(\lambda,\varphi_1)\varphi_1) 
        = \int_{\Omega} \left( \frac{1}{2}f(x,t(\lambda,\varphi_1)\varphi_1(x))t(\lambda,\varphi_1)\varphi_1(x) - F(x,t(\lambda,\varphi_1)\varphi_1(x)) \right) \, dx \\
        &\leq \frac{1}{2} \int_{\Omega} f(x,t(\lambda,\varphi_1)\varphi_1(x))t(\lambda,\varphi_1)\varphi_1(x)\,dx 
        = \frac{1}{2} t(\lambda,\varphi_1)^2 (\lambda+\lambda_1) \|\varphi_1\|^2_{L^2}.
    \end{align*}
The result will follow if we prove that $t(\lambda,\varphi_1) \rightarrow 0$ when $\lambda \to -\lambda_1$. Let $\psi:=\psi_{\varphi_1}$ be the function defined in the proof of Lemma \ref{LemmaA1}, i.e.\ $\psi(t)=t^{-2}\int_{\Omega} f(x,t\varphi_1(x))t\varphi_1(x)\,dx$ for $t>0$, which is strictly increasing by Lemma \ref{Lemma0}-(1). Dividing the identity above by $t(\lambda,\varphi_1)^2$, we obtain
\begin{equation*}
\psi\big(t(\lambda,\varphi_1)\big)=(\lambda+\lambda_1)\|\varphi_1\|_{L^2}^2 \qquad\text{for every } \lambda>-\lambda_1 .
\end{equation*}
Hence $\lambda\mapsto t(\lambda,\varphi_1)$ is increasing on $(-\lambda_1,+\infty)$, and $t_0:=\lim_{\lambda\to-\lambda_1}t(\lambda,\varphi_1)\in[0,+\infty)$ exists. If $t_0>0$, then $t(\lambda,\varphi_1)\geq t_0$ for every $\lambda>-\lambda_1$, so that $\psi(t_0)\leq(\lambda+\lambda_1)\|\varphi_1\|_{L^2}^2$ for every $\lambda>-\lambda_1$ and thus $\psi(t_0)\leq0$. This is impossible since, by Lemma \ref{Lemma0}-(2) and as $F\geq0$,
\begin{equation*}
\psi(t_0)>\frac{2}{t_0^2}\int_{\Omega}F(x,t_0\varphi_1(x))\,dx\geq0 .
\end{equation*}
Therefore $t_0=0$, which concludes the proof.
\end{proof}

Next we present a result that guarantees that $(A_{\infty})$ holds. Let
\begin{equation*}
E(u)=  \frac{1}{2} \|u\|^2 - \int_{\Omega} F(x,u)\,dx,\qquad 
    \mathcal{M}_{\mu} = \{ u \in X : \|u\|^2_{L^2} = \mu \}
\end{equation*} 
and 
\begin{equation*}
    \mathcal{E}(\mu) = \inf_{v \in \mathcal{M}_{\mu}} E(v).
\end{equation*} 
The next lemma is essentially (part of) \cite[Proposition 2.3]{DoSeTi}.
\begin{lemma}\label{lemmaDoSeTi}
Assume (X1) together with (f1)--(f6). 
    Let $\lambda > -\lambda_1$, $u \in \mathcal{N}_{\lambda}(\Omega)$ and $\mu > 0$. Then we have
    \begin{equation}
    \label{5.2}
        J_{\lambda}(u) \geq \mathcal{E}(\mu)+\lambda \frac{\mu}{2}.
    \end{equation}
\end{lemma}

\begin{proof}
Let $\lambda > -\lambda_1$, $u \in \mathcal{N}_{\lambda}(\Omega)$ and $\mu > 0$.
   We denote $m = \|u\|^2_{L^2}$.
    By Lemma \ref{LemmaA1}-(3), we have 
    \begin{equation*}
        J_{\lambda}(u) \geq J_{\lambda}\left(\sqrt{\frac{\mu}{m}}u\right) = E \left( \sqrt{\frac{\mu}{m}}u \right) + \lambda \frac{\mu}{2} \geq \mathcal{E}(\mu) + \lambda \frac{\mu}{2}
    \end{equation*}
   which proves \eqref{5.2}. 
\end{proof}
From Lemma \ref{lemmaDoSeTi} we deduce
\begin{proposition}\label{verificationAinfini}
    Assume (X1) together with (f1)--(f6), and suppose that $\mathcal{E}(\mu) > -\infty$ for all $\mu > 0$. Then, 
    \begin{equation*}
        \lim_{\lambda \to +\infty} \frac{\mathcal{J}(\lambda)}{\lambda} = +\infty.
    \end{equation*}
\end{proposition}
\begin{proof}
    For $\lambda > -\lambda_1$, by passing to the infimum over $u \in \mathcal{N}_{\lambda}(\Omega)$ in \eqref{5.2}, we have, for every $\mu > 0$,
    \begin{equation*}
        \mathcal{J}(\lambda) \geq \mathcal{E}(\mu) + \lambda \frac{\mu}{2}.
    \end{equation*}
 Therefore, since $\mathcal{E}(\mu)$ is finite, 
    \begin{equation*}
        \liminf_{\lambda \to +\infty} \frac{\mathcal{J}(\lambda)}{\lambda} \geq \lim_{\lambda \to +\infty} \left( \frac{\mathcal{E}(\mu)}{\lambda} + \frac{\mu}{2} \right) = \frac{\mu}{2}.
    \end{equation*}
    Since $\mu > 0$ is arbitrary, the conclusion follows.
\end{proof}

\section{Some applications}\label{sec:Applications}

In this section, a few selected applications of the results developed in Section \ref{sec:Abstract} will be discussed.

\subsection{{NLS equations set on \texorpdfstring{$\mathbb{R}^N$}{ℝᴺ}}}
\label{Schrodinger}

We consider the equation
\begin{equation}
\label{1.1}
        - \Delta u + V(x) u + \beta u = g(x,u),  \quad u \in H^1(\R^N), \quad N \geq 1.
\end{equation}

Our goal is to analyze the range of $\mu > 0$ such that Equation \eqref{1.1} possesses an action ground state $u \in H^1(\mathbb{R}^N)$ with $\Vert{}u\Vert{}_{L^2}^2 = \mu$ for some associated $\beta \in \mathbb{R}$.
\medbreak

\noindent
We make the following assumptions on the potential:
\begin{enumerate}
    \item[(V1)] $V \in L^{\infty}(\mathbb{R}^N)$.
    \item[(V2)] There exist $R > 0$ and $C > 0$ such that, for a.e.\ $x$ with $|x| \geq R$,
    \begin{equation*}
        V(x) \leq \frac{C}{|x|^2}.
    \end{equation*}
    \item[(V3)] $\displaystyle \lim_{|x| \to +\infty} V(x) = 0$.
\end{enumerate}
By (V1), we may work in $X = H^1(\mathbb{R}^N)$ equipped with the norm
\begin{equation*}
    \|u\|^2 = \| \nabla u\|_{L^2}^2 + \int_{\mathbb{R}^N} V(x)|u|^2 \,dx + (1-\lambda_1(\mathbb{R}^N)) \|u\|_{L^2}^2,
\end{equation*}
where
\begin{equation*}
    \lambda_1(\mathbb{R}^N) = \inf_{v \in H^1(\mathbb{R}^N) \setminus \{ 0 \} } \frac{\displaystyle \| \nabla v \|_{L^2}^2 + \int_{\mathbb{R}^N} V(x) |v|^2 \,dx}{\|v\|_{L^2}^2}\in[-\|V\|_{L^\infty},\|V\|_{L^\infty}].
\end{equation*}
This norm is equivalent to the standard norm of $H^1(\mathbb{R}^N)$, so that the Sobolev embeddings ensure that assumption (X1) holds.

Note that
\begin{equation*}
    \lambda_1 := \inf_{u \in X \setminus \{0\}} \frac{\|u\|^2}{\|u\|_{L^2}^2} = 1
\end{equation*}
and, for $\lambda > -\lambda_1 = -1$, let
\begin{equation*}
    \|u\|_{\lambda} = \sqrt{\|u\|^2 + \lambda \|u\|_{L^2}^2}
\end{equation*}
be the norm on $X$ introduced in Section \ref{sec:introduction}, which is equivalent to the norm $\|\cdot\|$.	
				\bigskip
	
				\noindent
				We assume that the nonlinearity satisfies the following conditions, where $2^* = \frac{2N}{N-2}$ if $N \geq 3$, and $2^* = +\infty$ otherwise:
\begin{enumerate}
    \item[\textbf{(g1)}] The function $g : \R^N \times \mathbb{R} \to \mathbb{R}$ satisfies (f1), (f2), (f4) and (f5) of Section \ref{sec:introduction}, with $\Omega=\R^N$, $f=g$ and $p \in (2, 2^*)$ in (f2).

    \item[\textbf{(g2)}] $\displaystyle \lim_{s \to 0} \frac{g(x,s)}{s} = 0$ uniformly in $x \in \R^N$.

    \item[\textbf{(g3)}] There exist $R_0 > 0$ and $r \in L^{\infty}(\mathbb{R}^N \setminus B(0,R_0))$ with $\lim_{|x| \to \infty} r(x) = 0$ such that, for a.e.\ $x$ with $|x| \geq R_0$ and all $s \in \mathbb{R}$,
        \begin{equation*}
            |g(x,s)| \leq r(x) a_1 (|s| + |s|^{p-1}),
        \end{equation*}
        where $a_1$ and $p$ are given by (f2).
\end{enumerate}
\medbreak

We write $\displaystyle G(x,s) := \int_0^s g(x,t) \, dt$. Assumption (g2) strengthens (f3): the potential $V$ carries the whole linear part of Equation \eqref{1.1} at $u=0$. By (g2) and (f4), for a.e.\ $x \in \R^N$ and all $s \in \mathbb{R}$, we have $G(x,s) \geq 0$. Hence, under (g1)--(g2), assumptions (f1)--(f6) of Section \ref{sec:introduction} hold for $f=g$, with $A\equiv0$ in (f6).

\medbreak

For $\beta\in\R$, the action functional associated with Equation \eqref{1.1} is
\begin{equation*}
    I_\beta(u)=\frac12\|\nabla u\|^2_{L^2}+\frac12\int_{\R^N}V(x)u^2\,dx+\frac\beta2\|u\|^2_{L^2}-\int_{\R^N}G(x,u)\,dx,\qquad u\in H^1(\R^N),
\end{equation*}
and an action ground state of Equation \eqref{1.1} for $\beta$ is a minimizer of $I_\beta$ on the Nehari set $\{u\in H^1(\R^N)\setminus\{0\} : I_\beta'(u)[u]=0\}$. Setting
\begin{equation*}
    \lambda:=\beta-1+\lambda_1(\R^N),
\end{equation*}
the definition of the norm of $X$ gives $I_\beta=J_\lambda$ on $X$, where
\begin{equation*}
    J_{\lambda}(u) = \frac{1}{2} \|u\|_{\lambda}^2 - \int_{\mathbb{R}^N} G(x,u) \, dx
\end{equation*}
is the action functional of Section \ref{sec:Abstract} associated with $f=g$. Since (X1) and (f1)--(f6) are satisfied, the framework of Section \ref{sec:Abstract} applies, here with $\Omega=\R^N$ and $\lambda_1=1$; accordingly, we write $\mathcal{N}_\lambda(\R^N)$ for the Nehari set and $M(\R^N)$ for the set of masses of action ground states defined in \eqref{M}. In particular, for $\lambda>-1$, $u\in X$ is an action ground state for $\lambda$ in the sense of Definition \ref{action ground state and level} if and only if $u$ is an action ground state of Equation \eqref{1.1} for $\beta=\lambda+1-\lambda_1(\R^N)$. Hence $M(\R^N)$ is exactly the set of $\mu>0$ for which Equation \eqref{1.1} admits an action ground state of mass $\mu$ for some $\beta>-\lambda_1(\R^N)$, which is the range of $\beta$ where the quadratic part of $I_\beta$ is coercive. Recall also that, by Proposition \ref{AGS critical}, action ground states are solutions of Equation \eqref{1.1}.

Let us show that, under (g1)--(g3), the compactness condition (f7) of Section \ref{sec:introduction} holds.

\begin{lemma}
\label{PC}
    Let $X$ be as above and suppose that (g1)--(g3) hold true. Then (f7) holds.
\end{lemma}

\begin{proof}
The argument is the one of \cite[Lemma 5.2]{St82}, where it is given for
$g(x,s)=r(x)|s|^{\sigma}s$, see also the proof of \cite[Lemma 4.2]{Je99MZ}: the decay
assumption (g3) allows us to reduce the problem to a bounded domain. Let
$u_n\rightharpoonup u$ in $X$. Since $X$ is continuously embedded in $H^1(\R^N)$,
hence in $L^2(\R^N)$ and in $L^p(\R^N)$, there exists $C_0>0$ such that
$\|u_n\|^2_{L^2}+\|u_n\|^p_{L^p}\leq C_0$ for all $n\in\N$ and
$\|u\|^2_{L^2}+\|u\|^p_{L^p}\leq C_0$. Hence, by (g3), for every $R\geq R_0$ and
all $n\in\N$,
\begin{equation}\label{PC:tail}
\Big|\int_{\R^N\setminus B(0,R)} g(x,u_n)u_n \,dx\Big|
+\Big|\int_{\R^N\setminus B(0,R)} g(x,u)u \,dx\Big|
\leq 2a_1C_0\,\|r\|_{L^\infty(\R^N\setminus B(0,R))},
\end{equation}
and the right-hand side tends to $0$ as $R\to+\infty$. On the other hand, for every
$R>0$, the compact embedding $H^1(B(0,R))\hookrightarrow\hookrightarrow L^q(B(0,R))$,
$q\in[2,2^*)$, together with (g1) and the Lebesgue dominated convergence theorem,
gives, arguing as in \cite[p.~180]{St82},
\begin{equation*}
\int_{B(0,R)} g(x,u_n)u_n \,dx \to \int_{B(0,R)} g(x,u)u \,dx .
\end{equation*}
Combining this with \eqref{PC:tail} proves (f7).
\end{proof}

With this compactness result at hand, Theorem \ref{Theorem4} provides the existence of an action ground state for every $\lambda>-1$ and the continuity of the action ground state level. That is, assumptions (H1) and (H2) hold. 
\medbreak

We now consider condition $(A_0)$.
By \cite[Corollary 14.10]{HiSi}, under (V1) and (V3), we have \begin{equation*}
\sigma_{\mathrm{ess}}(-\Delta) = \sigma_{\mathrm{ess}}(-\Delta+V) = [0, +\infty),
\end{equation*} where $\sigma_{\mathrm{ess}}$ denotes the essential spectrum. Consequently, $\lambda_{\mathrm{ess}}(-\Delta+V) = 0$, where $\lambda_{\mathrm{ess}}$ denotes the bottom of the essential spectrum, and we have $\lambda_1(\mathbb{R}^N) \leq 0$. If $\lambda_1(\mathbb{R}^N) < \lambda_{\mathrm{ess}}(-\Delta + V) = 0$, then, by \cite[Theorem XIII.48]{ReSi}, $\lambda_1(\mathbb{R}^N)$ is attained and is associated with a positive eigenfunction. In this case, since for a.e.\ $x \in \R^N$ and for all $s \in \mathbb{R}$, $G(x,s) \geq 0$, one can apply Proposition \ref{eigenvalue} to conclude that 
\begin{equation}\label{valeurpropre}
\liminf_{\lambda \to -\lambda_1} \frac{\mathcal{J}(\lambda)}{\lambda + \lambda_1} = 0.
\end{equation}

When $\lambda_1(\mathbb{R}^N) = 0$, it may not be an eigenvalue, and thus this case is more delicate. We assume in the rest of this discussion that $\lambda_1(\mathbb{R}^N) = 0$. In order to simplify some upcoming calculations, it is convenient to notice that, in this case,
\begin{equation}\label{simplication}
\liminf_{\lambda\to-\lambda_1}\frac{ \mathcal{J}(\lambda)}{\lambda+\lambda_1}= \liminf_{\lambda\to-1}\frac{\mathcal{J}(\lambda)}{\lambda+ 1} = \liminf_{\lambda\to 0^+}\frac{ \tilde{\mathcal{J}}(\lambda)}{\lambda},
\end{equation}
where we have set, for $\lambda>0$,
\begin{equation*}
\tilde{\mathcal{J}}(\lambda) = \inf_{u \in \tilde{\mathcal{N}}_{\lambda}(\R^N)}\tilde{J}_{\lambda}(u)
\end{equation*}
with
\begin{equation*}
\tilde{J}_{\lambda}(u) = \frac{1}{2} \int_{\R^N}\big(| \nabla u |^2 +  V(x) |u|^2\big) \,dx + \frac{\lambda}{2}\|u\|_{L^2}^2 - \int_{\R^N}G(x,u) \, dx
\end{equation*}
and $\tilde{\mathcal{N}}_{\lambda}(\R^N)$ is the corresponding Nehari set. Indeed, since $\lambda_1(\R^N)=0$, we have $\tilde J_\lambda=J_{\lambda-1}$ and $\tilde{\mathcal{N}}_{\lambda}(\R^N)=\mathcal{N}_{\lambda-1}(\R^N)$ for every $\lambda>0$, so that $\tilde{\mathcal{J}}(\lambda)=\mathcal{J}(\lambda-1)$.

\begin{proposition}
\label{limit0}
    Assume (V1), (V2), (g1)--(g2), $\lambda_1(\R^N)=0$ and
    \begin{enumerate}
        \item[(G1)] there exist $d \in [0,2)$, $q \in (2, 2+\frac{2(2-d)}{N})$ and $\delta_0,\delta_1 > 0$ such that, for every $s \in (0,\delta_1)$ and for almost every $x \in \R^N$, we have
        \begin{equation*}
            G(x,s) \geq \delta_0(1+|x|)^{-d} s^{q}.
        \end{equation*}
    \end{enumerate}
        Then,
        \begin{equation*}
            \lim_{\lambda \to 0^+} \frac{\tilde{\mathcal{J}}(\lambda)}{\lambda} = 0.
        \end{equation*}
\end{proposition}

\begin{proof}
    Let $\varphi\in C^\infty_c(\R^N)$ be such that $0\leq\varphi\leq1$, $\varphi=1$ on $B(0,\frac{\delta_1}{2})$ and $\supp \varphi\subset B(0,\delta_1)$. For $0<\lambda\leq1$, we consider
    \begin{equation*}
        v_{\lambda}(x) := \sqrt{\lambda}\, |x|\, e^{-\sqrt{\lambda}|x|} \varphi(\sqrt{\lambda}x),
    \end{equation*}
    so that $v_\lambda\geq0$, $\supp v_\lambda\subset B(0,\frac{\delta_1}{\sqrt\lambda})$ and
    \begin{equation}
    \label{10}
    0\leq v_\lambda(x)<\sqrt\lambda|x|\leq\delta_1 \quad\text{for every } x\in \supp v_\lambda\setminus\{0\}, \qquad\text{hence } 0\leq v_\lambda<\delta_1 \text{ on } \R^N.
    \end{equation}
    \medbreak

    \noindent{\it Step 1: upper bound on the quadratic terms.} By the change of variables $x=y/\sqrt\lambda$, there exist $A,B>0$, independent of $\lambda$, such that
    \begin{equation}
    \label{11}
        \|v_{\lambda}\|^2_{L^2} \leq A \lambda^{-\frac{N}{2}} \qquad\text{and}\qquad \| \nabla v_{\lambda} \|^2_{L^2} \leq  B \lambda^{1-\frac{N}{2}}.
    \end{equation}
    Moreover, by (V1)--(V2) and since $0<\lambda\leq1$,
    \begin{equation*}
        \int_{\R^N} V(x)|v_{\lambda}|^2 \,dx \leq \|V\|_{L^{\infty}}\, \lambda\int_{B(0,R)}|x|^2 \, dx + C \lambda\int_{\R^N \setminus B(0,R)} e^{-2\sqrt\lambda|x|} \,dx\leq D\lambda^{1-\frac N2},
    \end{equation*}
    with $D>0$ independent of $\lambda$. Together with \eqref{11}, this gives, for some $K>0$,
    \begin{equation}
    \label{12}
        \| \nabla v_{\lambda} \|^2_{L^2} + \lambda \| v_{\lambda}\|^2_{L^2} + \int_{\R^N} V(x) |v_{\lambda}|^2 \,dx \leq K \lambda^{1-\frac{N}{2}}.
    \end{equation}
    \medbreak

    \noindent{\it Step 2: lower bound on the nonlinear term.} Let $t\in[0,1]$. By \eqref{10}, (G1) applies to $tv_\lambda$ and, since $\varphi(\sqrt\lambda x)=1$ for $|x|\leq\frac{\delta_1}{2\sqrt\lambda}$, the change of variables $x=y/\sqrt\lambda$ gives
\begin{align}
    \label{13}
    \int_{\mathbb{R}^N} G(x,tv_{\lambda}) \, dx
    &\geq \delta_0 t^q\lambda^{\frac q2}\int_{B(0,\frac{\delta_1}{2\sqrt{\lambda}})} (1+|x|)^{-d} |x|^{q}e^{-q\sqrt\lambda|x|} \,dx \notag\\
    &= \delta_0 t^q \lambda^{\frac{d}{2}-\frac{N}{2}} \int_{B(0, \frac{\delta_1}{2})} \big(\sqrt{\lambda}+|y|\big)^{-d} |y|^q e^{-q|y|} \, dy
    \geq H t^q \lambda^{\frac{d}{2}-\frac{N}{2}},
\end{align}
where $H:=\delta_0 \int_{B(0, \frac{\delta_1}{2})} (1+|y|)^{-d} |y|^q e^{-q|y|} \, dy>0$.

For $t\geq1$, we argue differently. By Lemma \ref{Lemma0}-(2), for a.e.\ $x\in\R^N$, the derivative $\big(g(x,s)s-2G(x,s)\big)/s^3$ of $s\mapsto G(x,s)/s^2$ is positive on $(0,+\infty)$; hence this function is increasing on $(0,+\infty)$, and \eqref{13} with $t=1$ gives
\begin{equation}
\label{14}
\int_{\mathbb{R}^N} G(x,tv_{\lambda}) \, dx \geq t^2\int_{\mathbb{R}^N} G(x,v_{\lambda}) \, dx\geq t^2 H\lambda^{\frac{d}{2}-\frac{N}{2}}\qquad\text{for every } t\geq1 .
\end{equation}
    \medbreak

    \noindent{\it Step 3: conclusion.} Since $d<2$, there exists $\lambda_0\in(0,1]$ such that $\frac12K\lambda^{1-\frac N2}\leq H\lambda^{\frac d2-\frac N2}$ for every $\lambda\in(0,\lambda_0]$. For such $\lambda$, \eqref{12} and \eqref{14} give
\begin{equation*}
\tilde{J}_{\lambda} (tv_{\lambda})\leq t^2\Big(\frac12 K \lambda^{1-\frac{N}{2}}-H\lambda^{\frac{d}{2}-\frac{N}{2}}\Big)\leq0 \qquad\text{for every } t\geq1 .
\end{equation*}
    Hence, by Proposition \ref{MP} (recall that $\tilde{\mathcal{J}}(\lambda)=\mathcal{J}(\lambda-1)$), \eqref{12} and \eqref{13}, we obtain, for $\lambda\in(0,\lambda_0]$,
    \begin{equation*}
        0 \leq \tilde{\mathcal{J}}(\lambda) \leq \max_{t \geq 0} \tilde{J}_{\lambda} (tv_{\lambda}) = \max_{0\leq t\leq1} \tilde{J}_{\lambda} (tv_{\lambda})
        \leq \max_{t\geq0} \Big\{ \frac{t^2}{2} K \lambda^{1-\frac{N}{2}} - t^q H \lambda^{\frac{d}{2}-\frac{N}{2}} \Big\}
        = I \lambda^{\theta},
    \end{equation*}
    where $I>0$ depends only on $q$, $K$ and $H$, and
    \begin{equation*}
        \theta := 1-\frac{N}{2} + \frac{2-d}{q-2}>1 ,
    \end{equation*}
    the last inequality being equivalent to $q<2+\frac{2(2-d)}{N}$. Thus $0\leq\tilde{\mathcal{J}}(\lambda)/\lambda\leq I\lambda^{\theta-1}$ for $\lambda\in(0,\lambda_0]$, which completes the proof.
\end{proof}

We now establish a result concerning the limit at infinity when the nonlinearity is mass subcritical.
\begin{proposition}
\label{limitinf}
    Assume (V1), (g1)--(g2) and
    \begin{itemize}
        \item[(G2)] there exist $q \in (2, 2+\frac{4}{N})$ and $C > 0$ such that, for $s \in \R$ and for almost every $x \in \R^N$, 
        \begin{equation*}
            G(x,s) \leq C(|s|^2+|s|^{q}).
        \end{equation*}
    \end{itemize}
    Then 
    \begin{equation*}
        \lim_{\lambda \to +\infty} \frac{{\mathcal{J}}(\lambda)}{\lambda} = +\infty.
    \end{equation*}
\end{proposition}

\begin{proof}
    Let $q\in(2,2+\frac4N)$ be given by (G2). Since $q<2^*$, the Gagliardo--Nirenberg inequality provides $K_q > 0$ such that, for every $u \in H^1(\R^N)$,
    \begin{equation*}
        \|u\|^q_{L^q} \leq K_q \|u\|_{L^2}^{q - \frac{N}{2}(q-2)} \| \nabla u\|_{L^2}^{\frac{N}{2}(q-2)}.
    \end{equation*}
    Let $\mu>0$ and $u \in \mathcal{M}_\mu(\R^N)$, i.e.\ $u\in X$ with $\|u\|^2_{L^2} = \mu$. By the definition of the norm of $X$, (V1), (G2) and the Gagliardo--Nirenberg inequality, we have
    \begin{align*}
        E(u) &= \frac{1}{2} \| \nabla u \|^2_{L^2} + \frac{1}{2} \int_{\R^N} V(x) |u|^2 \, dx +\frac12\big(1-\lambda_1(\R^N)\big)\mu - \int_{\R^N} G(x,u) \, dx \\
        &\geq \frac{1}{2} \| \nabla u\|^2_{L^2} - \frac{1}{2} \big(\|V\|_{L^{\infty}}+|1-\lambda_1(\R^N)|\big) \mu - C (\mu+\|u\|^q_{L^q}) \\
        &\geq \frac{1}{2}\| \nabla u\|^2_{L^2} - \Big(\frac{1}{2}\|V\|_{L^{\infty}} +\frac12|1-\lambda_1(\R^N)|+ C\Big) \mu - C K_q \,\mu^{\frac{q}{2}-\frac{N}{4}(q-2)} \| \nabla u \|^{\frac{N}{2}(q-2)}_{L^2}.
    \end{align*}
    Since $2 < q < 2+\frac{4}{N}$, we have $\frac{N}{2}(q-2)<2$, so that the right-hand side is bounded from below by a constant depending only on $\mu$. Hence $\mathcal{E}(\mu) > -\infty$ for every $\mu>0$ and, by Proposition \ref{verificationAinfini}, $(A_{\infty})$ holds.
\end{proof}

We now consider the case where the nonlinearity is mass supercritical.

\begin{proposition}
\label{limitinf01}
    Assume that (V1), (g1)--(g2), and the following assumption hold
    \begin{enumerate}
        \item[(G3)] there exist $q \in (2+\frac{4}{N} ,2^*)$, $x_0 \in \R^N$ and $r_0,\delta_0, \delta_1 > 0$ such that, for $s \geq 0$ and for almost every $x \in B(x_0,r_0)$,
        \begin{equation*}
            G(x,s) \geq \delta_0 s^{q}-\delta_1s^2 .
        \end{equation*}
    \end{enumerate}
    Then, 
    \begin{equation*}
        \lim_{\lambda \to +\infty} \frac{\mathcal{J}(\lambda)}{\lambda} = 0.
    \end{equation*}
\end{proposition}

\begin{proof}
    Let $\lambda \geq \Lambda:=\max\{1, \|V\|_{L^{\infty}}+|1-\lambda_1(\R^N)| \}$ and let $v \in C^{\infty}_c(\R^N)$, $v\geq0$, $v\not\equiv0$, with $\supp v \subset B(0,r_0)$, where $r_0$ and $x_0$ are given by (G3). Set $v_{\lambda}(x) := \lambda^{\frac{1}{q-2}}v(\sqrt{\lambda}(x-x_0))$, which is supported in $B(x_0,\frac {r_0}{\sqrt\lambda})\subset B(x_0,r_0)$. By the definition of the norm of $X$, (V1) and $\lambda\geq\Lambda$, we have
\begin{align*}
    \|v_{\lambda}\|_{\lambda}^2 &= \| \nabla v_{\lambda} \|_{L^2}^2 + \int_{\mathbb{R}^N} V(x)|v_{\lambda}|^2 \,dx + \big(\lambda+1-\lambda_1(\R^N)\big)\|v_{\lambda}\|_{L^2}^2 \\
    &\leq \| \nabla v_{\lambda} \|_{L^2}^2 + 2\lambda \|v_{\lambda}\|_{L^2}^2
    = \lambda^{\frac{q}{q-2} - \frac{N}{2}} \big(\|\nabla v\|_{L^2}^2 + 2\|v\|_{L^2}^2\big),
\end{align*}
while, since $G(x,0)=0$, assumption (G3) applied on $B(x_0,\frac {r_0}{\sqrt\lambda})$ gives, for every $t\geq0$,
   \begin{equation*}
       \int_{\R^N} G(x,tv_{\lambda}) \, dx \geq \delta_0 t^q\lambda^{\frac{q}{q-2}-\frac{N}{2}}\|v\|^q_{L^q} - \delta_1 t^2\lambda^{\frac{2}{q-2}-\frac{N}{2}} \|v\|^2_{L^2}.
   \end{equation*}
	Hence, by Proposition \ref{MP} and since $\lambda\geq1$, setting $a:=\frac{1}{2} \| \nabla v\|^2_{L^2} + (1+\delta_1)\|v\|^2_{L^2}$,
   \begin{equation*}
       0 \leq \mathcal{J}(\lambda) \leq \max_{t \geq 0} J_{\lambda}(t v_{\lambda})
       \leq \lambda^{\frac{q}{q-2}-\frac{N}{2}}\max_{t \geq 0} \big\{ a\,t^2 - \delta_0 \| v\|^{q}_{L^q}\,t^q \big\}
       =: A \lambda^{\frac{q}{q-2}-\frac{N}{2}},
   \end{equation*}
   with $A>0$ independent of $\lambda$.
   Therefore $0 \leq \mathcal{J}(\lambda)/\lambda \leq A \lambda^{\frac{q}{q-2}-1-\frac{N}{2}}$ and, since $q>2 + \frac{4}{N}$, this completes the proof.
\end{proof}

We now state our main results concerning the set $M(\R^N)$.

\begin{theorem}\label{masssubcritical}
    Assume that (V1), (g1)--(g3), and (G2) hold. Then there exists
    \begin{equation}\label{masssub:bound}
        \mu_* \in \Big[0,\, 2\inf_{\lambda>-1}\frac{\mathcal{J}(\lambda)}{\lambda+1}\Big]
    \end{equation}
    such that
    \begin{equation}\label{masssub:inclusion}
        (\mu_*,+\infty)\subset M(\R^N)\subset[\mu_*,+\infty).
    \end{equation}
    If, in addition, either
    \begin{enumerate}
        \item[(i)] (V3) holds and $\lambda_1(\mathbb{R}^N) < 0$, or
        \item[(ii)] (V2) holds, $\lambda_1(\mathbb{R}^N) = 0$ and (G1) holds,
    \end{enumerate}
    then $M(\R^N)=(0,+\infty)$.
\end{theorem}

\begin{proof}
By Lemma \ref{PC} and Theorem \ref{Theorem4}, assumptions (H1) and (H2) hold, and Proposition \ref{limitinf} shows that $(A_{\infty})$ holds. Hence Theorem \ref{Theorem3.2} provides $\mu_*$ satisfying \eqref{masssub:bound} and \eqref{masssub:inclusion}. When (i) holds, \eqref{valeurpropre} shows that condition $(A_0)$ is satisfied, and when (ii) holds, Proposition \ref{limit0} guarantees $(A_0)$. In both cases, since $(A_\infty)$ holds, Theorem \ref{Theorem3.1} gives $M(\R^N)=(0,+\infty)$.
\end{proof}

In the mass supercritical case, we shall also consider the following Ambrosetti--Rabinowitz type condition:
\begin{enumerate}
    \item[\textbf{(AR)}] there exists $q_0>2$ such that, for a.e.\ $x\in\R^N$ and all $s\in\R$,
    \begin{equation*}
        G(x,s)\leq\frac{1}{q_0}\,g(x,s)s .
    \end{equation*}
\end{enumerate}
Note that, by Lemma \ref{lem:AR}, (AR) implies that, for every $\lambda>-1$ and every $u\in\mathcal{N}_\lambda(\R^N)$,
\begin{equation}\label{AR:NLS}
    (\lambda+1)\|u\|^2_{L^2}\leq\overline C\,J_\lambda(u),\qquad \overline C:=\frac{2q_0}{q_0-2}.
\end{equation}

\begin{theorem}\label{masssupercritical}
    Assume that (V1) and (g1)--(g3) hold, and that either
    \begin{itemize}
    \item[(i)] (V3) holds and $\lambda_1(\R^N) <0$, or
    \item[(ii)] (V2) holds, $\lambda_1(\R^N) = 0$ and (G1) holds.
    \end{itemize}
    Then there exists $\mu^*\in(0,+\infty]$ such that
    \begin{equation}\label{masssuper:inclusion}
        (0,\mu^*)\subset M(\R^N)\subset(0,\mu^*].
    \end{equation}
    If, in addition, (G3) and (AR) hold, then
    \begin{equation}\label{masssuper:bounds}
        0<2\sup_{\lambda>-1}\frac{\mathcal{J}(\lambda)}{\lambda+1}\leq\mu^*\leq\frac{2q_0}{q_0-2}\,\sup_{\lambda>-1}\frac{\mathcal{J}(\lambda)}{\lambda+1}<+\infty
    \end{equation}
    and $M(\R^N)=(0,\mu^*]$.
\end{theorem}

\begin{proof}
By Lemma \ref{PC} and Theorem \ref{Theorem4}, assumptions (H1) and (H2) hold. When (i) holds, \eqref{valeurpropre} shows that condition $(A_0)$ is satisfied, and when (ii) holds, Proposition \ref{limit0} guarantees $(A_0)$. In both cases, Theorem \ref{Theorem3.1} provides $\mu^*\in(0,+\infty]$ satisfying \eqref{masssuper:inclusion} and
\begin{equation}\label{masssuper:lower}
    \mu^*\geq 2\sup_{\lambda>-1}\frac{\mathcal{J}(\lambda)}{\lambda+1}>0,
\end{equation}
the last inequality following from Proposition \ref{pag5}-(ii).

Assume now, in addition, that (G3) and (AR) hold. We first show that
\begin{equation}\label{masssuper:sup}
    \Sigma:=\sup_{\lambda>-1}\frac{\mathcal{J}(\lambda)}{\lambda+1}<+\infty .
\end{equation}
By (H2) and Proposition \ref{pag5}-(ii), the function $\lambda\mapsto\mathcal{J}(\lambda)/(\lambda+1)$ is continuous and positive on $(-1,+\infty)$. In case (i), \eqref{valeurpropre} is obtained from Proposition \ref{eigenvalue}, which gives $\lim_{\lambda\to-1}\mathcal{J}(\lambda)/(\lambda+1)=0$; in case (ii), the same limit follows from Proposition \ref{limit0}, since $\tilde{\mathcal{J}}(\lambda)=\mathcal{J}(\lambda-1)$ for every $\lambda>0$. On the other hand, by Proposition \ref{limitinf01}, $\lim_{\lambda\to+\infty}\mathcal{J}(\lambda)/\lambda=0$, hence $\lim_{\lambda\to+\infty}\mathcal{J}(\lambda)/(\lambda+1)=0$. This proves \eqref{masssuper:sup}.

Since \eqref{AR:NLS} holds, Proposition \ref{A01} gives $\mu^*\leq\overline C\,\Sigma$ with $\overline C=\frac{2q_0}{q_0-2}$, which, together with \eqref{masssuper:lower} and \eqref{masssuper:sup}, proves \eqref{masssuper:bounds}.

It remains to prove that $\mu^*\in M(\R^N)$. We apply Proposition \ref{complement}: (f7) holds by Lemma \ref{PC}, $(A_0)$ holds as shown above, and the assumptions of Proposition \ref{A01} hold by \eqref{masssuper:sup} and \eqref{AR:NLS}. Finally, since $\mu^*>0$ and
\begin{equation*}
    \lim_{\lambda\to+\infty}\frac{\mathcal{J}(\lambda)}{\lambda+1}=\lim_{\lambda\to-1}\frac{\mathcal{J}(\lambda)}{\lambda+1}=0,
\end{equation*}
both inequalities in \eqref{bornem} are satisfied. Hence $M(\R^N)=(0,\mu^*]$.
\end{proof}

\begin{remark}\label{rk:example}
A typical nonlinearity to which Theorems \ref{masssubcritical} and \ref{masssupercritical} apply is $g(x,s):=(1+|x|)^{-d}\big(|s|^{q_1-2}s+|s|^{q_2-2}s\big),$ with $d\in(0,2)$ and $2<q_1\leq q_2<2^*$. Indeed, (g1)--(g3) hold with $p=q_2$, $a_1=2$, $b_1=0$ and $r(x)=(1+|x|)^{-d}$, and (G1) holds with $\delta_0=\frac{1}{q_1}$ if $q_1<2+\frac{2(2-d)}{N}$. If moreover $q_2<2+\frac4N$, then (G2) holds, while if $q_2>2+\frac4N$, then (G3) holds on every ball, and (AR) holds with $q_0=q_1$, since $G(x,s)\leq\frac{1}{q_1}g(x,s)s$. 
\end{remark}

\begin{remark}\label{rk:literature31}
Theorems \ref{masssubcritical} and \ref{masssupercritical} concern nonlinearities that vanish at infinity, see (g3). We made this choice so that (f7) is satisfied and $(H1)$ can be deduced from it via our abstract results. For nonlinearities where (g3) is not satisfied—such as autonomous nonlinearities—but where $(H1)$ can be proven in another way, typically by using concentration-compactness techniques, comparable statements can be obtained in a fairly straightforward way.
For $V\equiv0$ and $g(x,s)=r(x)|s|^{\sigma}s$ with $r(x)\geq A(1+|x|)^{-d}$ and $\sigma<\frac{2(2-d)}{N}$, which is (G1), the existence of normalized solutions obtained by minimizing the energy functional on the mass constraint 
dates back to Stuart \cite{St81,St82}; see \cite{ZhuZh88} for more general $g$.
For nonlinearities that do not depend on $x$, global minimizers of the energy on the mass constraint in the presence of a potential are obtained in \cite{IkMi20}. In the mass supercritical case, normalized solutions in the presence of a potential have been obtained by minimax methods, under various assumptions on $V$ and for a range of masses, in \cite{BMRV,MRV,DiZh22}, and, on $\R^N$ as well as on large bounded domains, in \cite{BQZ}. In these works, the solutions are in general not known to be action ground states. Under (g3), Theorem \ref{masssupercritical} describes the set of admissible masses, under (AR), as the interval $(0,\mu^*]$ with explicit bounds on $\mu^*$, and Theorem \ref{L:quantitative} below quantifies the dependence on the size of the domain; see also \cite{NoTaVe14,PiVe17} for bounded domains.
\end{remark}

\begin{remark}\label{radial case}
Let $N\geq2$ and assume that $V$ and $g(\cdot,s)$ are radial with respect to $x$. In $X_r:=\{u\in X: u \text{ is radial}\}$, the compactness condition (f7) holds without (g3), by the Strauss compact embedding $X_r\hookrightarrow\hookrightarrow L^q(\R^N)$, $q\in(2,2^*)$, see \cite[Theorem A.I]{BeLi1}, the quadratic part of $g(x,s)s$ near $s=0$ being controlled by (g2). Taking $x_0=0$ in (G3), the test functions used in Propositions \ref{eigenvalue}, \ref{limit0} and \ref{limitinf01} are radial, so that Theorems~\ref{masssubcritical} and~\ref{masssupercritical} hold without (g3) for the set $M_r(\R^N)$ of masses of the minimizers of $J_\lambda$ on $\mathcal{N}_\lambda(\R^N)\cap X_r$, $\lambda>-1$. These minimizers solve \eqref{1.1} by the principle of symmetric criticality \cite[Theorem 1.28]{Wi}, and $M_r(\R^N)\subset M(\R^N)$ as soon as $\inf_{\mathcal{N}_\lambda(\R^N)\cap X_r}J_\lambda=\mathcal{J}(\lambda)$ for every $\lambda>-1$, for instance when action ground states are radial. This device, which covers nonlinearities that do not decay in $x$, is also used in \cite[Section 6]{St82}.
\end{remark}

\begin{remark}\label{bounded domain}
The results of this subsection can also be obtained when $\R^N$ is replaced by a bounded open set $\Omega \subset \R^N$ with Dirichlet boundary conditions, that is, with $X=H^1_0(\Omega)$, $\lambda_1(\Omega):=\inf_{v\in H^1_0(\Omega)\setminus\{0\}}\big(\|\nabla v\|^2_{L^2}+\int_\Omega Vv^2\,dx\big)/\|v\|^2_{L^2}$ and the corresponding norm, and with $M(\Omega)$ in place of $M(\R^N)$. More precisely, under (V1) and (g1)--(g2) with $\R^N$ replaced by $\Omega$, we have $M(\Omega)=(0,+\infty)$ if (G2) holds, while the first conclusion of Theorem~\ref{masssupercritical} always holds for $M(\Omega)$, and the second one if, moreover, (G3) holds with $x_0\in\Omega$ and (AR) holds. Thus (V2), (V3), (g3) and (G1) are not needed, and the alternative (i)/(ii) disappears. Indeed, the compactness condition (f7) follows from the compact Sobolev embedding $H^1_0(\Omega) \hookrightarrow\hookrightarrow L^p(\Omega)$ for $p \in (2,2^*)$, arguing as in the proof of Lemma~\ref{PC}; condition $(A_0)$, in the stronger form $\lim_{\lambda\to-1}\mathcal{J}(\lambda)/(\lambda+1)=0$, follows directly from Proposition~\ref{eigenvalue}, since $\lambda_1(\Omega)$ is always attained and $G \geq 0$; finally, Propositions \ref{limitinf} and \ref{limitinf01} hold verbatim on $\Omega$, the functions $v_\lambda$ used in the proof of Proposition \ref{limitinf01} being supported in $\Omega$ for $\lambda$ large when $x_0\in\Omega$. For $V\equiv0$ and $g(x,s)=|s|^{p-2}s$, these conclusions are contained in \cite[Theorem~1.1]{DeDoGaSe}.
\end{remark}

\subsection{{NLS equations set on large domains \texorpdfstring{$\Omega \subset \R^N$}{Ω ⊂ ℝᴺ}}}
\label{largedomains}

Let $N\geq1$ and let $\Omega\subset\R^N$ be a bounded open set. We consider the equation
\begin{equation}
\label{L:pb}
        -\Delta u+\lambda u=g(u), \quad u\in H^1_0(\Omega).
\end{equation}
Our aim is to describe how the set of masses of action ground states of Equation \eqref{L:pb} depends on the domain $\Omega$ and, more precisely, to show that, when the nonlinearity is mass supercritical near $0$, every mass is reached as soon as $\Omega$ is large enough, in a sense to be made precise.

We assume that $g:\R\to\R$ satisfies (g1)--(g2) of Subsection \ref{Schrodinger}, with $g$ independent of $x$. Since $g$ is autonomous, the growth condition (f2) in (g1) reads: for some $a_1>0$ and $p\in(2,2^*)$, for all $s\in\R$,
\begin{equation*}
    |g(s)|\leq a_1(|s|+|s|^{p-1}),\qquad\text{so that}\qquad |G(s)|\leq a_1\Big(\frac{s^2}{2}+\frac{|s|^p}{p}\Big)\leq a_1(|s|^2+|s|^p),
\end{equation*}
where $\displaystyle G(s):=\int_0^sg(t)\,dt$, and we recall that $G\geq0$ by (g1)--(g2).

We consider
\begin{equation*}
    X=H^1_0(\Omega),
\end{equation*}
equipped with the norm $\|u\|=\|\nabla u\|_{L^2}$, so that (X1) holds and
\begin{equation*}
    \lambda_1=\lambda_1(\Omega):=\inf_{v\in H^1_0(\Omega)\setminus\{0\}}\frac{\|\nabla v\|^2_{L^2}}{\|v\|^2_{L^2}}
\end{equation*}
is the first eigenvalue of $-\Delta$ in $\Omega$ with Dirichlet boundary conditions. For $\lambda>-\lambda_1(\Omega)$, the action functional associated with Equation \eqref{L:pb} is $J_\lambda:X\to\R$,
\begin{equation*}
    J_\lambda(u)=\frac12\|u\|^2_\lambda-\int_\Omega G(u)\,dx=\frac12\|\nabla u\|^2_{L^2}+\frac\lambda2\|u\|^2_{L^2}-\int_\Omega G(u)\,dx,
\end{equation*}
so that the abstract parameter $\lambda>-\lambda_1(\Omega)$ coincides with the frequency in Equation \eqref{L:pb}. In order to emphasize the dependence on the domain, we denote by $\mathcal{J}_\Omega$ the action ground state level and by $M(\Omega)$ the set of masses of action ground states, see \eqref{M}. Under (g1)--(g2), assumptions (f1)--(f6) of Section \ref{sec:introduction} hold with $f(x,s)=g(s)$, $b_1=0$ in (f2) and $A\equiv0$ in (f6), since $G\geq0$. Recall that, by Proposition \ref{AGS critical}, action ground states are solutions of Equation \eqref{L:pb}.

\medbreak

We shall compare $\mathcal{J}_\Omega$ with the corresponding level on $\R^N$. For $\lambda>0$, let
\begin{equation*}
    \tilde{\mathcal{J}}(\lambda):=\inf_{u\in\tilde{\mathcal{N}}_\lambda(\R^N)}\tilde J_\lambda(u),
    \qquad
    \tilde J_\lambda(u)=\frac12\|\nabla u\|^2_{L^2}+\frac\lambda2\|u\|^2_{L^2}-\int_{\R^N}G(u)\,dx,
\end{equation*}
where
\begin{equation*}
    \tilde{\mathcal{N}}_\lambda(\R^N)=\Big\{u\in H^1(\R^N)\setminus\{0\} : \|\nabla u\|^2_{L^2}+\lambda\|u\|^2_{L^2}=\int_{\R^N}g(u)u\,dx\Big\}.
\end{equation*}
This is the level $\tilde{\mathcal{J}}(\lambda)$ introduced in Subsection \ref{Schrodinger}, with $V=0$, for which $\lambda_1(\R^N)=0$. Note that $\tilde{\mathcal{J}}(\lambda)$ is defined as an infimum: the existence of action ground states on $\R^N$ will not be needed. By Proposition \ref{MP}, applied in $H^1(\R^N)$ with the norm $(\|\nabla u\|^2_{L^2}+\|u\|^2_{L^2})^{1/2}$ and the parameter $\lambda-1>-1$, we have, for every $\lambda>0$,
\begin{equation}
\label{L:minmax}
    \tilde{\mathcal{J}}(\lambda)=\inf_{u\in H^1(\R^N)\setminus\{0\}}\max_{t\geq0}\tilde J_\lambda(tu).
\end{equation}

\begin{lemma}
\label{L:comparison}
Assume (g1)--(g2). Let $\Omega\subset\R^N$ be a bounded open set. Then (H1), (H2) and $(A_0)$ hold and, for every $\lambda>0$,
\begin{equation}
\label{L:comp}
    \mathcal{J}_\Omega(\lambda)\geq\tilde{\mathcal{J}}(\lambda).
\end{equation}
Consequently, the number $\mu^*(\Omega)\in(0,+\infty]$ given by Theorem \ref{Theorem3.1}, for which
\begin{equation}
\label{L:inclusion}
    (0,\mu^*(\Omega))\subset M(\Omega)\subset(0,\mu^*(\Omega)],
\end{equation}
satisfies
\begin{equation}
\label{L:lower}
    \mu^*(\Omega)\geq2\sup_{\lambda>0}\frac{\tilde{\mathcal{J}}(\lambda)}{\lambda+\lambda_1(\Omega)} .
\end{equation}
\end{lemma}

\begin{proof}
By Remark \ref{bounded domain}, (f7) holds and $(A_0)$ follows from Proposition \ref{eigenvalue}; Theorem \ref{Theorem4} gives (H1) and (H2). Hence Theorem \ref{Theorem3.1} applies and provides $\mu^*(\Omega)$ with \eqref{L:inclusion} and
\begin{equation}
\label{L:mustar}
    \mu^*(\Omega)\geq2\sup_{\lambda>-\lambda_1(\Omega)}\frac{\mathcal{J}_\Omega(\lambda)}{\lambda+\lambda_1(\Omega)} .
\end{equation}
Let now $\lambda>0$. Extending the elements of $H^1_0(\Omega)$ by $0$ outside $\Omega$, we have $H^1_0(\Omega)\subset H^1(\R^N)$ and $J_\lambda(u)=\tilde J_\lambda(u)$ for every $u\in H^1_0(\Omega)$. In particular, $\mathcal{N}_\lambda(\Omega)\subset\tilde{\mathcal{N}}_\lambda(\R^N)$, which gives \eqref{L:comp}. Finally, \eqref{L:lower} follows from \eqref{L:mustar} and \eqref{L:comp}.
\end{proof}

In view of \eqref{L:lower}, the behavior of $\tilde{\mathcal{J}}(\lambda)/\lambda$ governs the size of $\mu^*(\Omega)$ when $\lambda_1(\Omega)$ is small. This leads us to introduce the following condition:
\begin{enumerate}
    \item[\textbf{($\tilde{\mathcal{J}}$)}] $\displaystyle\sup_{\lambda>0}\frac{\tilde{\mathcal{J}}(\lambda)}{\lambda}=+\infty$.
\end{enumerate}

\begin{lemma}
\label{L:main}
Assume (g1)--(g2). Let $\mu_0>0$ and $\lambda_0>0$ be such that $\tilde{\mathcal{J}}(\lambda_0)>\mu_0\lambda_0$; under ($\tilde{\mathcal{J}}$), such a $\lambda_0$ exists for every $\mu_0>0$. Then, for every bounded open set $\Omega\subset\R^N$ with $\lambda_1(\Omega)\leq\lambda_0$, we have $(0,\mu_0)\subset M(\Omega)$.
\end{lemma}

\begin{proof}
Let $\Omega$ be a bounded open set with $\lambda_1(\Omega)\leq\lambda_0$. By \eqref{L:lower},
\begin{equation*}
    \mu^*(\Omega)\geq\frac{2\tilde{\mathcal{J}}(\lambda_0)}{\lambda_0+\lambda_1(\Omega)}\geq\frac{\tilde{\mathcal{J}}(\lambda_0)}{\lambda_0}>\mu_0 ,
\end{equation*}
so that $(0,\mu_0)\subset M(\Omega)$ by \eqref{L:inclusion}.
\end{proof}

\begin{remark}
\label{L:remark1}
If $g$ is mass subcritical, in the sense that (G2) holds, then, arguing as in the proof of Proposition \ref{limitinf}, $\mathcal{E}(\mu)>-\infty$ for every $\mu>0$, so that $(A_\infty)$ holds by Proposition \ref{verificationAinfini} and $M(\Omega)=(0,+\infty)$ for every bounded open set $\Omega$, by Theorem \ref{Theorem3.1}. The interesting case is thus the mass supercritical one, in which $\mu^*(\Omega)$ may be finite. For instance, if $g(s)=|s|^{p-2}s$ with $p\in(2+\frac4N,2^*)$, then $\mu^*(\Omega)<+\infty$ for every bounded open set $\Omega$: indeed, (G3) and (AR) hold, Proposition \ref{limitinf01}, which holds on $\Omega$ by Remark \ref{bounded domain}, gives $\mathcal{J}_\Omega(\lambda)/\lambda\to0$ as $\lambda\to+\infty$, while $\mathcal{J}_\Omega(\lambda)/(\lambda+\lambda_1(\Omega))\to0$ as $\lambda\to-\lambda_1(\Omega)$ by Proposition \ref{eigenvalue}, so that $\sup_{\lambda>-\lambda_1(\Omega)}\mathcal{J}_\Omega(\lambda)/(\lambda+\lambda_1(\Omega))<+\infty$ and Proposition \ref{A01} applies; moreover, $M(\Omega)=(0,\mu^*(\Omega)]$ by Remark \ref{bounded domain}.

The mass critical power $g(s)=|s|^{p-2}s$ with $p=2+\frac4N$, for which neither (G2) nor (G3) holds, behaves differently. 
Here, $\tilde{\mathcal{J}}(\lambda)=\lambda\tilde{\mathcal{J}}(1)$ for every $\lambda>0$ by the scaling $u\mapsto\lambda^{\frac1{p-2}}u(\sqrt\lambda\,\cdot)$. 
Moreover, $\tilde{\mathcal{J}}(1)$ is achieved by the positive solution $Z$, unique up to translations, of $-\Delta Z+Z=Z^{p-1}$ in $\R^N$, see \cite{BeLi1,Kw89}, and the identity $\|\nabla Z\|^2_{L^2}+\|Z\|^2_{L^2}=\|Z\|^p_{L^p}$, together with the Pohozaev identity $\frac{N-2}{2N}\|\nabla Z\|^2_{L^2}+\frac12\|Z\|^2_{L^2}=\frac1p\|Z\|^p_{L^p}$, gives $\|Z\|^2_{L^2}=\frac2N\|\nabla Z\|^2_{L^2}=2\tilde{\mathcal{J}}(1)$. Hence, by \eqref{L:lower}, $\mu^*(\Omega)\geq\|Z\|^2_{L^2}$, that is, $(0,\|Z\|^2_{L^2})\subset M(\Omega)$, for every bounded open set $\Omega$, as also observed in \cite[Remark~1.5]{DeDoGaSe}; see also \cite[Theorem~1.8]{PiVe17}. If, moreover, $N\geq2$ and $\Omega$ is a ball, then $M(\Omega)=(0,\|Z\|^2_{L^2})$, so that $\mu^*(\Omega)=\|Z\|^2_{L^2}\notin M(\Omega)$ and the second inclusion in \eqref{L:inclusion} is strict. Indeed, action ground states do not change sign: if $u$ is an action ground state for $\lambda$ with $u^+\neq0$ and $u^-\neq0$, then $u^\pm\in\mathcal{N}_\lambda(\Omega)$, since $u$ solves \eqref{L:pb}, and $J_\lambda(u)=J_\lambda(u^+)+J_\lambda(u^-)\geq2\mathcal{J}_\Omega(\lambda)>\mathcal{J}_\Omega(\lambda)$ by Proposition \ref{pag5}-(ii), a contradiction. Hence, by the strong maximum principle, $u$ or $-u$ is a positive solution of \eqref{L:pb}, and, on a ball, \eqref{L:pb} has no positive solution with mass $\rho\geq\|Z\|^2_{L^2}$, for any $\lambda$. This is proved in \cite[Theorem 1.5(2)]{NoTaVe14} for the unit ball, and the case of a ball of radius $R$ follows by a scaling argument.
\end{remark}

\medbreak

We now give a sufficient condition for ($\tilde{\mathcal{J}}$), which only involves the behavior of $g$ near $0$. For $q>2$, we set
\begin{equation}
\label{L:theta}
    \theta:=\frac q{q-2}-\frac N2 ,
\end{equation}
and we note that $\theta<1$ if and only if $q>2+\frac4N$.

\begin{proposition}
\label{L:G4}
Assume (g1)--(g2) and
\begin{enumerate}
    \item[\textbf{(G4)}] there exist $q\in(2+\frac4N,2^*)$ and $C>0$ such that, for all $|s|\leq1$,
    \begin{equation*}
        G(s)\leq C|s|^q .
    \end{equation*}
\end{enumerate}
Then there exists $c>0$ such that
\begin{equation}
\label{L:Jlower}
    \tilde{\mathcal{J}}(\lambda)\geq c\,\lambda^{\theta}\quad\text{for all }\lambda\in(0,1].
\end{equation}
In particular, since $\theta<1$, $\displaystyle\lim_{\lambda\to0^+}\frac{\tilde{\mathcal{J}}(\lambda)}{\lambda}=+\infty$ and ($\tilde{\mathcal{J}}$) holds.
\end{proposition}

\begin{proof}
Increasing $p$ in (g1) if necessary, we may assume that $q\leq p<2^*$. Together with (G4), we obtain $C_1>0$ such that
\begin{equation}
\label{L:Gglob}
    G(s)\leq C_1(|s|^q+|s|^p)\quad\text{for all }s\in\R .
\end{equation}
Let $\lambda\in(0,1]$ and $u\in H^1(\R^N)\setminus\{0\}$. We set $v(y):=\lambda^{-\frac1{q-2}}u(\lambda^{-\frac12}y)$, that is, $u(x)=\lambda^{\frac1{q-2}}v(\sqrt\lambda x)$. A change of variables gives, for all $t\geq0$,
\begin{equation*}
    \tilde J_\lambda(tu)=\lambda^{\theta}\Big(\frac{t^2}2\big(\|\nabla v\|^2_{L^2}+\|v\|^2_{L^2}\big)-\int_{\R^N}G_\lambda(tv)\,dy\Big),
    \qquad\text{where } G_\lambda(s):=\lambda^{-\frac q{q-2}}G\big(\lambda^{\frac1{q-2}}s\big).
\end{equation*}
By \eqref{L:Gglob}, since $\lambda\leq1$ and $p\geq q$,
\begin{equation*}
    G_\lambda(s)\leq C_1\big(|s|^q+\lambda^{\frac{p-q}{q-2}}|s|^p\big)\leq C_1(|s|^q+|s|^p)\quad\text{for all }s\in\R .
\end{equation*}
Let $S_q,S_p>0$ be such that $\|w\|_{L^q}\leq S_q\|w\|_{H^1}$ and $\|w\|_{L^p}\leq S_p\|w\|_{H^1}$ for all $w\in H^1(\R^N)$, where $\|w\|^2_{H^1}=\|\nabla w\|^2_{L^2}+\|w\|^2_{L^2}$, and choose $\rho>0$ such that $C_1(S_q^q\rho^q+S_p^p\rho^p)\leq\frac{\rho^2}4$. Taking $t:=\rho/\|v\|_{H^1}$, we get
\begin{equation*}
    \max_{s\geq0}\tilde J_\lambda(su)\geq\tilde J_\lambda(tu)\geq\lambda^{\theta}\Big(\frac{\rho^2}2-C_1\big(S_q^q\rho^q+S_p^p\rho^p\big)\Big)\geq\frac{\rho^2}4\lambda^{\theta}.
\end{equation*}
Since $u\in H^1(\R^N)\setminus\{0\}$ is arbitrary, \eqref{L:minmax} gives \eqref{L:Jlower} with $c=\rho^2/4$.
\end{proof}

Combining Lemma \ref{L:main} and Proposition \ref{L:G4}, we obtain the following quantitative statement.

\begin{theorem}
\label{L:quantitative}
Assume (g1)--(g2) and (G4), and let $\theta<1$ be given by \eqref{L:theta}. There exists $C_*>0$, depending only on $N$, $p$, $q$, $a_1$ and the constant $C$ in (G4), such that, for every $\mu_0\geq1$ and every bounded open set $\Omega\subset\R^N$, we have $(0,\mu_0)\subset M(\Omega)$ as soon as one of the following conditions holds:
\begin{enumerate}
\item[(1)] $\lambda_1(\Omega)\leq C_*\,\mu_0^{-\frac1{1-\theta}}$;
\item[(2)] $\Omega$ contains a ball of radius $R\geq C_*^{-\frac12}\lambda_1(B(0,1))^{\frac12}\,\mu_0^{\frac1{2(1-\theta)}}$.
\end{enumerate}
In particular, if $\{\Omega_n\}_n$ is a sequence of bounded open sets containing balls $B(x_n,R_n)$ with $R_n\to+\infty$, for instance the dilations $\Omega_n=R_n\,\Omega_0$ of a fixed bounded open set $\Omega_0$ (which contain balls of radius $\rho R_n$, where $B(y_0,\rho)\subset\Omega_0$), then, for every $\mu_0>0$, $(0,\mu_0)\subset M(\Omega_n)$ for $n$ large enough.
\end{theorem}

\begin{proof}
By \eqref{L:Jlower}, $\tilde{\mathcal{J}}(\lambda)/\lambda\geq c\lambda^{\theta-1}$ for $\lambda\in(0,1]$. Hence $\tilde{\mathcal{J}}(\lambda_0)>\mu_0\lambda_0$ for
\begin{equation*}
    \lambda_0:=\min\Big\{1,\Big(\frac{c}{2\mu_0}\Big)^{\frac1{1-\theta}}\Big\},
\end{equation*}
and, for $\mu_0\geq1$, $\lambda_0\geq C_*\mu_0^{-\frac1{1-\theta}}$ with $C_*:=\min\{1,(c/2)^{\frac1{1-\theta}}\}$, which depends only on $N$, $p$, $q$, $a_1$ and $C$. Under (1), we have $\lambda_1(\Omega)\leq\lambda_0$ and the conclusion follows from Lemma \ref{L:main}. Under (2), let $B(x_0,R)\subset\Omega$ with $R$ as in (2). Since $\lambda_1$ is nonincreasing with respect to inclusion and $\lambda_1(B(x_0,R))=\lambda_1(B(0,1))R^{-2}$, we obtain
\begin{equation*}
    \lambda_1(\Omega)\leq\lambda_1(B(x_0,R))=\lambda_1(B(0,1))R^{-2}\leq C_*\,\mu_0^{-\frac1{1-\theta}},
\end{equation*}
so that (1) holds. The last assertion is then immediate, as condition (2) holds for $n$ large enough, with $\mu_0$ replaced by $\max\{\mu_0,1\}$.
\end{proof}

\begin{remark}
\label{L:remark2}
Condition (G4) only involves small values of $s$: the nonlinearity may be mass supercritical, critical or subcritical at infinity, as long as the growth condition (f2) in (g1) holds with some $p<2^*$. This is consistent with the fact that, after the scaling used in the proof of Proposition \ref{L:G4}, small values of $\lambda$ correspond to small values of $u$.
\end{remark}

\subsection{{NLS equations set on a graph}}
\label{graph}

Throughout this subsection, $\mathcal{G}=(\mathbb{E},\mathbb{V})$ is a connected metric graph whose sets of edges $\mathbb{E}$ and of vertices $\mathbb{V}$ are countably infinite, all vertices having finite (and positive) degree. Each edge $e\in\mathbb{E}$ is identified with an interval $[0,l_e]$ and we assume that there exist $0<\underline{l}\leq \overline{l}<+\infty$ such that
\begin{equation}\label{G:lengths}
\underline{l}\leq l_e\leq \overline{l}\qquad\text{for every } e\in\mathbb{E}.
\end{equation}
This is the framework of \cite{AkPa}, where Schrödinger operators with locally integrable potentials are studied on such graphs, and of \cite{AkPa19}, where nonlinear Schrödinger equations with an infinitely growing potential are solved on them by a generalized Nehari manifold approach. In particular, $\mathcal{G}$ is non-compact and has infinite total length. Note that \eqref{G:lengths} does not exclude half-lines: a half-line can be split into infinitely many edges of length $1$ by adding vertices of degree $2$, which does not modify the problem below. We fix a vertex $o\in\mathbb{V}$ and, for $n\in\N$, we denote by $\mathcal{G}_n$ the union of the edges whose two endpoints are at distance at most $n$ from $o$; $\{\mathcal{G}_n\}_n$ is an exhausting sequence of compact subsets of $\mathcal{G}$. An \emph{interval} of $\mathcal{G}$ is a subinterval of an edge.

\medbreak
Let $p>2$. We consider the problem
\begin{equation}
\label{G:pb}
    \begin{cases}
    -u'' + V(x)u + \beta u = |u|^{p-2}u \quad &\text{on every edge of } \mathcal{G}, \\
    u \text{ is continuous} &\text{on } \mathcal{G}, \\
    \displaystyle  \sum_{e \in \mathbb{E}_v} \frac{du}{dn_e} (v) = 0 \quad &\text{for every } v \in \mathbb{V}, 
    \end{cases}
\end{equation}
where $\beta\in\R$, $\mathbb{E}_v$ is the set of edges incident to $v$ and $\frac{d}{dn_e}$ denotes the outward derivative at the endpoints of $e$. Our goal is to analyze the range of $\mu>0$ such that Problem \eqref{G:pb} possesses an action ground state $u\in H^1(\mathcal{G})$ with $\|u\|^2_{L^2}=\mu$ for some associated $\beta\in\R$. On the potential we assume:
\begin{enumerate}
    \item[($\mathcal{V}$1)] $V\in L^1_{\rm loc}(\mathcal{G})$ and $V_-:=\max\{-V,0\}$ satisfies $\displaystyle \|V_-\|_{BS}:=\sup_{e\in\mathbb{E}}\|V_-\|_{L^1(e)}<+\infty$;
    \item[($\mathcal{V}$2)] for every $\alpha\in(0,\underline{l})$, $\displaystyle\int_S V\,dx\to+\infty$ as the interval $S$ of length $\alpha$ escapes to infinity, that is: for every $M>0$ there exists $n\in\N$ such that $\int_S V\,dx\geq M$ for every interval $S\subset\mathcal{G}\setminus\mathcal{G}_n$ of length $\alpha$.
\end{enumerate}

\begin{remark}\label{G:remV2}
Assumption ($\mathcal{V}$1) is assumption (V) of \cite{AkPa}. Assumption ($\mathcal{V}$2) is the Molchanov-type condition of \cite[Theorem 6.2]{AkPa}; under ($\mathcal{V}$1), it is \emph{necessary and sufficient} for the spectrum of the Schrödinger operator associated with Problem \eqref{G:pb} to be discrete. Since, see Lemma \ref{G:functional} below, the discreteness of the spectrum is equivalent to the compactness of the embedding of the energy space into $L^2(\mathcal{G})$, ($\mathcal{V}$2) is the optimal assumption for the compactness approach developed here.
\end{remark}

To cast Problem \eqref{G:pb} into the framework of Section \ref{sec:Abstract}, we first recall from \cite[Sections 3--4]{AkPa} the following facts. Under ($\mathcal{V}$1), the quadratic form
\begin{equation*}
q(u)=\int_{\mathcal{G}}\big(|u'|^2+V(x)u^2\big)\,dx ,
\end{equation*}
defined on
\begin{equation*}
    X := D(q)=\Big\{ u \in H^1(\mathcal{G}) : \int_{\mathcal{G}}|V(x)|u^2\,dx<+\infty  \Big\},
\end{equation*}
is closed and bounded from below. It generates a self-adjoint operator $L$ in $L^2(\mathcal{G})$, which is the unique self-adjoint realization of $-\frac{d^2}{dx^2}+V$ with continuity and Kirchhoff conditions at the vertices \cite[Theorem 4.1]{AkPa}. Moreover, $u\in D(L)$ and $Lu=g\in L^2(\mathcal{G})$ if and only if $u\in X$ and
\begin{equation}\label{G:weak}
\int_{\mathcal{G}}\big(u'\varphi'+V u\varphi\big)\,dx=\int_{\mathcal{G}} g\varphi\,dx\qquad\text{for all }\varphi\in X,
\end{equation}
and in that case $u'$ is absolutely continuous on each edge, $-u''+Vu=g$ a.e.\ on each edge and $u$ satisfies the Kirchhoff conditions, see \cite[(3.6) and the discussion that follows]{AkPa}. We set
\begin{equation*}
    \lambda_1(\mathcal{G}) := \inf \sigma(L)= \inf_{v \in X \setminus \{ 0 \} } \frac{q(v)}{\|v\|^2_{L^2}}>-\infty ,
\end{equation*}
and we endow $X$ with the norm
\begin{equation*}
    \|u\|^2 := q(u) + (1 - \lambda_1(\mathcal{G}))\|u\|^2_{L^2}.
\end{equation*}
By \cite[(3.3)--(3.5)]{AkPa}, $(X,\|\cdot\|)$ is a Hilbert space continuously embedded in $H^1(\mathcal{G})$.

We shall also use two estimates from \cite[Lemma 2.1]{AkPa} and its proof. First, for every $\varepsilon>0$ and every $u\in H^1(\mathcal{G})$,
\begin{equation}\label{G:AP21}
\int_{\mathcal{G}}V_-(x)u^2\,dx\leq \|V_-\|_{BS}\Big(\varepsilon\|u'\|^2_{L^2}+\big(\varepsilon^{-1}+\underline{l}^{-1}\big)\|u\|^2_{L^2}\Big).
\end{equation}
Second, the proof of \cite[Lemma 2.1]{AkPa} shows that $\|u\|^2_{L^\infty}\leq\varepsilon\|u'\|^2_{L^2}+(\varepsilon^{-1}+\underline{l}^{-1})\|u\|^2_{L^2}$ for every $\varepsilon>0$. Choosing $\varepsilon=\|u\|_{L^2}/\|u'\|_{L^2}$ and using $\|u\|^p_{L^p}\leq\|u\|^{p-2}_{L^\infty}\|u\|^2_{L^2}$, we obtain, for every $u\in H^1(\mathcal{G})$ and $p>2$,
\begin{equation}\label{G:Linfty}
\|u\|^2_{L^\infty}\leq 2\|u\|_{L^2}\|u'\|_{L^2}+\underline{l}^{-1}\|u\|^2_{L^2},
\qquad
\|u\|^p_{L^p}\leq \Big(2\|u\|_{L^2}\|u'\|_{L^2}+\underline{l}^{-1}\|u\|^2_{L^2}\Big)^{\frac{p-2}{2}}\|u\|^2_{L^2}.
\end{equation}

\begin{lemma}\label{G:functional}
Assume \eqref{G:lengths} and ($\mathcal{V}$1)--($\mathcal{V}$2). Then:
\begin{enumerate}
\item the embedding $X\hookrightarrow L^r(\mathcal{G})$ is compact for every $r\in[2,+\infty]$;
\item $\lambda_1(\mathcal{G})$ is an eigenvalue of $L$, i.e.\ there exists $\varphi_1\in X\setminus\{0\}$ with $\|\varphi_1\|^2=\|\varphi_1\|^2_{L^2}$.
\end{enumerate}
In particular, (X1) holds for every $p>2$.
\end{lemma}

\begin{proof}
By \cite[Theorem 6.2]{AkPa}, ($\mathcal{V}$2) implies that $\sigma(L)$ is discrete, i.e.\ $L$ has compact resolvent. For a self-adjoint operator bounded from below, this is equivalent to the compactness of the embedding of its form domain, endowed with the form norm, into $L^2(\mathcal{G})$ \cite[Theorem XIII.64]{ReSi}. This gives (1) for $r=2$. If $\{u_n\}_n$ is bounded in $X$, it is bounded in $H^1(\mathcal{G})$ and, up to a subsequence, converges in $L^2(\mathcal{G})$; by \eqref{G:Linfty} applied to $u_n-u_m$, it is a Cauchy sequence in $L^\infty(\mathcal{G})$, hence in every $L^r(\mathcal{G})$, $r\in[2,+\infty]$. This proves (1). Statement (2) follows from the discreteness of $\sigma(L)$. Finally, (X1)(a) is clear, and (X1)(b)-(c) follow from (1).
\end{proof}

We now turn to the nonlinear problem. For $\beta\in\R$, the action functional associated with Problem \eqref{G:pb} is
\begin{equation*}
    I_\beta(u)=\frac12\Big(\|u'\|^2_{L^2}+\int_{\mathcal{G}}V(x)u^2\,dx+\beta\|u\|^2_{L^2}\Big)-\frac1p\|u\|^p_{L^p},\qquad u\in X,
\end{equation*}
and an action ground state of Problem \eqref{G:pb} for $\beta$ is a minimizer of $I_\beta$ on its Nehari set. Let $f(s)=|s|^{p-2}s$, so that $F(s)=\frac1p|s|^p\geq0$. Assumptions (f1)--(f6) hold with $b_1=0$, and the Ambrosetti--Rabinowitz condition of Lemma \ref{lem:AR} holds with $q=p$. With the notation of Section \ref{sec:Abstract}, we have $\Omega=\mathcal{G}$, $\lambda_1=1$ and, setting $\lambda:=\beta-1+\lambda_1(\mathcal{G})$, the definition of the norm of $X$ gives $I_\beta=J_\lambda$, where
\begin{equation*}
    J_{\lambda}(u) = \frac{1}{2}\|u\|^2_\lambda - \frac1p\|u\|^p_{L^p}=\frac{1}{2}\Big(\|u'\|^2_{L^2}+\int_{\mathcal{G}}V(x)u^2\,dx+(\lambda+1-\lambda_1(\mathcal{G}))\|u\|^2_{L^2}\Big) - \frac1p\|u\|^p_{L^p}.
\end{equation*}
Hence, for $\lambda>-1$, $u\in X$ is an action ground state for $\lambda$ if and only if $u$ is an action ground state of Problem \eqref{G:pb} for $\beta=\lambda+1-\lambda_1(\mathcal{G})$, and the set $M(\mathcal{G})$ defined in \eqref{M} is exactly the set of $\mu>0$ for which Problem \eqref{G:pb} admits an action ground state of mass $\mu$ for some $\beta>-\lambda_1(\mathcal{G})$.

\begin{lemma}\label{G:H1H2}
Assume \eqref{G:lengths}, ($\mathcal{V}$1)--($\mathcal{V}$2) and $p>2$. Then (f7) holds. Consequently, for every $\lambda>-1$, there exists an action ground state for $\lambda$, and $\mathcal{J}$ is continuous on $(-1,+\infty)$, i.e.\ (H1)--(H2) hold. Moreover, if $u$ is an action ground state for $\lambda$, then $u$ solves Problem \eqref{G:pb} with $\beta=\lambda+1-\lambda_1(\mathcal{G})$, and $u'$ is absolutely continuous on each edge.
\end{lemma}

\begin{proof}
If $u_n\rightharpoonup u$ in $X$, then $u_n\to u$ in $L^p(\mathcal{G})$ by Lemma \ref{G:functional}, so that $\int_{\mathcal{G}}f(u_n)u_n\,dx=\|u_n\|^p_{L^p}\to\|u\|^p_{L^p}$: (f7) holds. Theorem \ref{Theorem4} gives (H1)--(H2). If $u$ is an action ground state, then $J'_\lambda(u)=0$ by Proposition \ref{AGS critical}, which is \eqref{G:weak} with $g=|u|^{p-2}u-\beta u$. Since $u\in L^2\cap L^\infty(\mathcal{G})$ by \eqref{G:Linfty}, $g\in L^2(\mathcal{G})$, and the description of $D(L)$ recalled above concludes the proof.
\end{proof}

It remains to study the behavior of $\mathcal{J}$ at $-1$ and at $+\infty$. Since $F\geq0$ and, by Lemma \ref{G:functional}(2), $\lambda_1=1$ is attained, condition $(A_0)$ follows directly from Proposition \ref{eigenvalue}. Concerning the limit at infinity, we have the following result.

\begin{proposition}\label{G:Ainfty}
Assume \eqref{G:lengths} and ($\mathcal{V}$1)--($\mathcal{V}$2). Then:
\begin{enumerate}
\item if $2<p<6$, $\displaystyle\lim_{\lambda\to+\infty}\frac{\mathcal{J}(\lambda)}{\lambda}=+\infty$, i.e.\ $(A_\infty)$ holds;
\item if $p>6$, $\displaystyle\lim_{\lambda\to+\infty}\frac{\mathcal{J}(\lambda)}{\lambda}=0$;
\item if $p=6$, $\displaystyle\limsup_{\lambda\to+\infty}\frac{\mathcal{J}(\lambda)}{\lambda}<+\infty$; in particular $(A_\infty)$ does not hold.
\end{enumerate}
\end{proposition}

\begin{proof}
(1) Let $E$ and $\mathcal{E}(\mu)$ be as defined before Lemma \ref{lemmaDoSeTi}, and let $u\in X$ with $\|u\|^2_{L^2}=\mu$. Using $V\geq-V_-$, \eqref{G:AP21} with $\varepsilon=1/(2\|V_-\|_{BS})$ (any $\varepsilon>0$ if $V_-=0$) and \eqref{G:Linfty}, we get
\begin{equation*}
E(u)\geq \frac14\|u'\|^2_{L^2}-C\mu-\frac{\mu}{p}\Big(2\mu^{\frac12}\|u'\|_{L^2}+\underline{l}^{-1}\mu\Big)^{\frac{p-2}{2}},
\end{equation*}
for some $C>0$ independent of $u$. Since $\frac{p-2}{2}<2$, the right-hand side is bounded from below, so $\mathcal{E}(\mu)>-\infty$ for every $\mu>0$, and we conclude by Proposition \ref{verificationAinfini}.

(2) Let $e\in\mathbb{E}$ be identified with $[0,l_e]$, let $x_0:=l_e/2$ and let $w\in C^\infty_c(\R)\setminus\{0\}$. For $\lambda$ large, the function
\begin{equation*}
w_\lambda(x):=\lambda^{\frac1{p-2}}\,w\big(\sqrt\lambda\,(x-x_0)\big)
\end{equation*}
is supported in $e$, and we extend it by $0$ to $\mathcal{G}$. Set $a:=\frac{p+2}{2(p-2)}$. A change of variables gives
\begin{equation*}
\|w_\lambda'\|^2_{L^2}+\lambda\|w_\lambda\|^2_{L^2}=\lambda^{a}\|w\|^2_{H^1(\R)},
\qquad
\|w_\lambda\|^p_{L^p}=\lambda^{a}\|w\|^p_{L^p(\R)},
\end{equation*}
while the remaining terms of $\|w_\lambda\|^2_\lambda$ are of lower order:
\begin{equation*}
\Big|\int_{\mathcal{G}}V w_\lambda^2\,dx\Big|+|1-\lambda_1(\mathcal{G})|\,\|w_\lambda\|^2_{L^2}\leq \lambda^{a-\frac12}\big(\|w\|^2_{L^\infty}\|V\|_{L^1(e)}+|1-\lambda_1(\mathcal{G})|\,\|w\|^2_{L^2(\R)}\big)=o(\lambda^{a}).
\end{equation*}
Hence $\|w_\lambda\|^2_\lambda=\lambda^{a}\big(\|w\|^2_{H^1(\R)}+o(1)\big)$ as $\lambda\to+\infty$ and, by Proposition \ref{MP},
\begin{equation*}
0\leq\mathcal{J}(\lambda)\leq\max_{t\geq0}J_\lambda(tw_\lambda)=\Big(\frac12-\frac1p\Big)\Big(\frac{\|w_\lambda\|_\lambda^{2}}{\|w_\lambda\|_{L^p}^{2}}\Big)^{\frac{p}{p-2}}
=\lambda^{a}\Big(\frac12-\frac1p\Big)\Big(\frac{\|w\|^{2}_{H^1(\R)}+o(1)}{\|w\|^2_{L^p(\R)}}\Big)^{\frac{p}{p-2}}.
\end{equation*}
Since $p>6$ is equivalent to $a<1$, we obtain $\mathcal{J}(\lambda)/\lambda\to0$.

(3) The computation in (2) is valid for every $p>2$. If $p=6$, then $a=1$ and it gives $\limsup_{\lambda\to+\infty}\mathcal{J}(\lambda)/\lambda<+\infty$.
\end{proof}

We can now state our main result concerning the set $M(\mathcal{G})$. Note that $p=6$ is the mass critical exponent in dimension one.

\begin{theorem}\label{G:main}
Assume \eqref{G:lengths} and ($\mathcal{V}$1)--($\mathcal{V}$2).
\begin{enumerate}
\item If $2<p<6$, then $M(\mathcal{G})=(0,+\infty)$.
\item If $p\geq6$, then $\displaystyle \Sigma:=\sup_{\lambda>-1}\frac{\mathcal{J}(\lambda)}{\lambda+1}<+\infty$ and there exists $\mu^*\in\big[2\Sigma,\tfrac{2p}{p-2}\Sigma\big]$ such that
\begin{equation*}
(0,\mu^*)\subset M(\mathcal{G})\subset(0,\mu^*] .
\end{equation*}
If moreover $p>6$, then $M(\mathcal{G})=(0,\mu^*]$.
\end{enumerate}
\end{theorem}

\begin{proof}
By Lemma \ref{G:H1H2}, (H1)--(H2) hold and, as observed above, $(A_0)$ holds by Proposition \ref{eigenvalue}.

(1) By Proposition \ref{G:Ainfty}(1), $(A_\infty)$ holds and Theorem \ref{Theorem3.1} gives $M(\mathcal{G})=(0,+\infty)$.

(2) By Proposition \ref{eigenvalue} and Proposition \ref{G:Ainfty}(2)-(3), the continuous positive function $\lambda\mapsto\mathcal{J}(\lambda)/(\lambda+1)$ tends to $0$ at $-1$ and is bounded at $+\infty$, so that $\Sigma$ is finite and positive. Theorem \ref{Theorem3.1} gives $\mu^*\geq2\Sigma$ with $(0,\mu^*)\subset M(\mathcal{G})\subset(0,\mu^*]$, and Proposition \ref{A01}, with $\overline C=\frac{2p}{p-2}$ given by the Ambrosetti--Rabinowitz condition, gives $\mu^*\leq\frac{2p}{p-2}\Sigma$. If $p>6$, then $\mathcal{J}(\lambda)/(\lambda+1)$ tends to $0$ at $+\infty$ as well, so that both quantities in \eqref{bornem} vanish, Proposition \ref{complement} applies and $\mu^*\in M(\mathcal{G})$. If $p=6$, whether $\mu^*\in M(\mathcal{G})$ is not known, since the first inequality in \eqref{bornem} cannot be checked.
\end{proof}

\subsection{A fork graph: failure of (H1) and a gap in the set of masses}
\label{broom}

In the proofs of Theorems \ref{Theorem3.1} and \ref{Theorem3.2}, Theorem \ref{Theorem3.1L} is used with $a=-\lambda_1$ and $c=+\infty$, which is optimal when (H1) and (H2) hold. We now use it on two windows, one with $c<+\infty$ and one with $a>-\lambda_1$, on the fork (the $n$-fork of \cite[Corollary 5.2]{AdSeTi16}, also studied in \cite{AgCoTa25}), which Adami, Serra and Tilli used to show that energy ground states may fail to exist on a graph with one half-line \cite[Theorem 5.1 and Corollary 5.2]{AdSeTi16}. As we shall see, on the fork, (H2) holds but, when it has many pendants, (H1) fails on an interval of values of $\lambda$ that separates the two windows, and the set of masses is not an interval. Proposition \ref{broom:prop}(2) below is an action counterpart of the result of \cite{AdSeTi16}, based on the same idea: a function on a core of small diameter is almost constant there.

\begin{figure}[ht]
\centering
\begin{tikzpicture}[every node/.style={font=\small}]
\foreach \ang/\lab in {128/{e_1},151/{e_2},209/{e_{n-1}},232/{e_n}} {
  \draw[thick] (0,0) -- (\ang:2.4);
  \fill (\ang:2.4) circle (1.7pt);
  \node at (\ang:2.85) {$\lab$};
}
\foreach \y in {-0.35,0,0.35} \fill (-2.1,\y) circle (0.7pt);
\path (0,0) -- node[pos=0.55,above right=-1pt] {$\ell$} (128:2.4);
\draw[thick] (0,0) -- (5,0);
\draw[thick,dashed] (5,0) -- (6.3,0);
\node[above] at (3,0) {$\mathcal{H}$};
\fill (0,0) circle (2.2pt);
\node[below right] at (0,0) {$v$};
\end{tikzpicture}
\caption{The fork $\mathcal{F}_{n,\ell}$: $n$ pendants $e_1,\dots,e_n$ of length $\ell$ and a half-line $\mathcal{H}$, attached at the vertex $v$.}
\label{broom:fig}
\end{figure}
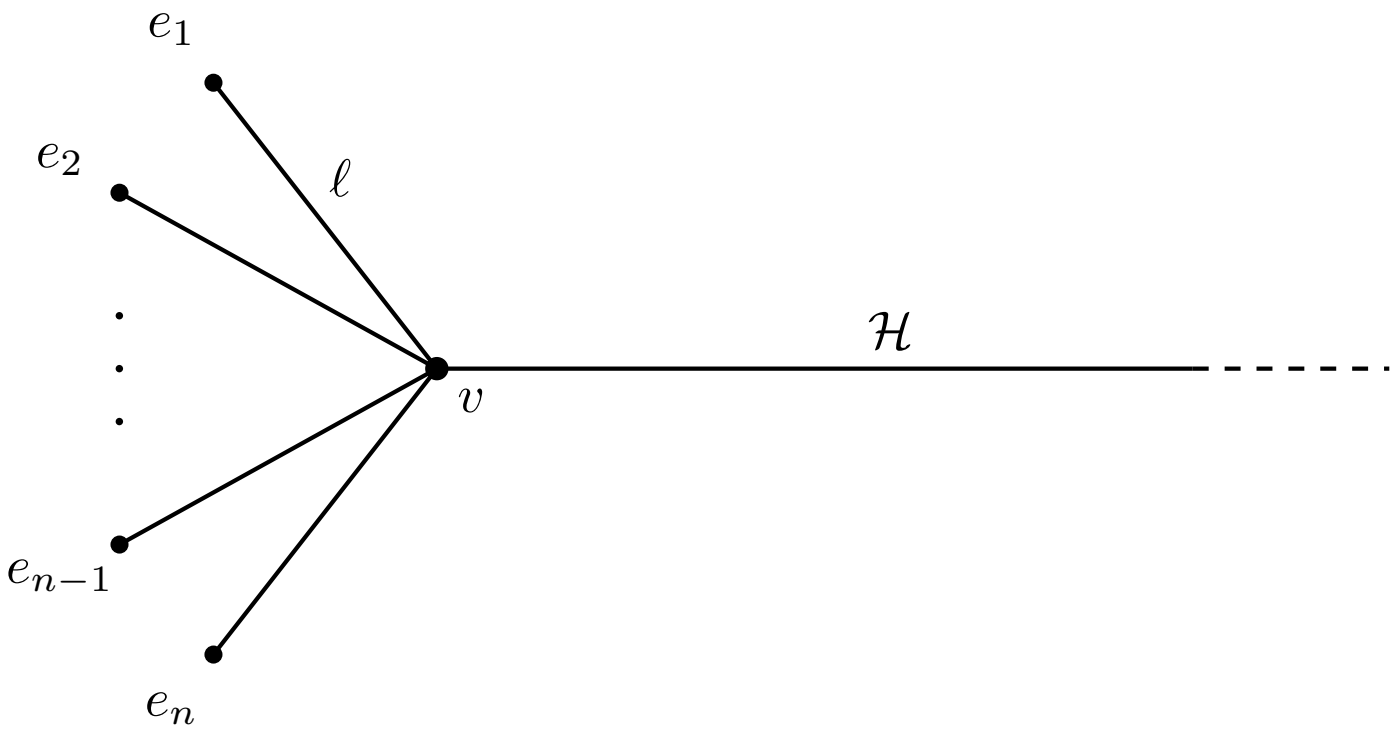

Throughout this subsection, $2<p<6$ is fixed. For $n\geq2$ and $\ell>0$, the fork $\mathcal{F}_{n,\ell}$ consists of a half-line $\mathcal{H}\simeq[0,+\infty)$ and $n$ pendants $e_1,\dots,e_n\simeq[0,\ell]$, attached at a vertex $v$, which corresponds to $x=0$ on every edge, see Figure \ref{broom:fig}; we write $K:=e_1\cup\dots\cup e_n$. Given $n\geq2$ and $\ell>0$, we take $\Omega=\mathcal{F}_{n,\ell}$, $X=H^1(\mathcal{F}_{n,\ell})$ with $\|u\|^2=\|u'\|^2_{L^2}+\|u\|^2_{L^2}$, and $f(s)=|s|^{p-2}s$; the level $\mathcal{J}$ and the set of masses $M(\mathcal{F}_{n,\ell})$ depend on $n$ and $\ell$. The action ground states for $\lambda>-1$ are then those of Problem \eqref{G:pb} on $\mathcal{G}=\mathcal{F}_{n,\ell}$, with $V\equiv0$ and $\beta=\lambda+1$ (here $\lambda_1(\mathcal{G})=0$), namely of
\begin{equation}
\label{G:E1}
    \begin{cases}
    -u'' + (\lambda+1) u  = |u|^{p-2}u \quad &\text{on every edge of } \mathcal{F}_{n,\ell}, \\
    u \text{ is continuous} &\text{on } \mathcal{F}_{n,\ell}, \\
    \displaystyle  \sum_{e \in \mathbb{E}_v} \frac{du}{dn_e} (v) = 0 \quad &\text{for every } v \in \mathbb{V}.
    \end{cases}
\end{equation}
Let us check that the abstract framework applies. Integrating $(u^2)'$ along an injective path to infinity gives $\|u\|^2_{L^\infty}\leq2\|u\|_{L^2}\|u'\|_{L^2}$, which implies (X1)(b); (X1)(c) follows from the compactness of $H^1(I)\hookrightarrow C(I)$ for bounded intervals $I$; and $\lambda_1=1$ (test with $1$ on $K$ and $(1-x/k)^+$ on $\mathcal{H}$, $k\to\infty$). On $\mathcal{N}_\lambda(\mathcal{F}_{n,\ell})$, we have $J_\lambda(u)=(\frac12-\frac1p)\|u\|^2_\lambda\geq(\frac12-\frac1p)(\lambda+1)\|u\|^2_{L^2}$. This is (f8), so $\mathcal{J}$ is continuous on $(-1,+\infty)$ by Theorem \ref{theorem5}.

Let $\kappa:=\frac12-\frac1p$ and $\alpha:=\frac{p+2}{2(p-2)}>1$. Let $\phi$ be the unique positive even solution of $-\phi''+\phi=\phi^{p-1}$ on $\R$ that tends to $0$ at infinity, and set
\begin{equation*}
P:=\|\phi\|^p_{L^p(\R)}=\|\phi\|^2_{H^1(\R)},\qquad s_1:=\kappa P,\qquad c_p:=\tfrac12P^{\frac{6-p}{p+2}},
\end{equation*}
where $\|w\|^2_{H^1}:=\|w'\|^2_{L^2}+\|w\|^2_{L^2}$; these quantities depend only on $p$. For a metric graph $\mathcal{G}$, we set
\begin{equation*}
I(w):=\frac12\|w\|^2_{H^1}-\frac1p\|w\|^p_{L^p},\qquad
c(\mathcal{G}):=\inf\big\{I(w) : w\in H^1(\mathcal{G})\setminus\{0\},\ \|w\|^2_{H^1}=\|w\|^p_{L^p}\big\},
\end{equation*}
that is, $c(\mathcal{G})$ is the infimum of $I$ on its Nehari set. The levels $\mathcal{J}$ of the forks $\mathcal{F}_{n,\ell}$ are all expressed through the numbers $c(\mathcal{F}_{n,L})$, by means of the following scaling.

\begin{lemma}\label{broom:scaling}
Let $n\geq2$, $\ell>0$, $\lambda>-1$ and $L:=\sqrt{\lambda+1}\,\ell$. The map $w\mapsto u$, where $u(x):=(\lambda+1)^{\frac1{p-2}}w(\sqrt{\lambda+1}\,x)$, is a bijection from $H^1(\mathcal{F}_{n,L})$ onto $H^1(\mathcal{F}_{n,\ell})$ such that
\begin{equation*}
\|u\|^2_\lambda=(\lambda+1)^{\alpha}\|w\|^2_{H^1},\qquad
\|u\|^p_{L^p}=(\lambda+1)^{\alpha}\|w\|^p_{L^p},\qquad
\|u\|^2_{L^2}=(\lambda+1)^{\alpha-1}\|w\|^2_{L^2}.
\end{equation*}
Consequently, it maps the Nehari set of $I$ on $\mathcal{F}_{n,L}$ onto $\mathcal{N}_\lambda(\mathcal{F}_{n,\ell})$, with $J_\lambda(u)=(\lambda+1)^{\alpha}I(w)$, and the minimizers for $c(\mathcal{F}_{n,L})$ onto the action ground states for $\lambda$ on $\mathcal{F}_{n,\ell}$. In particular,
\begin{equation*}
\mathcal{J}(\lambda)=(\lambda+1)^{\alpha}c(\mathcal{F}_{n,L}).
\end{equation*}
\end{lemma}

\begin{proof}
The change of variables $y=\sqrt{\lambda+1}\,x$ on each edge gives the three identities, since $\frac{2}{p-2}+\frac12=\frac{p}{p-2}-\frac12=\alpha$; the other assertions follow immediately.
\end{proof}

For all $n\geq2$ and $L>0$, the graph $\mathcal{F}_{n,L}$ belongs to the class $\mathbf{G}$ of \cite[Definition 2.1]{DeDoGaSeTr26}, the functional $I$ is their $J_1$, and \cite[Proposition 4.1]{DeDoGaSeTr26} gives $\frac{s_1}2\leq c(\mathcal{F}_{n,L})\leq s_1$. Hence, by Lemma \ref{broom:scaling}, for all $n\geq2$ and $\ell>0$, the level $\mathcal{J}$ of $\mathcal{F}_{n,\ell}$ satisfies
\begin{equation}\label{broom:bounds}
\tfrac{s_1}2(\lambda+1)^\alpha\leq\mathcal{J}(\lambda)\leq s_1(\lambda+1)^\alpha\qquad\text{for all }\lambda>-1.
\end{equation}

For all $n\geq2$ and $L>0$, Proposition \ref{MP}, applied on $\mathcal{F}_{n,L}$ with $\lambda=0$ (there, $J_0=I$, so that $c(\mathcal{F}_{n,L})=\mathcal{J}(0)$), shows that $c(\mathcal{F}_{n,L})$ is the infimum of $\max_{\tau\geq0}I(\tau w)$ over $w\in H^1(\mathcal{F}_{n,L})\setminus\{0\}$. Since $\max_{\tau\geq0}I(\tau w)=\kappa\big(\|w\|^2_{H^1}/\|w\|^2_{L^p}\big)^{\frac p{p-2}}$ for $w\neq0$ and $s_1=\kappa P$, we obtain the following criterion, which will be our tool to show that $c(\mathcal{F}_{n,L})$ is attained:
\begin{equation}\label{broom:criterion}
c(\mathcal{F}_{n,L})<s_1\qquad\text{as soon as}\qquad \|w\|^{2p}_{H^1}<P^{p-2}\|w\|^{2p}_{L^p}\ \text{ for some } w\in H^1(\mathcal{F}_{n,L})\setminus\{0\}.
\end{equation}

\begin{lemma}\label{broom:basic}
Let $n\geq2$ and $L>0$. If $c(\mathcal{F}_{n,L})<s_1$, then $c(\mathcal{F}_{n,L})$ is attained. Up to its sign, every minimizer $u$ for $c(\mathcal{F}_{n,L})$ is a positive classical solution of $-u''+u=u^{p-1}$ on every edge, with the Kirchhoff condition at $v$ and $u'=0$ at the free endpoints. Moreover, if $u>0$, then $u=\phi(\cdot+t)$ on $\mathcal{H}$ for some $t\in\R$, and, in all cases, $c_p\leq\|u\|^2_{L^2}\leq P$.
\end{lemma}

\begin{proof}
As $\mathcal{F}_{n,L}$ is noncompact with finitely many edges, its level at infinity is $s_1$ \cite[Proposition 4.6]{DeDoGaSeTr26}, so the first claim follows from \cite[Theorem 1.3(i)]{DeDoGaSeTr26}. A minimizer $u$ is a weak solution by Proposition \ref{AGS critical} (applied on $\mathcal{F}_{n,L}$ with $\lambda=0$), hence a classical one with the stated vertex conditions. As $|u|$ is also a minimizer, it is a nonnegative solution, hence positive \cite[Remark 3.1]{DeDoGaSeTr26}, so $u$ has constant sign. Assume $u>0$. On $\mathcal{H}$, the quantity $\frac12u'^2-\frac12u^2+\frac1pu^p$ is constant and, as $u,u'\in L^2(\mathcal{H})$, tends to $0$ along a sequence. Hence $(u,u')$ lies on the homoclinic orbit of $\phi$, and $u=\phi(\cdot+t)$ by uniqueness for the Cauchy problem. Finally, $C:=c(\mathcal{F}_{n,L})/\kappa\in[\frac P2,P]$ satisfies
\begin{equation}\label{L22}
\|u\|^2_{L^2}\leq\|u\|^2_{H^1}=\|u\|^p_{L^p}=C\leq P.
\end{equation}
Moreover, as $\|u\|^p_{L^p}\leq\|u\|^{p-2}_{L^\infty}\|u\|^2_{L^2}$, $\|u\|^2_{L^\infty}\leq2\|u\|_{L^2}\|u'\|_{L^2}$ and $\|u'\|^2_{L^2}\leq C$, we have
\begin{equation*}
C\leq2^{\frac{p-2}{2}}\|u\|^{\frac{p+2}{2}}_{L^2}C^{\frac{p-2}{4}},
\end{equation*}
whence, as $p<6$ and $C\geq\frac P2$,
\begin{equation*}
\|u\|^2_{L^2}\geq2^{-\frac{2(p-2)}{p+2}}C^{\frac{6-p}{p+2}}\geq2^{-\frac{2(p-2)}{p+2}}\Big(\frac{P}{2}\Big)^{\frac{6-p}{p+2}}=c_p. \qedhere
\end{equation*}
\end{proof}

We now study whether $c(\mathcal{F}_{n,L})$ is attained. The restriction of $\phi$ to $[0,+\infty)$ is half of a soliton: it carries half of $\|\phi\|^2_{H^1(\R)}$ and half of $\|\phi\|^p_{L^p(\R)}$, that is, $\frac P2$ each. Our test functions and estimates are built from it, through the following quantities, defined for $L\geq0$:
\begin{equation*}
A(L):=\int_0^L(\phi'^2+\phi^2)\,dx,\qquad B(L):=\int_0^L\phi^p\,dx,\qquad T(L):=\frac P2-A(L)=\int_L^{+\infty}(\phi'^2+\phi^2)\,dx.
\end{equation*}
Note that $B$ is increasing and $T$ is decreasing. We also set, for $L\geq0$, $\eta_L:=\sqrt{LP}$ and, when $\eta_L<\frac12$,
\begin{equation*}
\Xi(L):=\max\Big\{\Big(\frac P2+A\big(\phi^{-1}(1-\eta_L)\big)\Big)(1-2\eta_L)^{-2},\ \frac{\cosh^pL}{\sqrt{p(p-2)}}\Big\},
\end{equation*}
where $\phi^{-1}$ is the inverse of $\phi|_{[0,+\infty)}$, which decreases from $\phi(0)=(\frac p2)^{\frac1{p-2}}>1$ to $0$, so that $\phi^{-1}(1-\eta_L)$ is well defined, and $\Xi$ is increasing. All these functions of $L$ depend only on $p$.

The next proposition shows that minimizers exist when the pendants are long, or when their total length is small, in the sense that $2nB(L)\leq P$, and that they do not exist when the pendants are short but their total length $nL$ is large.

\begin{proposition}\label{broom:prop}
Let $n\geq2$ and $L>0$.
\begin{enumerate}[label=\textup{(\arabic*)}]
\item If $2nB(L)\leq P$ or $\frac2P(n-1)T(L)<2^{\frac{p-2}p}-1$, then $c(\mathcal{F}_{n,L})<s_1$ and $c(\mathcal{F}_{n,L})$ is attained.
\item If $\eta_L<\frac12$ and $nL>\Xi(L)$, then $c(\mathcal{F}_{n,L})=s_1$ and $c(\mathcal{F}_{n,L})$ is not attained.
\end{enumerate}
\end{proposition}

\begin{proof}
(1) By \eqref{broom:criterion} and Lemma \ref{broom:basic}, it suffices to find $w\in H^1(\mathcal{F}_{n,L})\setminus\{0\}$ with $\|w\|^{2p}_{H^1}<P^{p-2}\|w\|^{2p}_{L^p}$.
\smallskip

\emph{Small total length.} Assume $2nB(L)\leq P$, and let $w:=\phi(\mathrm{dist}(\cdot,v))$, that is, $w(x)=\phi(x)$ on every edge. Each pendant contributes $A(L)$ to $\|w\|^2_{H^1}$ and $B(L)$ to $\|w\|^p_{L^p}$, and $\mathcal{H}$ contributes $\frac P2$ to both, so that
\begin{equation}\label{E3}
\|w\|^2_{H^1}=\frac P2+nA(L)\qquad\text{and}\qquad\|w\|^p_{L^p}=\frac P2+nB(L)\leq P.
\end{equation}
Multiplying the equation of $\phi$ by $\phi$ and integrating by parts on $[0,L]$ gives $A(L)-B(L)=\phi(L)\phi'(L)<0$, since $\phi'(0)=0$ and $\phi'<0$ on $(0,+\infty)$. Hence, we get from \eqref{E3} $\|w\|^2_{H^1}<\|w\|^p_{L^p}\leq P$, and
\begin{equation*}
\|w\|^{2p}_{H^1}<\big(\|w\|^p_{L^p}\big)^{p-2}\,\|w\|^{2p}_{L^p}\leq P^{p-2}\|w\|^{2p}_{L^p}.
\end{equation*}

\smallskip
\emph{Long pendants.} Assume $\frac2P(n-1)T(L)<2^{\frac{p-2}p}-1$, and let $w$ be the soliton centred at the free endpoint of $e_1$: $w(x):=\phi(L-x)$ on $e_1$ and $w(x):=\phi(L+x)$ on the other edges (compare \cite[Proposition 4.1]{AdSeTi16}). The pendant $e_1$ contributes $A(L)$ to $\|w\|^2_{H^1}$ and $B(L)$ to $\|w\|^p_{L^p}$, the half-line $\mathcal{H}$ contributes $T(L)$ and $\int_L^{+\infty}\phi^p$, and each of the other $n-1$ pendants contributes $\int_L^{2L}(\phi'^2+\phi^2)\leq T(L)$ to $\|w\|^2_{H^1}$. Hence
\begin{equation*}
\|w\|^2_{H^1}\leq A(L)+nT(L)=\frac P2+(n-1)T(L)\qquad\text{and}\qquad\|w\|^p_{L^p}\geq B(L)+\int_L^{+\infty}\phi^p=\frac P2,
\end{equation*}
so that, by assumption,
\begin{equation*}
\|w\|^{2p}_{H^1}<\Big(\frac P2\Big)^p2^{p-2}=P^{p-2}\Big(\frac P2\Big)^2\leq P^{p-2}\|w\|^{2p}_{L^p}.
\end{equation*}
By \cite[Theorem 4.12(i)]{DeDoGaSeTr26}, see also \cite[Proposition 3.4]{AgCoTa25}, $c(\mathcal{F}_{n,L})$ is attained when $L$ exceeds a constant depending only on $p$; the assumption above gives an explicit threshold, which depends on $n$.

\medskip
(2) Assume that $\eta:=\eta_L<\frac12$ and $nL>\Xi(L)$. As $c(\mathcal{F}_{n,L})\leq s_1$, and as $c(\mathcal{F}_{n,L})$ is attained if $c(\mathcal{F}_{n,L})<s_1$ by Lemma \ref{broom:basic}, it suffices to show that $c(\mathcal{F}_{n,L})$ is not attained. Assume by contradiction that it is. By Lemma \ref{broom:basic}, it has a minimizer $u>0$ which solves $-u''+u=u^{p-1}$ on every edge, with the Kirchhoff condition at $v$ and $u'=0$ at the free endpoints, and such that $u=\phi(\cdot+t)$ on $\mathcal{H}$ for some $t\in\R$. As $u$ lies on the Nehari set, $\|u\|^2_{H^1}=\|u\|^p_{L^p}=c(\mathcal{F}_{n,L})/\kappa\leq P$. Let $\delta:=u(v)=\phi(t)$ and $u_i:=u|_{e_i}$. We shall show that $nL\leq\Xi(L)$, which contradicts the assumption.

\smallskip
\emph{Three preliminary facts.} First, $u$ is almost constant on $K$: for $x\in e_i$, by the Cauchy--Schwarz inequality,
\begin{equation}\label{L1}
|u(x)-\delta|\leq\int_0^x|u_i'|\,dy\leq\sqrt L\,\|u'\|_{L^2}\leq\sqrt{LP}=\eta.
\end{equation}
Second, multiplying the equation by $u_i$, integrating over $e_i$, summing over $i$, and using $u_i'(L)=0$ and the Kirchhoff condition $\sum_{1\leq i\leq n}u_i'(0)=-(u|_{\mathcal{H}})'(0)=-\phi'(t)$, we obtain
\begin{equation}\label{L2}
\int_K(u'^2+u^2-u^p)\,dx=-\delta\sum_{1\leq i\leq n}u_i'(0)=\delta\,\phi'(t).
\end{equation}
Third, as $u=\phi(\cdot+t)$ on $\mathcal{H}$, $\int_{\mathcal{H}}(u'^2+u^2)\,dx=\int_t^{+\infty}(\phi'^2+\phi^2)\,dx$, which equals $\frac P2-A(t)$ if $t\geq0$, and is at least $\frac P2$ if $t\leq0$.

\smallskip
\emph{Case $t>0$.} Then $\phi'(t)<0$, so that, in view of \eqref{L2}, $\int_K(u'^2+u^2-u^p)<0$: we have $u^p>u^2$ somewhere on $K$, that is, $\max_Ku>1$. Using \eqref{L1}, $\delta>1-\eta$ and $u>1-2\eta$ on $K$. As $\phi$ is decreasing on $[0,+\infty)$, $\phi(t)=\delta>1-\eta$ and $1-\eta<1<\phi(0)$, we have $t<\phi^{-1}(1-\eta)$. Hence, as $\|u\|^2_{H^1}\leq P$ (see \eqref{L22}),
\begin{equation*}
nL(1-2\eta)^2\leq\int_Ku^2\leq\int_K(u'^2+u^2)\leq\frac P2+A(t)<\frac P2+A\big(\phi^{-1}(1-\eta)\big)\leq(1-2\eta)^2\,\Xi(L).
\end{equation*}

\smallskip
\emph{Case $t\leq0$.} Then $\int_{\mathcal{H}}(u'^2+u^2)\geq\frac P2$, so that $\int_K(u'^2+u^2)\leq\frac P2$. If $\delta+\eta\geq1$, then, using \eqref{L1}, $u\geq\delta-\eta\geq1-2\eta$ on $K$, and
\begin{equation*}
nL(1-2\eta)^2\leq\int_Ku^2\leq\frac P2\leq(1-2\eta)^2\,\Xi(L).
\end{equation*}
If $\delta+\eta<1$, then $u\leq\delta+\eta<1$ on $K$, so that $u_i''=u_i(1-u_i^{p-2})>0$: each $u_i$ is convex and, as $u_i'(L)=0$, nonincreasing. We compare $u_i$ with the solution $u_i(L)\cosh(L-\cdot)$ of the linear equation $\zeta''=\zeta$ with the same data at $L$. The function $z:=u_i-u_i(L)\cosh(L-\cdot)$ satisfies $z''-z=-u_i^{p-1}\leq0$ and $z(L)=z'(L)=0$, hence
\begin{equation*}
z(x)=\int_x^L\sinh(y-x)\,(z''-z)(y)\,dy\leq0\qquad\text{for all }x\in[0,L],
\end{equation*}
and, at $x=0$, $\delta\leq u_i(L)\cosh L$. As $u_i$ is nonincreasing, $u_i\geq u_i(L)\geq\delta/\cosh L$ on $e_i$, so that $\int_Ku^p\geq nL\,\delta^p\cosh^{-p}L$. On the other hand, $\int_{\mathcal{H}}u^p=\int_t^{+\infty}\phi^p$ and $\|u\|^p_{L^p}\leq P$. By the evenness of $\phi$, the substitution $s=\phi(y)$ and the identity $\phi'^2=\phi^2-\frac2p\phi^p$, we obtain
\begin{equation*}
\int_Ku^p\leq P-\int_t^{+\infty}\phi^p=\int_{-t}^{+\infty}\phi^p=\int_0^\delta\frac{s^{p-1}}{\sqrt{1-\frac2ps^{p-2}}}\,ds\leq\frac{\delta^p}{\sqrt{p(p-2)}},
\end{equation*}
where the last inequality uses $s\leq\delta<1$. Hence $nL\leq\cosh^pL/\sqrt{p(p-2)}\leq\Xi(L)$.

\smallskip
Hence $nL\leq\Xi(L)$ in all cases, and the proof is complete.
\end{proof}

Note that, as $B(0)=0$, the condition $2nB(L)\leq P$ holds for $L$ small. Hence, for every $n\geq2$, Proposition \ref{broom:prop}(1) and Lemma \ref{broom:basic} give $c_p\leq P$.

We now translate Proposition \ref{broom:prop} into statements on $\lambda$, through $L=\sqrt{\lambda+1}\,\ell$, that is, $\lambda=(L/\ell)^2-1$. For $n\geq2$, we set
\begin{equation}\label{broom:L12}
L_1:=\max\big\{L>0 : 2nB(L)\leq P\big\}
\quad\text{and}\quad
L_2:=\inf\big\{L>0 : \tfrac2P(n-1)T(L)<2^{\frac{p-2}p}-1\big\}.
\end{equation}
As $B$ is continuous and increases from $0$ to $\frac P2$, and $T$ is continuous and decreases from $\frac P2$ to $0$, with $\frac2P(n-1)T(0)=n-1\geq1>2^{\frac{p-2}p}-1$, these numbers are well defined and positive, they depend only on $p$ and $n$, and the assumptions of Proposition \ref{broom:prop}(1) hold exactly for $L\in(0,L_1]\cup(L_2,+\infty)$. Moreover, $B(L_1)=\frac P{2n}$ and $T(L_2)=\frac{P}{2(n-1)}\big(2^{\frac{p-2}p}-1\big)$, so that $L_1\to0$ and $L_2\to+\infty$ as $n\to+\infty$. Hence, for $n$ large, $L_1<L_2$, and Proposition \ref{broom:prop}(1) gives no information for $L\in(L_1,L_2]$; Proposition \ref{broom:prop}(2) shows that, for $n$ large, minimizers actually fail to exist for $L$ in a subinterval of $(L_1,L_2]$. In terms of $\lambda$, this is the content of the following theorem.

\begin{theorem}\label{broom:main}
Let $n\geq2$, let $L_1$ and $L_2$ be given by \eqref{broom:L12}, let $\ell>0$, let $\Omega=\mathcal{F}_{n,\ell}$, and set $\beta_i:=(L_i/\ell)^2$ for $i\in\{1,2\}$.
\begin{enumerate}[label=\textup{(\arabic*)}]
\item For every $\lambda\in(-1,\beta_1-1]\cup(\beta_2-1,+\infty)$, there exists an action ground state for $\lambda$. For every $\mu\in(0,s_1\beta_1^{\alpha-1})$, there exists $\lambda\in(-1,\beta_1-1)$ such that every action ground state for $\lambda$ has mass $\mu$. For every $\mu>(2^{\alpha+1}-1)s_1\beta_2^{\alpha-1}$, there exists $\lambda>\beta_2-1$ such that every action ground state for $\lambda$ has mass $\mu$.
\item Let $0<L_-<L_+$ be such that $\eta_{L_+}<\frac12$ and $nL_->\Xi(L_+)$, and let $\lambda_\pm:=(L_\pm/\ell)^2-1$. Then, for every $\lambda\in[\lambda_-,\lambda_+]$, there is no action ground state for $\lambda$. If, moreover, $PL_-^{2\alpha-2}<c_pL_+^{2\alpha-2}$, then no action ground state, for any $\lambda>-1$, has its mass in $[P(\lambda_-+1)^{\alpha-1},c_p(\lambda_++1)^{\alpha-1}]$, and $M(\mathcal{F}_{n,\ell})$ is not an interval.
\item Let $L_+\in(0,\frac1{4P})$. If $n>\Xi(L_+)/L_+$, then (H1) fails. If $n>(P/c_p)^{\frac1{2\alpha-2}}\,\Xi(L_+)/L_+$, then $M(\mathcal{F}_{n,\ell})$ is not an interval.
\end{enumerate}
\end{theorem}

\begin{proof}
(1) For $\lambda>-1$ and $L:=\sqrt{\lambda+1}\,\ell$, the conditions $L\leq L_1$ and $L>L_2$ mean $\lambda\leq\beta_1-1$ and $\lambda>\beta_2-1$, respectively. Hence the existence claim follows from Proposition \ref{broom:prop}(1) and Lemma \ref{broom:scaling}. In particular, (H1) holds on $(-1,\beta_1-1)$ and on $(\beta_2-1,+\infty)$, and (H2) holds on $(-1,+\infty)$, as seen above. We now apply Theorem \ref{Theorem3.1L} on each window.

\smallskip
\emph{First window: $a_1=-1$ and $c_1=\beta_1-1$.}
Observe that, by  \eqref{broom:bounds}, we have $\mathcal{J}(-1)=0$ and, for all $\lambda>-1$, 
\[
2\frac{\mathcal{J}(\lambda)-\mathcal{J}(-1)}{\lambda+1}= 2\frac{\mathcal{J}(\lambda)}{\lambda+1} \leq2s_1(\lambda+1)^{\alpha-1}
\]
and hence, as $\alpha>1$ and $\mathcal{J}$ is nondecreasing,
\[
2D_+\mathcal{J}(-1)=0.
\] 
Define $\overline\mu_1:=2\sup_{(-1,\beta_1-1)}D^-\mathcal{J}$.
The second implication in \eqref{Dini} and \eqref{broom:bounds} give
\begin{equation*}
\overline\mu_1\geq2\,\frac{\mathcal{J}(\beta_1-1)-\mathcal{J}(-1)}{\beta_1}\geq  s_1\beta_1^{\alpha-1}.
\end{equation*}
Hence, for every $\mu\in(0,s_1\beta_1^{\alpha-1})$, there exists $\overline\lambda_1\in(-1,\beta_1-1)$ such that $2D^-\mathcal{J}(\overline\lambda_1)>\mu$, and Theorem \ref{Theorem3.1L}, applied with $\underline\lambda=-1$ and $\overline\lambda=\overline\lambda_1$, provides $\lambda\in(-1,\beta_1-1)$ such that all the action ground states for $\lambda$ have mass $\mu$.

\smallskip
 \emph{Second window: $a_2=\beta_2-1$ and $c_2=+\infty$.} 
Let $\mu>(2^{\alpha+1}-1)s_1\beta_2^{\alpha-1}$. The second implication in \eqref{Dini}, applied on $[2\beta_2-1,\lambda]$ with $\lambda>2\beta_2-1$, and \eqref{broom:bounds} give
\begin{equation*}
2\sup_{(2\beta_2-1,+\infty)}D^-\mathcal{J}\geq2\,\frac{\mathcal{J}(\lambda)-\mathcal{J}(2\beta_2-1)}{\lambda-2\beta_2+1}\geq2\,\frac{\frac{s_1}2(\lambda+1)^\alpha-\mathcal{J}(2\beta_2-1)}{\lambda-2\beta_2+1},
\end{equation*}
which tends to $+\infty$ as $\lambda\to+\infty$, since $\alpha>1$. Hence there exists $\overline\lambda_2>2\beta_2-1$ such that $2D^-\mathcal{J}(\overline\lambda_2)>\mu$. On the other hand, the first implication in \eqref{Dini}, applied on $[\beta_2-1,2\beta_2-1]$, and \eqref{broom:bounds} give
\begin{equation*}
\begin{aligned}
2\inf_{(\beta_2-1,2\beta_2-1)}D_+\mathcal{J}
&\leq2\,\frac{\mathcal{J}(2\beta_2-1)-\mathcal{J}(\beta_2-1)}{\beta_2}\\
&\leq\frac2{\beta_2}\Big(s_1(2\beta_2)^\alpha-\frac{s_1}2\beta_2^\alpha\Big)=(2^{\alpha+1}-1)\,s_1\beta_2^{\alpha-1}<\mu.
\end{aligned}
\end{equation*}
Hence there exists $\underline\lambda_2\in(\beta_2-1,2\beta_2-1)$ such that $2D_+\mathcal{J}(\underline\lambda_2)<\mu$. As $\beta_2-1<\underline\lambda_2<\overline\lambda_2$, Theorem \ref{Theorem3.1L} provides $\lambda\in(\underline\lambda_2,\overline\lambda_2)$ such that all the action ground states for $\lambda$ have mass $\mu$.

\medskip
(2) Let $\lambda\in[\lambda_-,\lambda_+]$ and $L:=\sqrt{\lambda+1}\,\ell$, so that $L\in[L_-,L_+]$. As $L\mapsto\eta_L$ and $\Xi$ are increasing, $\eta_L\leq\eta_{L_+}<\frac12$ and $\Xi(L)\leq\Xi(L_+)<nL_-\leq nL$. By Proposition \ref{broom:prop}(2), $c(\mathcal{F}_{n,L})$ is not attained, so that, by Lemma \ref{broom:scaling}, there is no action ground state for $\lambda$.

Next, for every $\lambda>-1$, by Lemmas \ref{broom:scaling} and \ref{broom:basic}, the masses of the action ground states for $\lambda$ lie in $[c_p(\lambda+1)^{\alpha-1},P(\lambda+1)^{\alpha-1}]$. As $\alpha>1$, these masses are less than $P(\lambda_-+1)^{\alpha-1}$ if $\lambda<\lambda_-$, and greater than $c_p(\lambda_++1)^{\alpha-1}$ if $\lambda>\lambda_+$. Since $(\lambda_\pm+1)^{\alpha-1}=(L_\pm/\ell)^{2\alpha-2}$, the interval $[P(\lambda_-+1)^{\alpha-1},c_p(\lambda_++1)^{\alpha-1}]$ is nonempty when $PL_-^{2\alpha-2}<c_pL_+^{2\alpha-2}$, and it then contains no mass of an action ground state. As $M(\mathcal{F}_{n,\ell})$ contains arbitrarily small and arbitrarily large masses by (1), it is not an interval.

\medskip
(3) Let $L_+\in(0,\frac1{4P})$, so that $\eta_{L_+}=\sqrt{L_+P}<\frac12$.
 If $n>\Xi(L_+)/L_+$, then every $L_-\in(\Xi(L_+)/n,L_+)$ satisfies the assumptions of (2), so that (H1) fails. If $n>(P/c_p)^{\frac1{2\alpha-2}}\,\Xi(L_+)/L_+$, then every $L_-\in(\Xi(L_+)/n,(c_p/P)^{\frac1{2\alpha-2}}L_+)$ satisfies $PL_-^{2\alpha-2}<c_pL_+^{2\alpha-2}$ and, as $c_p\leq P$ (see the remark following the proof of Proposition \ref{broom:prop}), $L_-<L_+$; by (2), $M(\mathcal{F}_{n,\ell})$ is not an interval.
\end{proof}

\begin{remark}\label{broom:windows}
For $n\geq2$ and $\ell>0$, Theorem \ref{broom:main} uses Theorem \ref{Theorem3.1L} on the windows $(-1,\beta_1-1)$, with $c<+\infty$, and $(\beta_2-1,+\infty)$, with $a>-\lambda_1$; if moreover $n>\Xi(L_+)/L_+$ for some $L_+\in(0,\frac1{4P})$, they cannot be merged, since (H1) fails between them. Note that the thresholds on $n$ in Theorem \ref{broom:main}(3) depend only on $p$ and $L_+$; in particular, they do not depend on $\ell$, which only enters through $\beta_1$, $\beta_2$ and $\lambda_\pm$.

By Theorems \ref{Theorem3.1} and \ref{Theorem3.2}, the set of masses is an interval whenever (H1) and (H2) hold together with $(A_0)$ or $(A_\infty)$. For all $n\geq2$ and $\ell>0$, (H2) holds on $\mathcal{F}_{n,\ell}$ by Theorem \ref{theorem5}, and both $(A_0)$ and $(A_\infty)$ hold by \eqref{broom:bounds}, as $\alpha>1$. Hence Theorem \ref{broom:main} shows that this interval structure can be lost when (H1) fails on an interval of values of $\lambda$. Indeed, let $L_+:=\frac1{8P}$, and let $n_p$ be the least integer $n\geq2$ with $n>(P/c_p)^{\frac1{2\alpha-2}}\,\Xi(L_+)/L_+$; it depends only on $p$. Let $n\geq n_p$ and $\ell>0$. As $c_p\leq P$, Theorem \ref{broom:main}(2) applies with this $L_+$ and any $L_-\in(\Xi(L_+)/n,(c_p/P)^{\frac1{2\alpha-2}}L_+)$, see the proof of (3). It gives $\lambda_-<\lambda_+$ such that no action ground state exists for $\lambda\in[\lambda_-,\lambda_+]$, so that $[\lambda_-,\lambda_+]\subset(\beta_1-1,\beta_2-1]$ by Theorem \ref{broom:main}(1). Moreover, $M(\mathcal{F}_{n,\ell})$ contains arbitrarily small and arbitrarily large masses, by Theorem \ref{broom:main}(1), but it is not an interval.

By contrast, for $n=3$, $c(\mathcal{F}_{3,L})<s_1$ for every $L>0$ \cite[Theorem 4.8]{DeDoGaSeTr26}, so that (H1) holds by Lemmas \ref{broom:scaling} and \ref{broom:basic}, and Theorem \ref{Theorem3.1} gives $M(\mathcal{F}_{3,\ell})=(0,+\infty)$ for every $\ell>0$; in particular, $n_p\geq4$.
\end{remark}

\begin{remark}

In \cite[Theorem 1.5]{AgCoTa25}, it is shown that for every $p>2$, $n\geq 2$ and $L>0$, the functional $I$ has a least action solution (called an action ground state there) on $\mathcal{F}_{n,L}$. Theorem~\ref{broom:main}(2) illustrates that least action solutions may exist even if an action ground state does not exist. We refer to \cite{DeDoGaSe23} for other examples in this direction.
\end{remark}

\subsection{{On a fourth order NLS equation}}
\label{bilaplacian}

Let $N\geq1$, $\beta\in\R$ and
\begin{equation*}
2<p<2^{**}:=\begin{cases}\frac{2N}{N-4} & \text{if } N\geq5,\\ +\infty & \text{if } N\leq 4.\end{cases}
\end{equation*}
We study the fourth order equation
\begin{equation}
\label{B:pb}
        \Delta^2 u - \beta \Delta u + \lambda u = |u|^{p-2}u \quad \text{in } \R^N .
\end{equation}
Here $\beta$ is fixed while $\lambda$ varies. Our goal is to analyze the range of $\mu>0$ such that Equation \eqref{B:pb} possesses an action ground state $u\in H^2(\R^N)$ with $\|u\|^2_{L^2}=\mu$ for some associated $\lambda>\lambda_\beta$.

\medbreak
We first identify the range of $\lambda$ for which the quadratic part of Equation \eqref{B:pb} is coercive. Setting
\begin{equation*}
\lambda_\beta:=\begin{cases} 0 & \text{if } \beta\geq0,\\ \frac{\beta^2}{4} & \text{if } \beta<0,\end{cases}
\end{equation*}
we have, by Plancherel's identity,
\begin{equation}\label{B:symbol}
\|\Delta u\|^2_{L^2}+\beta\|\nabla u\|^2_{L^2}+\lambda\|u\|^2_{L^2}=\int_{\R^N}\big(|\xi|^4+\beta|\xi|^2+\lambda\big)|\hat u(\xi)|^2\,d\xi ,
\end{equation}
and $\inf_{\xi\in\R^N}(|\xi|^4+\beta|\xi|^2)=-\lambda_\beta$. Hence the quadratic form \eqref{B:symbol} is coercive on $H^2(\R^N)$, i.e.\ equivalent to the square of the $H^2$ norm, if and only if $\lambda>\lambda_\beta$, which is the condition $\lambda>0$, $\beta>-2\sqrt\lambda$ of \cite[Theorem 1.1]{BoNa}. When $\beta<0$, the infimum of the symbol is attained on the sphere $|\xi|=r_\beta:=\sqrt{-\beta/2}$, since
\begin{equation}\label{B:sphere}
|\xi|^4+\beta|\xi|^2+\lambda=\big(|\xi|^2-r_\beta^2\big)^2+(\lambda-\lambda_\beta).
\end{equation}
\medbreak
Three exponents will play a role: the mass critical exponents of the second and of the fourth order operators,
\begin{equation*}
p_1:=2+\frac4N \qquad\text{and}\qquad \overline p:=2+\frac8N ,
\end{equation*}
and, when $\beta<0$, the threshold exponent of the non-homogeneous Gagliardo--Nirenberg inequality of \cite[Theorem 1.1]{FeJeMaMa22}, see the discussion before Lemma \ref{B:GN},
\begin{equation*}
p_\beta:=\max\Big\{4,\,2+\frac{8}{N+1}\Big\}=\begin{cases}2+\frac8{N+1} & \text{if } N\leq3,\\ 4 & \text{if } N\geq4,\end{cases}
\end{equation*}
the two expressions being equal for $N=3$. Note that $p_1<\overline p$, that $p_\beta\leq\overline p$ if and only if $N\leq4$, with equality for $N=4$, and that, with $2^*:=\frac{2N}{N-2}$ if $N\geq3$ and $2^*:=+\infty$ if $N\leq2$, one has $p_1<2^*$, while $\overline p<2^*$ if $N\leq3$, $\overline p=2^*$ if $N=4$ and $\overline p>2^*$ if $N\geq5$.

\medbreak
To cast Equation \eqref{B:pb} into the framework of Section \ref{sec:Abstract}, we work in $X=H^2(\R^N)$ endowed with the norm
\begin{equation*}
\|u\|^2:=\|\Delta u\|^2_{L^2}+\beta\|\nabla u\|^2_{L^2}+(\lambda_\beta+1)\|u\|^2_{L^2}.
\end{equation*}
As the continuous function $\xi\mapsto(|\xi|^4+\beta|\xi|^2+\lambda_\beta+1)(1+|\xi|^2)^{-2}$ is positive and tends to $1$ at infinity, this norm is equivalent to the usual norm of $H^2(\R^N)$. Hence (X1) holds: $H^2(\R^N)$ is continuously embedded in $L^p(\R^N)$, and a weakly convergent sequence in $H^2(\R^N)$ converges in $L^2_{\rm loc}(\R^N)$, hence a.e.\ up to a subsequence. Moreover $\lambda_1=1$, and $f(s)=|s|^{p-2}s$ satisfies (f1)--(f6), as well as the Ambrosetti--Rabinowitz condition of Lemma \ref{lem:AR} with $q=p$.
On the other hand, the compactness condition (f7) fails on $\R^N$, because of the invariance by translations; we are thus in the situation described in Remark \ref{rk:f7}: (H1) will follow from the existence of minimizers for a Sobolev-type quotient, see Lemma \ref{B:Slemma}, and (H2) from (f8).

The abstract parameter is $\lambda-\lambda_\beta-1$, where $\lambda>\lambda_\beta$ is the frequency in Equation \eqref{B:pb}. To keep the notation of \eqref{B:pb}, we write, for $\lambda>\lambda_\beta$,
\begin{equation*}
\|u\|_\lambda^2:=\|\Delta u\|^2_{L^2}+\beta\|\nabla u\|^2_{L^2}+\lambda\|u\|^2_{L^2},\qquad
I_\lambda(u):=\frac12\|u\|_\lambda^2-\frac1p\|u\|^p_{L^p},
\end{equation*}
where $I_\lambda$ is the action functional associated with Equation \eqref{B:pb}, and $\mathcal{J}_\beta(\lambda):=\inf_{\mathcal{N}_\lambda(\R^N)}I_\lambda$, $\mathcal{N}_\lambda(\R^N)$ being the associated Nehari set (here $\Omega=\R^N$). By the definition of the norm of $X$, $I_\lambda=J_{\lambda-\lambda_\beta-1}$; accordingly, with a slight abuse of notation, $\|\cdot\|_\lambda$ and $\mathcal{N}_\lambda(\R^N)$ stand here for the norm $\|\cdot\|_{\lambda-\lambda_\beta-1}$ and the Nehari set $\mathcal{N}_{\lambda-\lambda_\beta-1}(\R^N)$ of Section \ref{sec:Abstract}. With this notation, the abstract level is $\lambda\mapsto\mathcal{J}_\beta(\lambda+\lambda_\beta+1)$, the conditions $(A_0)$ and $(A_\infty)$ read
\begin{equation*}
(A_0)\ \ \liminf_{\lambda\to\lambda_\beta^+}\frac{\mathcal{J}_\beta(\lambda)}{\lambda-\lambda_\beta}=0,
\qquad\qquad
(A_\infty)\ \ \limsup_{\lambda\to+\infty}\frac{\mathcal{J}_\beta(\lambda)}{\lambda}=+\infty ,
\end{equation*}
and the set $M(\R^N)$ defined in \eqref{M} is exactly the set of $\mu>0$ for which Equation \eqref{B:pb} admits an action ground state of mass $\mu$ for some $\lambda>\lambda_\beta$. Recall that, by Proposition \ref{AGS critical}, action ground states are solutions of Equation \eqref{B:pb}. We also write $\|u\|^2_{\lambda_\beta}:=\|\Delta u\|^2_{L^2}+\beta\|\nabla u\|^2_{L^2}+\lambda_\beta\|u\|^2_{L^2}\geq0$, so that $\|u\|^2_\lambda=\|u\|^2_{\lambda_\beta}+(\lambda-\lambda_\beta)\|u\|^2_{L^2}$.

\medbreak
Since the nonlinearity is homogeneous, the level $\mathcal{J}_\beta$ is directly related to the minimization problem studied in \cite{BoNa,LeWe24}. For $\lambda>\lambda_\beta$, let
\begin{equation*}
S_\beta(\lambda):=\inf_{u\in H^2(\R^N)\setminus\{0\}}\frac{\|u\|_\lambda^2}{\|u\|^2_{L^p}} .
\end{equation*}

\begin{lemma}\label{B:Slemma}
Let $\lambda>\lambda_\beta$.
\begin{enumerate}
\item[(1)] $S_\beta(\lambda)>0$ and
\begin{equation}\label{B:JS}
\mathcal{J}_\beta(\lambda)=\Big(\frac12-\frac1p\Big)S_\beta(\lambda)^{\frac{p}{p-2}} .
\end{equation}
\item[(2)] If $v$ achieves $S_\beta(\lambda)$ with $\|v\|_{L^p}=1$, then $u:=S_\beta(\lambda)^{\frac1{p-2}}v$ is an action ground state for $\lambda$.
\item[(3)] (H1) and (H2) hold.
\end{enumerate}
\end{lemma}

\begin{proof}
(1) $S_\beta(\lambda)>0$ follows from the continuous embedding $H^2(\R^N)\hookrightarrow L^p(\R^N)$. For $u\neq0$, a direct computation gives \begin{equation*}
\max_{t\geq0}I_\lambda(tu)=\Big(\frac12-\frac1p\Big)\big(\|u\|^2_\lambda/\|u\|^2_{L^p}\big)^{\frac p{p-2}},
\end{equation*} and \eqref{B:JS} follows from Proposition \ref{MP}.

(2) We have $\|u\|^2_\lambda=S_\beta(\lambda)^{\frac{2}{p-2}}S_\beta(\lambda)=\|u\|^p_{L^p}$, so that $u\in\mathcal{N}_\lambda(\R^N)$ and \begin{equation*}
I_\lambda(u)=\Big(\frac12-\frac1p\Big)S_\beta(\lambda)^{\frac p{p-2}}=\mathcal{J}_\beta(\lambda).
\end{equation*}

(3) For $\lambda>\lambda_\beta$, the infimum $S_\beta(\lambda)$ is achieved, see \cite[Theorem 1.1 and Section 3]{BoNa} and, for $\beta<0$, \cite[Theorem 1.1]{LeWe24}; by (2) this gives (H1). For $u\in\mathcal{N}_\lambda(\R^N)$, by \eqref{B:symbol},
\begin{equation*}
I_\lambda(u)=\Big(\frac12-\frac1p\Big)\|u\|_\lambda^2\geq\Big(\frac12-\frac1p\Big)(\lambda-\lambda_\beta)\|u\|^2_{L^2},
\end{equation*}
so that (f8) holds, and Theorem \ref{theorem5} gives (H2).
\end{proof}

\medbreak
We now study the behavior of $S_\beta$ at $\lambda_\beta$ and at infinity, which, by \eqref{B:JS}, is also that of $\mathcal{J}_\beta$. We shall use the following scaling property. Set
\begin{equation*}
\gamma:=\frac{N(p-2)}{4p}\in(0,1).
\end{equation*}

\begin{lemma}\label{B:scaling}
For $A,B>0$, let
\begin{equation*}
\mathcal{T}(A,B):=\inf_{u\in H^2(\R^N)\setminus\{0\}}\frac{A\|\Delta u\|^2_{L^2}+B\|u\|^2_{L^2}}{\|u\|^2_{L^p}} .
\end{equation*}
Then $\mathcal{T}(1,1)>0$ and $\mathcal{T}(A,B)=A^{\gamma}B^{1-\gamma}\,\mathcal{T}(1,1)$. If moreover $p\leq2^*$, the same holds for
\begin{equation*}
\mathcal{T}_1(A,B):=\inf_{u\in H^2(\R^N)\setminus\{0\}}\frac{A\|\nabla u\|^2_{L^2}+B\|u\|^2_{L^2}}{\|u\|^2_{L^p}}=A^{2\gamma}B^{1-2\gamma}\,\mathcal{T}_1(1,1),\qquad \mathcal{T}_1(1,1)>0 .
\end{equation*}
\end{lemma}

\begin{proof}
$\mathcal{T}(1,1)>0$ by the continuous embedding $H^2(\R^N)\hookrightarrow L^p(\R^N)$. For $s>0$ and $u_s(x):=s^{N/p}u(sx)$, we have
\begin{equation*}
\|u_s\|_{L^p}=\|u\|_{L^p} \quad \mbox{and} \quad
A\|\Delta u_s\|^2_{L^2}+B\|u_s\|^2_{L^2}=s^{\frac{2N}{p}-N}\big(As^4\|\Delta u\|^2_{L^2}+B\|u\|^2_{L^2}\big).
\end{equation*}
Choosing $s=(B/A)^{1/4}$ gives $\mathcal{T}(A,B)=B\,(B/A)^{-\gamma}\,\mathcal{T}(1,1)$. The second assertion is proved in the same way, with $s=(B/A)^{1/2}$, the positivity of $\mathcal{T}_1(1,1)$ being the Gagliardo--Nirenberg inequality $\|u\|^2_{L^p}\leq C\|\nabla u\|^{4\gamma}_{L^2}\|u\|^{2-4\gamma}_{L^2}$, valid for $2<p\leq2^*$. 
\end{proof}

When $\beta<0$, it is convenient to normalize $r_\beta=1$. For $u\in H^2(\R^N)$, set $w(y):=u(y/r_\beta)$. By \eqref{B:sphere} and a change of variables,
\begin{equation*}
\|u\|_\lambda^2=r_\beta^{4-N}\Big(\|(\Delta+1)w\|^2_{L^2}+\frac{\lambda-\lambda_\beta}{\lambda_\beta}\|w\|^2_{L^2}\Big),\qquad \|u\|^p_{L^p}=r_\beta^{-N}\|w\|^p_{L^p},
\end{equation*}
so that
\begin{equation}\label{B:normalization}
S_\beta(\lambda)=r_\beta^{\,4-N+\frac{2N}p}\,R_\eps(p),\qquad \eps:=\frac{\lambda-\lambda_\beta}{\lambda_\beta},
\end{equation}
where, for $\eps>0$,
\begin{equation*}
R_\eps(p):=\inf_{w\in H^2(\R^N)\setminus\{0\}}\frac{\|(\Delta+1)w\|^2_{L^2}+\eps\|w\|^2_{L^2}}{\|w\|^2_{L^p}} .
\end{equation*}
The quotient $R_\eps(p)$ is the one studied in \cite[(1.5)]{LeWe24} and \cite[(3.1)]{KlRo26}. Its behavior as $\eps\to0^+$ is governed by Fourier restriction phenomena: the symbol $(|\xi|^2-1)^2+\eps$ vanishes, at $\eps=0$, on the whole unit sphere. It has been determined by Lenzmann and Weth \cite[Theorem 1.3]{LeWe24} for $N\geq2$, by means of the Stein--Tomas inequality and of Knapp-type test functions, and by Klein and Roudenko \cite[Theorem A]{KlRo26} for $N=1$. Let
\begin{equation}\label{B:theta}
\theta_\beta:=\max\Big\{\frac12,\,1-\frac{(N+1)(p-2)}{4p}\Big\}\in\Big[\frac12,1\Big),
\end{equation}
and observe that $\theta_\beta=\frac12$ if and only if $N\geq2$ and $p\geq\frac{2N+2}{N-1}$, the Stein--Tomas exponent, and that $\theta_\beta<1-\frac2p$ if and only if $p>p_\beta$, with equality if and only if $p=p_\beta$.

\begin{lemma}\label{B:asymptotics} $ $

\begin{enumerate}
\item[(1)] For every $\beta\in\R$, there exist $0<c\leq C$ and $\Lambda>\lambda_\beta$ such that
\begin{equation*}
c\,\lambda^{1-\gamma}\leq S_\beta(\lambda)\leq C\lambda^{1-\gamma}\qquad\text{for every }\lambda\geq\Lambda,
\end{equation*}
and $S_0(\lambda)=\mathcal{T}(1,1)\lambda^{1-\gamma}$ for every $\lambda>0$.
\item[(2)] Let $\beta>0$. There exist $0<c\leq C$ such that, for $\lambda\in(0,1]$,
\begin{equation*}
c\,\lambda^{(1-2\gamma)^+}\leq S_\beta(\lambda)\leq C\lambda^{(1-2\gamma)^+},
\end{equation*}
where $(1-2\gamma)^+=\max\{1-2\gamma,0\}$ vanishes if and only if $p\geq2^*$.
\item[(3)] Let $\beta <0$. There exist $0<c\leq C$ such that, for $\lambda-\lambda_\beta\in(0,\lambda_\beta]$,
\begin{equation*}
c\,(\lambda-\lambda_\beta)^{\theta_\beta}\leq S_\beta(\lambda)\leq C(\lambda-\lambda_\beta)^{\theta_\beta}.
\end{equation*}
\end{enumerate}
\end{lemma}

\begin{proof}
(1) If $\beta=0$, $S_0(\lambda)=\mathcal{T}(1,\lambda)$ and Lemma \ref{B:scaling} gives the identity. Let $\beta\neq0$. As $|\beta||\xi|^2\leq\frac12|\xi|^4+\frac{\beta^2}{2}$, we have $|\beta|\,\|\nabla u\|^2_{L^2}\leq\frac12\|\Delta u\|^2_{L^2}+\frac{\beta^2}2\|u\|^2_{L^2}$, so that, for $\lambda>\frac{\beta^2}2$,
\begin{equation*}
\mathcal{T}\Big(\frac12,\lambda-\frac{\beta^2}2\Big)\leq S_\beta(\lambda)\leq \mathcal{T}\Big(\frac32,\lambda+\frac{\beta^2}{2}\Big),
\end{equation*}
and the conclusion follows from Lemma \ref{B:scaling}.

(2) Let $\beta>0$ and $\lambda\in(0,1]$. For the upper bound, fix $v\in H^2(\R^N)$ with $\|v\|_{L^p}=1$ and set $v_\lambda(x):=\lambda^{\frac N{2p}}v(\sqrt\lambda\,x)$, so that $\|v_\lambda\|_{L^p}=1$. A change of variables gives
\begin{equation*}
S_\beta(\lambda)\leq\|v_\lambda\|_\lambda^2=\lambda^{1-2\gamma}\big(\lambda\|\Delta v\|^2_{L^2}+\beta\|\nabla v\|^2_{L^2}+\|v\|^2_{L^2}\big)\leq C\lambda^{1-2\gamma},
\end{equation*}
and, since $S_\beta$ is nondecreasing in $\lambda$, also $S_\beta(\lambda)\leq S_\beta(1)$.

For the lower bound, we distinguish two cases. If $p\leq2^*$, as $\|u\|^2_\lambda\geq\beta\|\nabla u\|^2_{L^2}+\lambda\|u\|^2_{L^2}$, Lemma \ref{B:scaling} gives
\begin{equation*}
S_\beta(\lambda)\geq \mathcal{T}_1(\beta,\lambda)=\beta^{2\gamma}\mathcal{T}_1(1,1)\lambda^{1-2\gamma}.
\end{equation*}
If $p\geq2^*$ (so that $N\geq3$), the Gagliardo--Nirenberg inequality $\|u\|_{L^p}\leq C\|\nabla u\|^{1-\tau}_{L^2}\|\Delta u\|^{\tau}_{L^2}$, with $\tau:=\frac N2-\frac Np-1\in[0,1)$, and Young's inequality give
\begin{equation*}
S_\beta(\lambda)\geq\inf_{u\neq0}\frac{\|\Delta u\|^2_{L^2}+\beta\|\nabla u\|^2_{L^2}}{\|u\|^2_{L^p}}>0\qquad\text{for every }\lambda>0 .
\end{equation*}

(3) Let $\beta<0$. In the normalization \eqref{B:normalization}, the two-sided estimate
\begin{equation*}
R_\eps(p)\approx\eps^{\theta_\beta}\qquad\text{as }\eps\to0^+,
\end{equation*}
meaning that $c\,\eps^{\theta_\beta}\leq R_\eps(p)\leq C\eps^{\theta_\beta}$ for some $0<c\leq C$ and $\eps$ small, is \cite[Theorem 1.3]{LeWe24} for $N\geq2$ ((1.6) there if $\theta_\beta=\frac12$, (1.7)-(1.8) there otherwise, since then $\theta_\beta=\frac34+\frac1{2p}-\frac N2\big(\frac12-\frac1p\big)$), and \cite[Theorem A, (1.9)]{KlRo26} for $N=1$ (with $p=\alpha+2$). As $R_\eps(p)$ is nondecreasing in $\eps$ and positive, the estimate extends to $\eps\in(0,1]$, and \eqref{B:normalization} gives (3).
\end{proof}

\medbreak
We now show that a global power lower bound on $S_\beta$, with the exponent $\frac{p-2}{p}$, forces the masses of the elements of the Nehari sets to be bounded away from $0$, uniformly in $\lambda$. 
Such a lower bound is equivalent, by the proof of Lemma \ref{B:GN} below and Young's inequality, to the non-homogeneous Gagliardo--Nirenberg inequality $\|u\|_{L^p}\leq C\|u\|_{L^2}^{\frac{p-2}{p}}\|u\|_{\lambda_\beta}^{\frac2p}$ on $H^2(\R^N)$; for $\beta<0$, this is the case $s=2$ of \cite[Theorem 1.1]{FeJeMaMa22}, where it is shown to hold if and only if $p_\beta\leq p\leq\overline p$.

\begin{lemma}\label{B:GN}
Let $\nu:=\frac{p-2}{p}$ and assume that there exists $c>0$ such that
\begin{equation}\label{B:powerlower}
S_\beta(\lambda)\geq c\,(\lambda-\lambda_\beta)^{\nu}\qquad\text{for every }\lambda>\lambda_\beta .
\end{equation}
Then $\|u\|^2_{L^2}\geq\mu_\beta:=(c/2)^{1/\nu}$ for every $\lambda>\lambda_\beta$ and every $u\in\mathcal{N}_\lambda(\R^N)$.
\end{lemma}

\begin{proof}
Let $\lambda>\lambda_\beta$ and $u\in\mathcal{N}_\lambda(\R^N)$, and set $A:=\|u\|^2_{\lambda_\beta}$ and $B:=\|u\|^2_{L^2}>0$. If $A=0$, then $\hat u$ is supported in the set where the symbol $|\xi|^4+\beta|\xi|^2+\lambda_\beta$ vanishes, which has measure zero, so that $u=0$; hence $A>0$.

For every $\lambda'>\lambda_\beta$, by definition of $S_\beta(\lambda')$ and \eqref{B:powerlower},
\begin{equation*}
A+(\lambda'-\lambda_\beta)B=\|u\|^2_{\lambda'}\geq S_\beta(\lambda')\|u\|^2_{L^p}\geq c\,(\lambda'-\lambda_\beta)^{\nu}\|u\|^2_{L^p},
\end{equation*}
and the choice $\lambda'-\lambda_\beta=A/B$ gives
\begin{equation*}
2A\geq c\,\Big(\frac AB\Big)^{\nu}\|u\|^2_{L^p}.
\end{equation*}
On the other hand, as $u\in\mathcal{N}_\lambda(\R^N)$, we have $\|u\|^p_{L^p}=\|u\|^2_\lambda>A$ and hence, since $p(1-\nu)=2$,
\begin{equation*}
\|u\|^2_{L^p}=\big(\|u\|^p_{L^p}\big)^{1-\nu}>A^{1-\nu}.
\end{equation*}
Combining the last two inequalities, we obtain $2A>c\,A\,B^{-\nu}$, that is, $B^{\nu}>c/2$.
\end{proof}

\begin{proposition}\label{B:lowermass} $ $
Assume that one of the following conditions is satisfied:
\begin{equation*}
\text{(i) } \beta>0\ \text{ and }\ p_1\leq p\leq\overline p;
\qquad
\text{(ii) } \beta<0\ \text{ and }\ p_\beta\leq p\leq\overline p;
\qquad
\text{(iii) } \beta=0\ \text{ and }\ p=\overline p .
\end{equation*}
Then \eqref{B:powerlower} holds and, consequently, there exists $\mu_\beta>0$ such that $\|u\|^2_{L^2}\geq\mu_\beta$ for every $\lambda>\lambda_\beta$ and every $u\in\mathcal{N}_\lambda(\R^N)$.
\end{proposition}

\begin{proof}
Let $\nu=\frac{p-2}p$. On every compact subset of $(\lambda_\beta,+\infty)$, $S_\beta$ is bounded from below by a positive constant, as it is nondecreasing and positive, while $(\lambda-\lambda_\beta)^{\nu}$ is bounded. Hence it suffices to prove \eqref{B:powerlower} for $\lambda$ large and for $\lambda$ close to $\lambda_\beta$.

For $\lambda-\lambda_\beta\geq\max\{\Lambda,1\}$, with $\Lambda$ given by Lemma \ref{B:asymptotics}-(1), we have
\begin{equation*}
S_\beta(\lambda)\geq c\lambda^{1-\gamma}\geq c(\lambda-\lambda_\beta)^{1-\gamma}\geq c(\lambda-\lambda_\beta)^{\nu},
\end{equation*}
since $1-\gamma\geq\nu$ if and only if $\frac{N(p-2)}{4p}\leq\frac2p$, that is, $p\leq\overline p$.

For $\lambda-\lambda_\beta\leq\min\{1,\lambda_\beta\}$ (resp.\ $\lambda-\lambda_\beta\leq1$ when $\lambda_\beta=0$), Lemma \ref{B:asymptotics} gives $S_\beta(\lambda)\geq c(\lambda-\lambda_\beta)^{\vartheta}$ with
\begin{equation}\label{B:vartheta}
\vartheta:=(1-2\gamma)^+\ \text{ if }\beta>0,\qquad \vartheta:=\theta_\beta\ \text{ if }\beta<0,\qquad \vartheta:=1-\gamma\ \text{ if }\beta=0,
\end{equation}
and, since $\lambda-\lambda_\beta\leq1$, \eqref{B:powerlower} follows as soon as $\vartheta\leq\nu$. This is the case under (i), (ii) and (iii) respectively:
\begin{itemize}
\item[--] for $\beta>0$ and $p\leq2^*$, $1-2\gamma\leq\nu$ means $\frac{N(p-2)}{2p}\geq\frac2p$, i.e.\ $p\geq p_1$, while for $p>2^*$, $\vartheta=0\leq\nu$;
\item[--] for $\beta<0$, $\theta_\beta\leq\nu=1-\frac2p$ if and only if $p\geq p_\beta$, see the comments following \eqref{B:theta};
\item[--] for $\beta=0$, $1-\gamma\leq\nu$ if and only if $p\geq\overline p$.
\end{itemize}
The last assertion is Lemma \ref{B:GN}.
\end{proof}

\medbreak
We now turn to conditions $(A_0)$ and $(A_\infty)$. Note that, by \eqref{B:JS}, $\mathcal{J}_\beta(\lambda)\approx S_\beta(\lambda)^{\frac p{p-2}}$, and that $(1-\gamma)\frac p{p-2}=\frac p{p-2}-\frac N4$, $(1-2\gamma)\frac p{p-2}=\frac p{p-2}-\frac N2$.

\begin{proposition}\label{B:A0Ainfty}$ $
\begin{enumerate}
\item[(1)] There exist $0<c\leq C$ and $\Lambda>\lambda_\beta$ such that 
\begin{equation*}
c\lambda^{\frac p{p-2}-\frac N4}\leq\mathcal{J}_\beta(\lambda)\leq C\lambda^{\frac p{p-2}-\frac N4}\quad\text{for }\lambda\geq\Lambda.
\end{equation*} Consequently, $(A_\infty)$ holds if and only if $p<\overline p$; moreover, $\mathcal{J}_\beta(\lambda)/\lambda$ is bounded for $\lambda$ large if $p=\overline p$, and tends to $0$ as $\lambda\to+\infty$ if $p>\overline p$.
\item[(2)] $(A_0)$ holds if and only if
\begin{equation*}
\beta>0\ \text{ and }\ p<p_1,\qquad\text{or}\qquad \beta<0\ \text{ and }\ p<p_\beta,\qquad\text{or}\qquad \beta=0\ \text{ and }\ p<\overline p ,
\end{equation*}
and in these cases $\mathcal{J}_\beta(\lambda)/(\lambda-\lambda_\beta)\to0$ as $\lambda\to\lambda_\beta^+$.
\end{enumerate}
\end{proposition}

\begin{proof}
(1) follows from Lemma \ref{B:asymptotics}-(1), \eqref{B:JS} and the equivalence $\frac p{p-2}-\frac N4>1\Leftrightarrow p<\overline p$.

(2) By Lemma \ref{B:asymptotics} and \eqref{B:JS}, with $\vartheta$ given by \eqref{B:vartheta},
\begin{equation*}
\mathcal{J}_\beta(\lambda)\approx(\lambda-\lambda_\beta)^{\vartheta\frac p{p-2}}\qquad\text{as }\lambda\to\lambda_\beta^+ ,
\end{equation*}
so that $\mathcal{J}_\beta(\lambda)/(\lambda-\lambda_\beta)$ tends to $0$ if $\vartheta>\frac{p-2}p$ and is bounded away from $0$ otherwise. It remains to identify the first case:
\begin{itemize}
\item[--] for $\beta>0$ and $p<2^*$, $(1-2\gamma)\frac p{p-2}=\frac p{p-2}-\frac N2>1$ if and only if $p<p_1$, while for $p\geq2^*$, $\vartheta=0$;
\item[--] for $\beta<0$, $\theta_\beta>1-\frac2p$ if and only if $p<p_\beta$;
\item[--] for $\beta=0$, $(1-\gamma)\frac p{p-2}=\frac p{p-2}-\frac N4>1$ if and only if $p<\overline p$. \qedhere
\end{itemize}
\end{proof}

\medbreak
We can now state our main result concerning the set $M(\R^N)$.

\begin{theorem}\label{B:main}
Let $N\geq1$, $\beta\in\R$ and $2<p<2^{**}$.
\begin{enumerate}
\item[(1)] {\it Mass subcritical case: $p<\overline p$.}
\begin{enumerate}
\item[(a)] If $\beta>0$ and $p<p_1$, or $\beta<0$ and $p<p_\beta$, or $\beta=0$, then $M(\R^N)=(0,+\infty)$.
\item[(b)] If $\beta>0$ and $p_1\leq p<\overline p$, or $\beta<0$ and $p_\beta\leq p<\overline p$ (which requires $N\leq3$), then there exists $\mu_*\in\big[\mu_\beta,\,2\inf_{\lambda>\lambda_\beta}\frac{\mathcal{J}_\beta(\lambda)}{\lambda-\lambda_\beta}\big]$, where $\mu_\beta>0$ is given by Proposition \ref{B:lowermass}, such that $(\mu_*,+\infty)\subset M(\R^N)\subset[\mu_*,+\infty)$.
\end{enumerate}
\item[(2)] {\it Mass critical and supercritical cases.} If $\beta<0$ and $\overline p\leq p<p_\beta$, which requires $N\geq5$, then $\displaystyle\Sigma:=\sup_{\lambda>\lambda_\beta}\frac{\mathcal{J}_\beta(\lambda)}{\lambda-\lambda_\beta}<+\infty$ and there exists $\mu^*\in\big[2\Sigma,\tfrac{2p}{p-2}\Sigma\big]$ such that
\begin{equation*}
(0,\mu^*)\subset M(\R^N)\subset(0,\mu^*] .
\end{equation*}
\end{enumerate}
\end{theorem}

\begin{proof}
By Lemma \ref{B:Slemma}-(3), (H1)--(H2) hold.

(1)(a) By Proposition \ref{B:A0Ainfty}, $(A_0)$ and $(A_\infty)$ hold, and Theorem \ref{Theorem3.1} gives $M(\R^N)=(0,+\infty)$.

(1)(b) By Proposition \ref{B:A0Ainfty}-(1), $(A_\infty)$ holds, so that Theorem \ref{Theorem3.2} gives $\mu_*\geq0$ with
\begin{equation*}
\mu_*\leq2\inf_{\lambda>\lambda_\beta}\frac{\mathcal{J}_\beta(\lambda)}{\lambda-\lambda_\beta}
\qquad\text{and}\qquad
(\mu_*,+\infty)\subset M(\R^N)\subset[\mu_*,+\infty).
\end{equation*}
By Proposition \ref{B:lowermass}, $M(\R^N)\subset[\mu_\beta,+\infty)$, hence $\mu_*\geq\mu_\beta$.

(2) By Proposition \ref{B:A0Ainfty}-(2), $(A_0)$ holds, so that Theorem \ref{Theorem3.1} gives $\mu^*\geq2\Sigma$ and $(0,\mu^*)\subset M(\R^N)\subset(0,\mu^*]$. By Proposition \ref{B:A0Ainfty}, the continuous positive function $\lambda\mapsto\mathcal{J}_\beta(\lambda)/(\lambda-\lambda_\beta)$ tends to $0$ at $\lambda_\beta$ and is bounded at $+\infty$ (it tends to $0$ if $p>\overline p$), so that $\Sigma<+\infty$. Hence Proposition \ref{A01}, with $\overline C=\frac{2p}{p-2}$, applies and
\begin{equation*}
2\Sigma\leq\mu^*\leq\frac{2p}{p-2}\,\Sigma<+\infty .
\end{equation*}
Finally, since $p_\beta<\overline p$ for $N\leq3$ and $p_\beta=4$ for $N\geq4$, $\overline p<p_\beta$ means $2+\frac8N<4$, i.e.\ $N\geq5$.
\end{proof}

\begin{remark}\label{B:remliterature}
Normalized solutions of Equation \eqref{B:pb} have been studied by constrained minimization of the energy at fixed mass. Up to a scaling (see \cite[p.~32]{BoNa}), the case $\beta>0$ is the equation $\varrho\Delta^2u-\Delta u+\alpha u=|u|^{2\sigma}u$ with $\varrho>0$ (denoted $\gamma$ there) considered in \cite{BoCadSNa18,BoCaGoJe19}, and the case $\beta<0$ is the equation \cite[(1.7)]{FeJeMaMa22}; in all these works, $p=2\sigma+2$.

For $\beta>0$, it is proved in \cite[Theorem 1.1]{BoCadSNa18} that the energy has a minimizer on the mass constraint for every mass if $p<p_1$, while, if $p_1\leq p<\overline p$, there is a critical mass $\mu_c(\beta)>0$ below which no minimizer exists. In the mass critical case $p=\overline p$, there is no nontrivial solution with small mass \cite[Theorem 1.2]{BoCaGoJe19}, and in the mass supercritical case normalized solutions are obtained in \cite[Theorem 1.3]{BoCaGoJe19}, for every mass in an interval $(0,c_{N,\sigma})$, by minimization on a Pohozaev-type constraint.

For $\beta <0$, Theorems 1.2 and 1.3 of \cite{FeJeMaMa22} show that, if $p<\min\{p_\beta,\overline p\}$, the energy has a minimizer on the mass constraint for every mass and that these minimizers are action ground states, which gives another proof of Theorem \ref{B:main}-(1)(a) in that case, while for $p_\beta\leq p<\overline p$ there is no minimizer for small masses \cite[Theorem 1.2(ii)]{FeJeMaMa22}, in agreement with Theorem \ref{B:main}-(1)(b). In the mass supercritical case $\overline p<p<\min\{4,2^{**}\}$ with $N\geq5$, local minimizers of the energy with small mass are obtained in \cite[Theorem 1.4]{FeJeMaMa22}, and whether the masses of minimum action solutions fill an interval $(0,a)$ is left open in \cite[Remark 4.11]{FeJeMaMa22}. The preprint \cite[Theorem 1.5(ii)]{SuYaZh25} shows that these local minimizers are least action solutions, which gives such an interval for small masses. Theorem \ref{B:main}-(2) answers this question in the whole range: every mass in $(0,\mu^*)$ is the mass of an action ground state, with the explicit bounds on $\mu^*$ given there.
\end{remark}

\section*{Acknowledgments}
This work has been carried out in the framework of the Project NQG (ANR-23-CE40-0005-01), funded by the French National Research Agency (ANR).
The authors thank the ANR for its support.
This work was initiated when D.G. was an F.R.S.-FNRS Research Fellow. D.G. is supported by an AMS-Simons Travel Grant.

\section*{Declaration on the use of AI}
During the revision of this work, D.G. and L.J. used the AI assistant Claude (Anthropic; models Claude Opus 5.5, Claude Opus 5.6 and Claude Fable 5.1) to check the arguments, suggest corrections and simplifications, verify references and draft some of the revisions. D.G. also used Codex (OpenAI) for independent checks of the arguments. The authors checked all the resulting changes and take full responsibility for the content of this paper.

\bibliographystyle{plain}
\bibliography{References_CDLT}

\end{document}